\documentclass[10pt,reqno]{amsart}
\usepackage{amsmath,amsthm, amscd,stmaryrd}
\usepackage{caption}
\usepackage{mathtools, mathabx}
\usepackage{cite}
\usepackage{color}
\usepackage{url}
\usepackage[unicode=true,colorlinks]{hyperref}
\hypersetup{
	linkcolor=blue,
	citecolor=blue,
}
\usepackage{cleveref}

\usepackage{amssymb, amsfonts}
\usepackage{mathrsfs}  
\usepackage{bbm}  

\usepackage{todonotes}

\newcommand{\Sp}{\operatorname{Sp}}

\newcommand{\GL}{\operatorname{GL}}

\newcommand{\Aut}{\operatorname{Aut}}
\newcommand{\Hom}{\operatorname{Hom}}

\newcommand{\id}{\operatorname{id}}

\numberwithin{equation}{section}

\theoremstyle{plain}
\newtheorem{thm}{Theorem}[subsection]
\newtheorem{cor}[thm]{Corollary}
\newtheorem{prop}[thm]{Proposition}
\newtheorem{lem}[thm]{Lemma}

\newtheorem*{question}{Question}

\newtheorem{thm-def}[thm]{Theorem-Definition}

\theoremstyle{definition}
\newtheorem{definition}[thm]{Definition}

\newtheorem{remark}[thm]{Remark}

\theoremstyle{remark}

\numberwithin{equation}{subsection}

\usepackage{tikz-cd}
\usepackage{enumitem}

\newcommand{\Spa}{\operatorname{Spa}}

\newcommand\rmd{\mathrm{d}}

\newcommand\bbF{\mathbb{F}}

\newcommand\bbQ{\mathbb{Q}}

\newcommand\bbZ{\mathbb{Z}}
\newcommand\cA{\mathcal{A}}

\newcommand\cD{\mathcal{D}}
\newcommand\cE{\mathcal{E}}
\newcommand\cF{\mathcal{F}}
\newcommand\cG{\mathcal{G}}
\newcommand\cH{\mathcal{H}}

\newcommand\cL{\mathcal{L}}
\newcommand\cM{\mathcal{M}}

\newcommand\cO{\mathcal{O}}

\newcommand\cR{\mathcal{R}}

\newcommand\cT{\mathcal{T}}

\newcommand\fD{\mathfrak{D}}

\newcommand\fX{\mathfrak{X}}
\newcommand\fU{\mathfrak{U}}

\DeclarePairedDelimiter\abs{\lvert}{\rvert}%
\DeclarePairedDelimiter\norm{\lVert}{\rVert}%

\makeatletter
\let\oldabs\abs
\def\abs{\@ifstar{\oldabs}{\oldabs*}}
\let\oldnorm\norm
\def\norm{\@ifstar{\oldnorm}{\oldnorm*}}
\makeatother

\newcommand{\Weil}{\mathbf{Weil}}
\newcommand{\FIsoc}{{F}\text{-}\mathbf{Isoc}}

\DeclareMathOperator{\End}{End}
\DeclareMathOperator{\Frob}{Frob}

\DeclareMathOperator{\Fix}{Fix}

\DeclareMathOperator{\res}{res}

\DeclareMathOperator{\Spec}{Spec}
\DeclareMathOperator{\Spf}{Spf}
\DeclareMathOperator{\Tr}{Tr}

\makeatletter
\renewcommand{\tocsection}[3]{%
  \indentlabel{\@ifnotempty{#2}{\bfseries\ignorespaces#1 #2.\quad}}\bfseries#3}
\makeatother

\title[Lefschetz formula for $F$-isocrystals]{A Lefschetz fixed-point formula for moduli of isocrystals}
\author{Tomoyuki Abe}
\address{
Tomoyuki Abe\\
Kavli Institute for the Physics and Mathematics of the Universe (WPI)\\
The University of Tokyo\\
5-1-5 Kashiwanoha,  
Kashiwa, Chiba, 277-8583, Japan
}
\email{tomoyuki.abe@ipmu.jp}

\author{Hongjie Yu}
\address{Hongjie Yu\\ Morningside Center of Mathematics\\ Academy of Mathematics and Systems Science\\ Chinese Academy of Sciences\\ Zhongguancun East Road 55, Beijing 100190, China}
\email{hongjie.yu@amss.ac.cn}
\date{}

\begin{document}\setlength{\emergencystretch}{1.5em}

\begin{abstract}
We construct a Verschiebung morphism on an analytic open subspace of the moduli space of irreducible integrable connections. We relate its periodic points to irreducible overconvergent isocrystals admitting a Frobenius structure and express their number by a Lefschetz fixed-point formula.

We work over a liftable smooth projective variety over a finite field. More generally, we allow logarithmic poles along a simple normal crossings divisor and extend these results to tame overconvergent isocrystals with prescribed exponents.
\end{abstract}

	\maketitle

	\tableofcontents 
\addtocontents{toc}{\protect\setcounter{tocdepth}{1}}
\section{Introduction}
\subsection{}
Let $M$ be a smooth compact complex manifold of dimension $d$, and let $f: M\rightarrow M$ be a holomorphic self-map with only finitely many fixed points. If every fixed point $x$ of $f$ is nondegenerate in the sense that
\[
\det(1-\mathrm{d}f_x\mid T_xM)\neq 0,
\]
then the Lefschetz fixed-point theorem gives
\[\sum_{i=0}^{2d}(-1)^i\operatorname{Tr}\left( f^*\mid H^i(M,\mathbb Q) \right) = \sum_{x\in\operatorname{Fix}(f)}1 = \#\operatorname{Fix}(f).
\]
If the same nondegeneracy condition holds for every iterate $f^k$ with $k\geq 1$, applying the formula to these iterates allows us to relate the topology of \(M\) to the arithmetic of fixed-point counts. 

In the setting of étale cohomology, this enables us to deduce the Grothendieck-Lefschetz fixed point formula. Let $V$ be a variety over a finite field $\mathbb{F}_q$ of characteristic $p$, and let $F_V:V\to V$ be the $q$-power Frobenius endomorphism. We have
\[
V(\mathbb{F}_q)=\operatorname{Fix}(F_V,V(\overline{\mathbb{F}}_q)).
\]
 For any prime $\ell\neq p$, we have 
\[
\#V(\mathbb{F}_q)=\sum_{i\geq 0}(-1)^i\operatorname{Tr}\bigl(F_V^*\mid H_c^i(V_{\overline{\mathbb{F}}_q},\mathbb{Q}_\ell)\bigr).
\]
By Deligne's theorems, the eigenvalues of $F_V^*$ on $H_c^i(V_{\overline{\mathbb{F}}_q},\mathbb{Q}_\ell)$ are $q$-Weil numbers of weights at most $i$, i.e., algebraic integers $\alpha$ such that
\[
|\iota(\alpha)|=q^{w/2}
\]
for some integer $0\leq w\leq i$ and every embedding $\iota:\mathbb{Q}(\alpha)\hookrightarrow\mathbb{C}$.

Let \(C\) be a smooth projective geometrically connected curve of genus \(g\) over \(\mathbb F_q\). For an integer \(n\geq 1\), let \(E_n^{(\ell)}\) denote the set of isomorphism classes of irreducible smooth \(\overline{\mathbb Q}_\ell\)-sheaves of rank \(n\) on \(\widebar{C}=C\otimes_{\mathbb F_q}\overline{\mathbb F}_q\). Let \(\Frob\) be the endomorphism of \(\widebar{C}\) obtained by base change from the \(q\)-power Frobenius of \(C\). It acts on \(E_n^{(\ell)}\) by pullback. Inspired by Drinfeld's result for $n=2$, Deligne conjectured that there exist Weil numbers \(\alpha_i\) and rational integers \(m_i\), independent of \(k\), such that
\[\#\bigl(E_n^{(\ell)}\bigr)^{(\Frob^*)^k}=\sum_i m_i\alpha_i^k \]
for every integer \(k\geq 1\). The second author proved this conjecture in \cite{Yu} for arbitrary $n$. 
In this article, we are interested in the geometric object that accounts for this remarkable resemblance to the Grothendieck–Lefschetz trace formula.

In \cite{Deligne} and in his lectures at the IHES \cite{DeligneIHES}, Deligne made a proposal  to explain this phenomenon. The starting point of this proposal is his conjecture on crystalline companions, proved for curves by the first author in \cite{Abe}. We have a bijection between irreducible \(\ell\)-adic local systems on \(C\) and their \(p\)-adic companions, namely overconvergent \(F\)-isocrystals. 
Deligne proposed passing to the $p$-adic setting and counting $F$-isocrystals. Given a lift of the curve to characteristic zero, the idea is to construct a Verschiebung map on its de Rham moduli space, the moduli space of vector bundles with irreducible integrable connections. Deligne tested this proposal in rank~$1$ on ordinary elliptic curves, for which the Frobenius endomorphism itself lifts. Thus one may try to realize the same counting problem on a moduli space of \(p\)-adic differential equations. 

Let us be more explicit. Let \(W=W(\mathbb F_q)\) and \(K=\operatorname{Frac}(W)\). The curve \(C\) lifts to a smooth projective curve \(C_W\) over \(W\). Let \(M^{\mathrm{irr}}_n(C_K)\) be the moduli space of irreducible connections of rank $n$ on the generic fiber \(C_K\). As we understand it, Deligne's proposal is to find an analytic open subspace of \((M_n^{\mathrm{irr}}(C_K))^{\mathrm{an}}\) on which Frobenius pullback can be defined. Its periodic points should correspond to isomorphism classes of irreducible overconvergent isocrystals fixed by some power of Frobenius pullback and hence, via crystalline companions, to Frobenius-periodic irreducible \(\ell\)-adic local systems. The task is to identify this open subspace and establish a Lefschetz fixed-point formula. 

The aim of this article is to carry out this proposal for all liftable smooth projective varieties. In fact, we work in a more general setting allowing logarithmic poles along a simple normal crossings divisor. This allows us to treat Deligne's conjectures for punctured curves with tame local monodromy at the punctures as well.

\subsection{Main contents of this article}
We now describe our main constructions and outline the proof. In \cite{AY}, we generalized Mieda's Lefschetz fixed-point formula that is suitable for our purposes. Our main task here is to find the relevant spaces to which this formula applies and gives the correct counting result.

Let \(\mathfrak{o}_K\) be a complete discrete valuation ring with fraction field \(K\) of characteristic zero and finite residue field \(\widetilde{K}\) of finite cardinality \(q\). Let \(X\) be a smooth projective scheme over \(\mathfrak{o}_K\) with geometrically connected special fiber \(X_{\widetilde K}\). 

\subsubsection{Projective case}
We first set aside logarithmic structures and consider the projective case. 

Let ${M}^{\mathrm{irr}}_n(X_K)$ be the moduli space of geometrically irreducible integrable connections on $X_K$. This space has been constructed by Simpson. 
Let 
$${M}^{\mathrm{irr}, \mathrm{an}}_n := \left( {M}^{\mathrm{irr}}_n(X_K)\right)^{\mathrm{an}},$$
the analytification of ${M}^{\mathrm{irr}}_n(X_K)$ in non-archimedean $p$-adic geometry. In this article, we use Huber's theory of adic spaces for the analytification which gives us the most flexibility in applying the Lefschetz fixed-point formula of \cite{AY}.
We seek an open rigid subspace of ${M}^{\mathrm{irr}, \mathrm{an}}_n$ on which we can define Frobenius pullback. 

As in the theory of convergent isocrystals, one may try to define Frobenius pullback by gluing local Frobenius pullbacks. The first difficulty is that the Taylor series defining the gluing isomorphisms may not converge.

For an integrable connection, the Taylor series used to glue the local Frobenius pullbacks are convergent if its radius of convergence is large. In \cite{AOSY}, we defined a radius of convergence map for a family of integrable connections which we showed to be a continuous map on the underlying space that parametrizes the family. Using this result, we deduce in this article a continuous map on the topological space $|{M}^{\mathrm{irr}, \mathrm{an}}_n|$ underlying ${M}^{\mathrm{irr}, \mathrm{an}}_n$, 
$$\mathrm{rad}: |{M}^{\mathrm{irr}, \mathrm{an}}_n| \longrightarrow ]0,1]. $$

We show in this article that Frobenius pullback can be defined as a morphism of adic spaces on the open subspace
$${M}^{\mathrm{irr}, \mathrm{an}}_{n, ]\gamma,1]}:= \mathrm{rad}^{-1}(]\gamma, 1]),$$
where $$\gamma=\max\{ |\varpi|, p^{-\frac{1}{p-1}}\},$$ and $\varpi$ is a uniformizer of $\mathfrak{o}_K$. Thus we obtain a morphism 
$$\mathsf{V}: {M}^{\mathrm{irr}, \mathrm{an}}_{n, ]\gamma,1]}\longrightarrow {M}^{\mathrm{irr}, \mathrm{an}}_{n, ]\gamma,1]}$$
that realizes Frobenius pullback on integrable connections. We prove that it is an \'etale morphism in \Cref{V-etale}. 
Note that in \cite{EG25}, a similar map has already been constructed if $\mathfrak{o}_K=W(\widetilde{K})$, but only as a topological self-map. Here the point is that $\mathsf{V}$ is an endomorphism of rigid spaces so that the fixed points of $\mathsf V$ correspond bijectively to isomorphism classes of irreducible convergent isocrystals $\mathcal E$ on $X_{\widetilde K}$ with coefficients in $\overline K$ such that $F^*\mathcal E\simeq\mathcal E$, where $F$ denote the $q$-power Frobenius endomorphism of $X_{\widetilde K}$.

We denote by $\mathrm{Isoc}_n^{\mathrm{irr}}(X_{\widetilde K}/\overline K)$ the set of isomorphism classes of irreducible isocrystals of rank $n$ on $X_{\widetilde K}$ with coefficients in $\overline K$. The Frobenius $F$ acts on this set by pullback.

We can now state our main result in the projective case.

\begin{thm}[\Cref{ccirs}]
For every $\alpha\in[\gamma,1[$ and every integer $k\geq1$, we have
\begin{equation*}
\sum_i(-1)^i\Tr\Bigl(\mathsf V_!^k\mid H_c^i\bigl((M^{\mathrm{irr,an}}_{n,]\alpha,1]})_{\widehat{\overline K}},\bbQ_\ell\bigr)\Bigr)
=\#\mathrm{Isoc}_n^{\mathrm{irr}}(X_{\widetilde K}/\overline K)^{F^k}.
\end{equation*}
\end{thm}
Note that in the curve case, by Abe's theorem \cite{Abe}, 
we have $$\#\bigl(E_n^{(\ell)}\bigr)^{(\Frob^*)^k}= \#\mathrm{Isoc}_n^{\mathrm{irr}}(C/\overline K)^{F^k}, \quad k\geq 1.$$

The theorem does not follow directly from the Lefschetz fixed point formula, as the construction of a suitable compactification is essential. 

To obtain such a compactification, we consider the coarse moduli space $M_n(X)$ of semistable torsion-free integrable connections of rank $n$ on $X$ relative to $\mathfrak{o}_K$ with Hilbert polynomial $nP(\cO_{X_K})$. This moduli space has been constructed by Langer, who extended Simpson's work. 
The space $M_n^{\mathrm{irr}}(X_K)$ is Zariski open in the generic fiber of $M_n(X)$. In fact, it coincides with the stable locus. 

The radius of convergence map can also be defined on the analytification $M_n^{\mathrm{an}}=(M_n(X)_K)^{\mathrm{an}}$ of its generic fiber, and we can extend $\mathsf{V}$ to an \'etale morphism (\Cref{Verschiebung}, \Cref{V-etale})
$$\mathsf{V}: {M}^{\mathrm{an}}_{n, ]\gamma,1]}\longrightarrow {M}^{\mathrm{an}}_{n, ]\gamma,1]}.$$
Note that a new difficulty arises when defining $\mathsf{V}$ on the whole of $ {M}^{\mathrm{an}}_{n, ]\gamma,1]}$. It is necessary to study the analytification of the GIT quotient. Unfortunately, Simpson's approach in the complex analytic setting does not carry over. We overcome this difficulty by working on the Raynaud generic fiber.

Let $N_{n, \widetilde{K}}$ be the reduced closed locus of classes of integrable connections with nilpotent $p$-curvature in the special fiber ${M}_{n}(X)_{\widetilde{K}}$ of ${M}_{n}(X)$. We prove the following theorem. 
\begin{thm}[Theorem~\ref{largeradius}]
Let $\omega=p^{-\frac{1}{p-1}}$. We have
$$ {M}^{\mathrm{an}}_{n, ]\omega,1]} = ]N_{n, \widetilde{K}}[_{\mathfrak{M}_{n,K}}, $$
where $\mathfrak{M}_{n,K}$ is the Raynaud generic fiber of the formal completion of $M_n(X)$ along its special fiber.
\end{thm}

An important consequence of the theorem is that ${M}^{\mathrm{an}}_{n, [\alpha,1]}$ is quasi-compact for $\alpha>\omega$. Since $M_n^{\mathrm{an}}$ is partially proper, from the point of view of pseudo-adic spaces, the introduction of $M_n^{\mathrm{an}}$ provides a compactification of ${M}^{\mathrm{irr, an}}_{n, ]\omega,1]}$. The theorem no longer holds if we replace ${M}^{\mathrm{an}}_{n, ]\omega,1]}$ by ${M}^{\mathrm{irr, an}}_{n, ]\omega,1]}$, since an irreducible integrable connection need not have irreducible locally free reduction.  In fact, one can check that ${M}^{\mathrm{irr, an}}_{n, [\alpha,1]}$ is in general not quasi-compact even if $\alpha$ is close to $1$. 

To apply the Lefschetz fixed point formula, it remains to prove that the fixed points are nondegenerate, i.e. $1$ is not an eigenvalue of the tangential action induced by $\mathsf{V}$ on the tangent space at every fixed point. This involves a GIT calculation which is analogous to Toda's local description of the moduli of semistable sheaves \cite[Theorem~3.2]{Toda}. Finally, we use Deligne's purity theorem to show that these eigenvalues are $q$-Weil numbers whose weights are strictly positive. 

We more or less establish a framework so that Deligne's counting conjectures in \cite{Deligne, DeligneIHES} can be understood. It remains to understand the action of $\mathsf V_!$ on $H_c^i\bigl((M^{\mathrm{irr,an}}_{n,]\alpha,1]})_{\widehat{\overline K}},\bbQ_\ell\bigr)$. 
The results of \cite{Yu} and \cite{Yu23} suggest that this action is related to the Frobenius action on the cohomology of moduli of Higgs bundles. To be more precise, we hope to relate the action of $\mathsf{V}_!$ on $H_c^\ast \bigl((M^{\mathrm{irr,an}}_{n,]\alpha,1]})_{\widehat{\overline K}},\bbQ_\ell\bigr)$ to the action of Frobenius on $H_c^{\ast}(M_{n, \mathrm{Dol}}, \mathbb{Q}_{\ell})$, the compactly supported $\ell$-adic cohomology of the moduli space of stable Higgs bundles of rank $n$ on $X_{\overline{\widetilde{K}}}$ with vanishing cohomological Chern classes.

The construction in this paper relies on choosing a global lifting of $X_{\widetilde{K}}$. It would be very interesting to answer the following question.
\begin{question}
Can the construction be carried out without choosing a lifting? In particular, if $X_{\widetilde{K}}$ does not admit a lifting, does the counting result still hold?
 \end{question}

\subsubsection{Logarithmic case}
Another substantial part of this article is devoted to the logarithmic case. Let $D$ be a relative simple normal crossings divisor on $X$ over $\mathfrak{o}_K$. Fix a positive integer $r$ prime to $p$. We also establish a Lefschetz fixed-point formula counting isomorphism classes of tame overconvergent isocrystals on $(X-D)_{\widetilde K}$ with exponent classes in $\frac{1}{r}\mathbb Z/\mathbb Z$ fixed by a power of Frobenius pullback. The main new difficulty lies in the construction of a suitable moduli space.

Let us explain this difficulty. Recall that the exponents of a tame overconvergent isocrystal are defined only modulo $\mathbb Z$. To obtain a logarithmic extension, one may choose representatives of the exponents in $[0,1[$. However, Frobenius pullback multiplies the exponents by $q$ and hence need not preserve this normalization. In particular, even if an overconvergent isocrystal is fixed by Frobenius pullback, its logarithmic extension need not be. Thus the usual moduli space of integrable logarithmic connections (see \cite[Theorem~3.5]{Nitsure} for its construction over $\mathbb C$) is not directly suited to our purpose.

To overcome this difficulty, we consider the iterated root stack $\mathscr X=X_{D/r}$. As already observed in \cite{EG25}, a tame overconvergent isocrystal on $(X-D)_{\widetilde{K}}$ can be extended to an integrable log-connection with nilpotent residues on the iterated root stack $\mathscr X=X_{D/r}$. The nilpotence of the residues is preserved by Frobenius pullback, while the exponent classes are encoded in the action of the stabilizer groups along the boundary divisor. The relation between vector bundles on root stacks and parabolic bundles has been studied in \cite{IS,Bo07} and extended to logarithmic connections in \cite{BL}. 

Given a generating sheaf on $\mathscr X$, we construct a sheaf of rings of differential operators $\Lambda$ on $X$ in the sense of Simpson such that the category of integrable logarithmic connections on $\mathscr X$ is equivalent to that of $\Lambda$-modules on $X$. This allows us to apply Simpson's construction of the moduli space of semistable $\Lambda$-modules, generalized by Langer to the relative setting.

Both the equivalence and the resulting notion of semistability depend on the choice of the generating sheaf. The main new ingredient here is a particular choice of the generating sheaf, which amounts to modifying the naive generalization of the usual notion of parabolic semistability in the curve case. With this choice, we show that in characteristic zero, every locally free integrable logarithmic connection on $\mathscr X$ with nilpotent residues is automatically semistable. Moreover, geometric irreducibility, slope stability and Gieseker stability are equivalent (see Corollary~\ref{irreducible}).

The two formulas in the projective case are special cases of \Cref{Lefschetz} and \Cref{ccirs}, respectively, with $D=\varnothing$. In the logarithmic case, we also obtain a refinement of the second formula by prescribing the exponents with multiplicities.

More precisely, let $\cR$ be a compatible local weight datum of rank $n$ in the sense of Definition~\ref{lwd}. It prescribes the multiplicities of the characters of the stabilizer groups along each stratum of the boundary of $\mathscr X$. We denote by $M_{\cR,K}$ the corresponding open and closed subscheme of $M_{n,K}$ and by $\mathrm{Isoc}_{n,\cR}^{\dagger,\mathrm{t,irr}}\bigl((X-D)_{\widetilde K}/\overline K\bigr)$ the set of isomorphism classes of irreducible tame overconvergent isocrystals of rank $n$ whose associated log-connections on $\mathscr X_{\overline K}$ have local weight datum $\cR$.

Since Frobenius pullback acts on the characters of the stabilizer groups by multiplication by $q$, we require $\cR$ to be $q$-invariant.

\begin{thm}[See \Cref{ccir-Rs}]
Suppose that $\cR$ is $q$-invariant. Then for every $\alpha\in[\gamma,1[\,\cap\sqrt{|K^\times|}$ and every integer $k\geq1$, we have
\begin{multline*}
\sum_i(-1)^i\Tr\Bigl(\mathsf V_!^k\mid H_c^i\bigl((M^{\mathrm{an}}_{\cR,]\alpha,1]}\cap M_n^{\mathrm{irr,an}})_{\widehat{\overline K}},\bbQ_\ell\bigr)\Bigr)\\
=\#\mathrm{Isoc}_{n,\cR}^{\dagger,\mathrm{t,irr}}\bigl((X-D)_{\widetilde K}/\overline K\bigr)^{F^k}.
\end{multline*}
\end{thm}
\subsection{Organization of the paper}
We fix our notation in \S2. In \S3, we recall Deligne's conjectures on counting $\ell$-adic local systems on curves and explain how, by Abe's theorem on crystalline companions and Shiho's theorem on logarithmic extensions, one is led to count convergent log-connections fixed by an iterate of Frobenius pullback. Since we wish to prescribe the local monodromy at the punctures, we explain in some detail how to recover it from the residues of the corresponding log-connection.

For the construction of the moduli space of parabolic connections, it is convenient to work with integrable log-connections with nilpotent residues on the iterated root stack. We discuss the correspondence between the two in \S4, as well as the relation between their exponents and their $p$-curvatures. In \S5, we introduce our notion of semistability and construct the moduli space over $\mathfrak{o}_K$. At the end of \S5, we prove some results on analytification and semistable reduction which will be used in \S6.

The construction of the Verschiebung morphism occupies \S6. We first prove the continuity of the radius of convergence map and show that the locus where the radius of convergence is $>\omega$ coincides with the tube of the nilpotent cone. We then define Frobenius pullback for families of parabolic connections of sufficiently large radius of convergence. As there is in general no universal family on the coarse moduli space, some work is needed to obtain a morphism of rigid spaces. For this, we prove that in our situation, taking GIT quotients commutes with passage to the Raynaud generic fiber.

In \S7.1, we deduce the Lefschetz fixed-point formula from \cite{AY}, assuming that the Verschiebung morphism is \'etale and that the fixed points of its iterates are nondegenerate. The key to the reduction to the quasi-compact case is the formula
$$ \operatorname{rad}(\mathrm{Frob}^*(\cE,\nabla))=\operatorname{rad}(\cE,\nabla)^{1/q}. $$
We prove \'etaleness in \S7.2. In \S7.3, using a description of the local structure of the moduli space in terms of quiver representations, we reduce the nondegeneracy of the fixed points to a question of weights in rigid cohomology.

\subsection{AI disclosure}
This project began in August 2023 with a brief discussion between the two authors at the ICBS Satellite Conference in Number Theory in Beijing. Most of the work was done in the spring of 2026. In May 2026, shortly after the release of OpenAI's GPT-5.5, we began using ChatGPT for the following purposes.

The idea for the proof of \Cref{polys} was obtained by discussions with ChatGPT. More precisely, we asked ChatGPT to describe the local structure of $\mathcal{O}_{M_{n}, x}$ at a non-stable point $x$. Only later did we realize that ChatGPT's answer was based on analogous work by Y. Toda \cite{Toda}, who used quiver representations to describe the local structure of the moduli space of semistable sheaves.

We also expected the analytification of our coarse moduli space $M_{n,K}$ to be the corresponding coarse moduli space in the category of rigid spaces. ChatGPT pointed out a gap in our argument and drew our attention to \cite{Maculan}, where the same question had been considered and left open. At the time, ChatGPT (GPT-5.5) was unable to resolve this question. We overcame this difficulty by working only with the Raynaud generic fiber.

We obtained the proofs of \Cref{radge} and \Cref{lemrad} through discussions with ChatGPT. We subsequently rewrote both proofs.

We cite \cite[1.1.2, 2.1.1, 2.1.4]{Kedlaya2} in \Cref{clpoint}. The cited reference contains some correctable errors, and ChatGPT helped us identify the correct formulations of the results we needed. In particular, ChatGPT suggested the footnote in the proof of \Cref{clpoint}.

We used ChatGPT to find the references \cite{AB01, KisinZhouWD, GR25, LeBruynProcesi, Ma2, Poineau2013, VdK}. We also used ChatGPT to proofread the manuscript, correct typographical errors and improve the wording.

We have made no other use of AI in this article.

\subsection*{Acknowledgement}
We thank G. Oh and K. Shimizu for helpful discussions. T. Abe wishes to thank K. Fujiwara for inspiring discussions. 
 This work was supported by the National Key R\&D Program of China (Grant  2024YFA1014700) and JSPS KAKENHI Grant Numbers 23K20202, 25K24618, 26H01993. 

\addtocontents{toc}{\protect\setcounter{tocdepth}{2}}

\section{General notation}
Unless otherwise specified, we use the following notation throughout this article.

Let $K$ be a complete discretely valued field of mixed characteristic $(0,p)$ with ring of integers $\mathfrak{o}_K$ and perfect residue field $\widetilde K$. We fix a uniformizer $\varpi$ of $\mathfrak{o}_K$ and normalize the absolute value on $K$ by $|p|=p^{-1}$. Put $\omega=p^{-1/(p-1)}$. From \S\ref{Versc} onward, we assume that $\widetilde K$ is finite and put $q=\#\widetilde K$.

For a valued field $L$, we denote its valuation ring by $L^\circ$ and its residue field by $\widetilde L$. If $L$ is a complete non-archimedean field with a nontrivial absolute value, we write $\Spa(L)$ for $\Spa(L,L^\circ)$. For an affinoid $K$-algebra $A$, we write $\Spa(A)$ for $\Spa(A,A^\circ)$. By a rigid space over $L$, we mean an adic space locally of finite type over $\Spa(L)$.

For an $\mathfrak{o}_K$-scheme $Y$ of finite type, we denote its generic and special fibers by $Y_K$ and $Y_{\widetilde K}$, respectively. We write $\mathfrak Y$ for the formal completion of $Y$ along $Y_{\widetilde K}$ and $\mathfrak Y_K$ or $\mathfrak Y_\eta$ for its Raynaud generic fiber.

Let $X$ be a smooth projective $\mathfrak{o}_K$-scheme of relative dimension $d$ with geometrically connected special fiber $X_{\widetilde K}$, and let $D=D_1+\cdots+D_m$ be a relative simple normal crossings divisor on $X$, where $D_{1,\widetilde K},\ldots,D_{m,\widetilde K}$ are the irreducible components of $D_{\widetilde K}$.

We fix a positive integer $r$ prime to $p$. We denote by $\mathscr X=X_{D/r}$ the $r$-th iterated root stack of $(X,D)$ and by $\pi:\mathscr X\to X$ the natural projection (see \S\ref{rootp}). Put $\mathscr D_i=(\pi^*D_i)_{\mathrm{red}}$ and $\mathscr D=\sum_{i=1}^m\mathscr D_i$.

We write $M_n=M_n(\mathscr X)$ for the moduli space of rank-$n$ parabolic connections constructed in Theorem~\ref{moduli} and $M_n^{\mathrm{an}}=(M_{n,K})^{\mathrm{an}}$ for the analytification of its generic fiber (see Corollary~\ref{analytic}). As above, $\mathfrak M_n$ denotes the formal completion of $M_n$ along its special fiber, and $\mathfrak M_{n,K}$ denotes the Raynaud generic fiber of $\mathfrak M_n$.

\section{Deligne's conjectures on counting $\ell$-adic local systems}

\subsection{Convergent log-connections} 
\subsubsection{}
Let $K$ be a complete discrete valuation field of mixed characteristic $(0,p)$ with ring of integers $\mathfrak{o}_K$ and perfect residue field $\widetilde{K}$. Starting from Section \ref{Versc}, we will assume that $\widetilde{K}$ is finite. 

Suppose that $X$ is a smooth projective scheme over $\mathfrak{o}_K$ with geometrically connected special fiber. Let $D=D_1+D_2+\cdots+D_m$ be a relative simple normal crossings divisor on $X$ over $\mathfrak{o}_K$, with each $D_i$ irreducible. Let $U=X-D$. Denote the log structure on $X$ associated to $D$ by $\mathcal{M}$. We denote the special fiber of $X$ by $X_{\widetilde{K}}$, and the Raynaud generic fiber of the formal completion of $X$ along its special fiber by $\mathfrak{X}_K$. We use analogous notation for $U_{\widetilde{K}}$, $D_{\widetilde{K}}$, $\mathfrak{U}_K$ and $\mathfrak{D}_K$.

Let
$$ \mathrm{Isoc}^{\dagger}(U/K) :=\mathrm{Isoc}^{\dagger}(U_{\widetilde{K}}/K) $$
be the category of overconvergent isocrystals defined in \cite{Berthelot}. In our setting, this is the category of coherent $j^{\dagger}\mathcal{O}_{\mathfrak{X}_K}$-modules equipped with a flat overconvergent connection relative to $K$, where $j:U_{\widetilde{K}}\hookrightarrow X_{\widetilde{K}}$ is the open immersion.

We will use the term coherent (resp. locally free) connection to mean a coherent (resp. locally free of finite rank) module equipped with a connection. Let $(\cE,\nabla)$ be a locally free connection on $\mathfrak{U}_K$ obtained by restricting an overconvergent isocrystal in $\mathrm{Isoc}^{\dagger}(U_{\widetilde{K}}/K)$. Let $D_{\mathrm{sing}}$ be the relative singular locus of $D$. For each $i$, let $U_i\subseteq X-D_{\mathrm{sing}}$ be an affine open subset containing the generic point of $D_{i,\widetilde{K}}$. By shrinking $U_i$, we may assume that
$$ D\cap U_i=D_i^\circ:=D_i\cap U_i $$
is defined by $t_i=0$ for some $t_i\in\Gamma(U_i,\cO_{U_i})$. Since $(\cE,\nabla)$ comes from an overconvergent isocrystal, there exists $0<\lambda<1$ such that $(\cE,\nabla)$ extends to a locally free connection on
$$ \{x\in\mathfrak{U}_{i,K}\mid |t_i(x)|\geq\lambda\}. $$
Let $L_i$ be the completed residue field at the unique Shilov boundary point of $\mathfrak{D}_{i,K}^{\circ}$. Using the product decomposition in the following remark, $(\cE,\nabla)$ induces a locally free connection $(\cE_{L_i},\nabla_{L_i})$ relative to $L_i$ on $\mathbf{A}_{L_i}^1[\lambda,1)$. For compatible choices, this construction is unchanged by shrinking $U_i$, after increasing $\lambda$ if necessary. The connection induces a differential operator $\nabla_{\partial_i}$ with respect to $\partial_i=\rmd/\rmd t_i$.

\begin{remark}
To see how one obtains this connection on $\mathbf{A}_{L_i}^1[\lambda,1)$, note that the tubular neighborhood $]D_{i,\widetilde{K}}^\circ[$ in $\mathfrak{U}_{i,K}$ is given by
$$
  ]D_{i,\widetilde{K}}^\circ[\ 
  = \{x\in\mathfrak{U}_{i,K}\mid |t_i(x)|<1\}.
$$ There is a noncanonical isomorphism $$ \{x\in\mathfrak{U}_{i,K}\mid |t_i(x)|\geq\lambda\} \cap \, ]D_{i,\widetilde{K}}^\circ[\, \cong \mathfrak{D}_{i,K}^{\circ}\times \mathbf{A}_K^1[\lambda,1), $$
under which $t_i$ is the coordinate on the annulus. Here $\mathbf{A}_K^1[\lambda,1)$ denotes the rigid annulus with radii in $[\lambda,1)$ over $K$. The desired connection is obtained by passing to the fiber over the Shilov boundary point of $\mathfrak{D}_{i,K}^{\circ}$.\end{remark}

\begin{definition}[{\cite[Definition 3.13]{Shiho}}]
We say that $(\cE_{L_i},\nabla_{L_i})$ satisfies the Robba condition if, for every $\rho\in[\lambda,1)$, the spectral norm
$$ |\nabla_{\partial_i}|_{\mathrm{sp},\rho} := \lim_{n\rightarrow+\infty} |\nabla_{\partial_i}^{\,n}|_{\rho}^{1/n} $$
is equal to the spectral norm $|\partial_i|_{\mathrm{sp},\rho}$ of the derivation $\partial_i=\rmd/\rmd t_i$ on the coefficient field. Here the operator norms are computed after extending scalars to the completion of $L_i(t_i)$ for the $\rho$-Gauss norm.

We say that an overconvergent isocrystal in $\mathrm{Isoc}^{\dagger}(U_{\widetilde{K}}/K)$ satisfies the Robba condition if, for every irreducible component $D_i$ of $D$, the above choices can be made so that the induced connection $(\cE_{L_i},\nabla_{L_i})$ satisfies the Robba condition.
\end{definition}

Let $(\cE_{L_i},\nabla_{L_i})$ be a finite free connection of rank $n$ on $\mathbf{A}_{L_i}^1[\lambda,1)$ satisfying the Robba condition. Christol and Mebkhout associate to it an exponent $\exp(\cE_{L_i},\nabla_{L_i})$ (see \cite[Th\'eor\`eme 11.3]{CM02}). We will only consider the case where this exponent admits a representative in $\bbZ_{(p)}^n$, where $\bbZ_{(p)}=\bbQ\cap\bbZ_p$. Since elements of $\bbZ_{(p)}$ and their pairwise differences are $p$-adically non-Liouville, the exponent can then be identified with a multiset of $n$ elements of $\bbZ_{(p)}/\bbZ$ (see \cite[Proposition 10.5]{CM02}). We say in this case that $(\cE_{L_i},\nabla_{L_i})$ has rational exponents.

We recall the following form of the Christol-Mebkhout theorem, which gives a concrete description of these exponents.

\begin{thm}[Christol-Mebkhout, {\cite[Th\'eor\`eme 12.1 and its proof]{CM02}}]
Suppose that $(\cE_{L_i},\nabla_{L_i})$ satisfies the Robba condition and has rational exponents. After increasing $\lambda$ if necessary, there exists a matrix $A_i\in \mathrm{Mat}_n(L_i)$ with eigenvalues in $\bbZ_{(p)}$ and an isomorphism
$$ (\cE_{L_i},\nabla_{L_i}) \cong \left( \cO_{\mathbf{A}_{L_i}^1[\lambda,1[}^{\, n}, \mathrm{d}+A_i\frac{\mathrm{d}t_i}{t_i} \right). $$
If $\alpha_1,\ldots,\alpha_n$ are the eigenvalues of $A_i$, counted with multiplicity, then
$$ \exp(\cE_{L_i},\nabla_{L_i}) = \{\alpha_1+\bbZ,\ldots,\alpha_n+\bbZ\}, $$
where the right-hand side is regarded as a multiset.
\end{thm}

In particular, $(\cE_{L_i},\nabla_{L_i})$ extends to the locally free log-connection
$$ \left( \cO_{\mathbf{A}_{L_i}^1[0,1[}^{\,n}, \mathrm{d}+A_i\frac{\mathrm{d}t_i}{t_i} \right) $$
on $\mathbf{A}_{L_i}^1[0,1[$, with a logarithmic pole at $t_i=0$. Its residue at $t_i=0$ is $A_i$, so the exponents are the eigenvalues of this residue, counted with multiplicity and taken modulo $\bbZ$.

\begin{definition}\label{tame}
We say that an overconvergent isocrystal in $\mathrm{Isoc}^{\dagger}(U_{\widetilde{K}}/K)$ is tame if it satisfies the Robba condition and has exponent classes in $\mathbb{Z}_{(p)}/\mathbb{Z}$ along every irreducible component of $D_{\widetilde{K}}$.

Let $\mathrm{Isoc}^{\dagger,\mathrm{t}}(U_{\widetilde{K}}/K)$ be the full subcategory of $\mathrm{Isoc}^{\dagger}(U_{\widetilde{K}}/K)$ consisting of tame overconvergent isocrystals.
\end{definition}

A log-$\nabla$-module on $(\mathfrak{X}_K,\mathfrak{D}_K)$ is a locally free $\cO_{\mathfrak{X}_K}$-module of finite rank equipped with a flat log-connection
$$ \nabla: \cE\longrightarrow \cE\otimes_{\cO_{\mathfrak{X}_K}} \Omega^1_{\mathfrak{X}_K/K}(\log\mathfrak{D}_K). $$
Let $(\cE,\nabla)$ be a log-$\nabla$-module on $(\mathfrak{X}_K,\mathfrak{D}_K)$. We denote by
$$ \res_i(\nabla)\in \End_{\cO_{\mathfrak{D}_{i,K}}} \bigl(\cE|_{\mathfrak{D}_{i,K}}\bigr) $$
the residue of $\nabla$ along $\mathfrak{D}_{i,K}$. Following \cite[pp.~471-472]{Shiho}, we define the exponents of $(\cE,\nabla)$ along $D_i$ to be the roots in $\widebar{K}$ of the minimal monic polynomial in $K[T]$ annihilating $\res_i(\nabla)$.

A log-$\nabla$-module on $(\mathfrak{X}_K,\mathfrak{D}_K)$ restricts to an ordinary $\nabla$-module on any strict neighborhood $V\subseteq\mathfrak{X}_K-\mathfrak{D}_K$ of $\mathfrak{U}_K$. We use the following definition of Shiho (see \cite[Definition 3.4]{Shiho}).

\begin{definition}
A log-$\nabla$-module on $(\mathfrak{X}_K,\mathfrak{D}_K)$ is called convergent if its restriction to some strict neighborhood of $\mathfrak{U}_K$ in $\mathfrak{X}_K-\mathfrak{D}_K$ comes from an overconvergent isocrystal in $\mathrm{Isoc}^{\dagger}(U_{\widetilde{K}}/K)$.
\end{definition}

The proofs of \cite[Lemma 6.3.4 and Theorem 6.4.1]{Kedlaya1} give the following criterion.

\begin{thm}\label{converge}
A log-$\nabla$-module $(\cE,\nabla)$ on $(\mathfrak{X}_K,\mathfrak{D}_K)$ is convergent if and only if its restriction to $\mathfrak{U}_K$ comes from a convergent isocrystal on $U_{\widetilde{K}}/K$.
\end{thm}

\begin{proof}
The forward implication follows from the definition. For the converse, we work locally in formal coordinates adapted to $D$. Since $U_{\widetilde{K}}$ is dense in $X_{\widetilde{K}}$, restriction to its tube preserves the spectral norm of regular functions. The argument of \cite[Lemma 6.3.4]{Kedlaya1} therefore shows that convergence on $\mathfrak{U}_K$ implies convergence of the logarithmic Taylor stratification. The construction in the proof of \cite[Theorem 6.4.1]{Kedlaya1} then gives a convergent log-isocrystal realizing $(\cE,\nabla)$, whose restriction defines the required overconvergent isocrystal.
\end{proof}

We have the following theorem on the extension of tame overconvergent isocrystals to log-connections. It is a special case of \cite[Proposition 3.5, Theorem 3.16 and Remark 3.17]{Shiho}, together with \cite[Proposition 3.14 and Remark 3.15]{Shiho}.

\begin{thm}[Shiho]\label{Shi}
Fix a section $$\tau=\prod_{i=1}^m\tau_i: (\bbZ_{(p)}/\bbZ)^m\longrightarrow\bbZ_{(p)}^m
$$
of the canonical projection. The restriction functor establishes an equivalence of categories between the category of convergent log-$\nabla$-modules on $(\mathfrak{X}_K,\mathfrak{D}_K)$ whose exponents along $D_i$ lie in $\tau_i(\bbZ_{(p)}/\bbZ)$ for every $i$, and the category $\mathrm{Isoc}^{\dagger,\mathrm{t}}(U_{\widetilde{K}}/K)$.

Under this equivalence, an overconvergent isocrystal has exponents along $D_i$ contained in a subset $\Sigma_i\subseteq\bbZ_{(p)}/\bbZ$ if and only if the corresponding log-$\nabla$-module has exponents along $D_i$ contained in $\tau_i(\Sigma_i)$.
\end{thm}

The extension of a tame overconvergent isocrystal to a log-$\nabla$-module depends on the choice of $\tau$. Once $\tau$ is fixed, the extension is uniquely determined up to unique isomorphism compatible with restriction.

We have the following corollary of Theorems \ref{Shi} and \ref{converge}.

\begin{cor}
Under the hypotheses of Theorem \ref{Shi}, let $V\subseteq\mathfrak{X}_K-\mathfrak{D}_K$ be a strict neighborhood of $\mathfrak{U}_K$. The functor
$$ (\cE,\nabla)\longmapsto j^\dagger\bigl((\cE,\nabla)|_V\bigr) $$
establishes an equivalence of categories between the category of log-$\nabla$-modules on $(\mathfrak{X}_K,\mathfrak{D}_K)$ whose restrictions to $\mathfrak{U}_K$ come from convergent isocrystals on $U_{\widetilde{K}}/K$ and whose exponents along $D_i$ lie in $\tau_i(\bbZ_{(p)}/\bbZ)$ for every $i$, and the category $\mathrm{Isoc}^{\dagger,\mathrm{t}}(U_{\widetilde{K}}/K)$. Here $j^\dagger$ denotes passage to the overconvergent germ along $\mathfrak{U}_K$.
\end{cor}

\subsubsection{Frobenius pullback.}

Put $q=p^s$. Assume that the $q$-power Frobenius automorphism of $\widetilde{K}$ lifts to an automorphism $\sigma$ of $\mathfrak{o}_K$, and hence of $K$. The absolute $q$-power Frobenius of the logarithmic special fiber, together with $\sigma$, induces a pullback functor on locally free log convergent isocrystals. Via \cite[Proposition 3.5]{Shiho}, we obtain a Frobenius pullback functor, denoted by $F^*$, on convergent log-$\nabla$-modules on $(\mathfrak{X}_K,\mathfrak{D}_K)$. For exponents in $\bbZ_{(p)}$, Frobenius pullback multiplies the exponents by $q$.

Let
$$ \tau=\prod_{i=1}^m\tau_i: (\bbZ_{(p)}/\bbZ)^m\longrightarrow\bbZ_{(p)}^m $$
be a section as in Theorem \ref{Shi}. Since multiplication by $q$ is an automorphism of $\bbZ_{(p)}/\bbZ$, the map
$$ \tau^{[q]}(\beta):=q\tau(q^{-1}\beta) $$
is again a section of the canonical projection, with image $q\operatorname{Im}(\tau)$. For a tame overconvergent isocrystal $\cE$, denote by $\cE_\tau$ and $\cE_{q\tau}$ its convergent logarithmic extensions with exponents in $\operatorname{Im}(\tau)$ and $q\operatorname{Im}(\tau)$, respectively. Thus $\cE_{q\tau}=\cE_{\tau^{[q]}}$.

\begin{cor}\label{frobenius-extension}
A tame overconvergent isocrystal $\cE$ admits a Frobenius structure if and only if
$$ F^*\cE_\tau\cong\cE_{q\tau}. $$
More precisely, restriction induces a bijection between isomorphisms $F^*\cE_\tau\cong\cE_{q\tau}$ and Frobenius structures $F^*\cE\cong\cE$.
\end{cor}

\begin{proof}
An isomorphism $F^*\cE_\tau\cong\cE_{q\tau}$ restricts to a Frobenius structure on $\cE$. Conversely, a Frobenius structure on $\cE$ identifies the restrictions of $F^*\cE_\tau$ and $\cE_{q\tau}$. Both log-connections have exponents in $q\operatorname{Im}(\tau)$. By the full faithfulness in Theorem \ref{Shi}, this identification extends uniquely to an isomorphism $F^*\cE_\tau\cong\cE_{q\tau}$.
\end{proof}

Write $\res$ for the restriction functor in Theorem \ref{Shi}, and $\operatorname{Ext}_\tau$ for its quasi-inverse. We will also use the functor
$$ F_\tau^* := \operatorname{Ext}_\tau\circ F^*\circ\res, $$
which acts on convergent log-$\nabla$-modules with exponents in $\operatorname{Im}(\tau)$.

We now introduce notation for extensions of coefficients. For a more detailed discussion, we refer the reader to \cite[\S 1.4]{Abe}. Let $K'/K$ be a finite extension, endowed with the unique extension of the valuation of $K$, and let $\widetilde{K}'$ denote its residue field. We denote by
$$ \mathrm{Isoc}^{\dagger}(U_{\widetilde{K}}/K)\otimes_K K' $$
the category of pairs $(E,\lambda)$, where $E\in\mathrm{Isoc}^{\dagger}(U_{\widetilde{K}}/K)$ and $\lambda:K'\rightarrow\operatorname{End}(E)$ is a homomorphism of $K$-algebras. Morphisms are morphisms of overconvergent isocrystals that commute with the $K'$-actions.

Finite extension of coefficients gives a canonical equivalence
$$ \mathrm{Isoc}^{\dagger}(U_{\widetilde{K}}/K)\otimes_K K' \cong \mathrm{Isoc}^{\dagger}(U_{\widetilde{K}'}/K'), $$
where $U_{\widetilde{K}'}$ is the base change of $U_{\widetilde{K}}$ to $\widetilde{K}'$; cf. \cite[Lemma 1.4.11]{Abe}. We define the rank, the Robba condition, and the exponents of an overconvergent isocrystal with coefficients in $K'$ using the corresponding object on the right-hand side.

\begin{prop}\label{extension-coefficients}
Fix a section $\tau$ as in Theorem \ref{Shi}. For every finite extension $K'/K$, restriction induces an equivalence between the category of convergent log-$\nabla$-modules on $(\mathfrak{X}_{K'},\mathfrak{D}_{K'})$ with exponents normalized by $\tau$ and the category
$$ \mathrm{Isoc}^{\dagger,\mathrm{t}} (U_{\widetilde{K}}/K)\otimes_K K'. $$
Here every irreducible component lying over $D_i$ is assigned the section $\tau_i$. In particular, this equivalence preserves irreducibility.
\end{prop}

\begin{proof}
Apply Theorem \ref{Shi} after extension of the coefficient field to $K'$.
\end{proof}

If an automorphism $\sigma_{K'}$ of $K'$ extending $\sigma$ has been chosen, Frobenius pullback extends to objects with coefficients in $K'$ by
$$ F^*(E,\lambda) = \left( F^*E,\, a\longmapsto F^*\bigl(\lambda(\sigma_{K'}^{-1}(a))\bigr) \right). $$
With this convention, Proposition \ref{extension-coefficients} also gives an equivalence between objects with Frobenius structures, using $F_\tau^*$ on the logarithmic side.

\subsection{Application to the counting of  $\ell$-adic local systems}
\subsubsection{Application to counting $\ell$-adic sheaves} 

The existence of crystalline companions for irreducible $\ell$-adic local systems with determinant of finite order was proved by Abe for curves \cite[Theorem 4.4.1]{Abe}, and by Kedlaya in arbitrary dimension \cite[Theorem 0.1.1(vi)]{KedlayaCompanionsII}. The existence of \'etale companions of overconvergent $F$-isocrystals in higher dimensions was proved by Abe-Esnault and Kedlaya \cite{AbeEsnault,KedlayaCompanionsI}. We will use the case of curves, together with compatibility of local monodromy.

For the remainder of this subsection, let $C$ be a smooth, projective, and geometrically connected curve over $\bbF_q$, and let $S$ be a finite set of closed points of $C$, viewed as a reduced closed subscheme. Put $U=C-S$.

Let $W=W(\bbF_q)$ and $K=\operatorname{Frac}(W)$. Fix an algebraic closure $\widebar{\bbQ}_p$ of $K$, and identify its residue field with $\widebar{\bbF}_q$. On the $p$-adic side, Frobenius pullback is extended linearly to the coefficient field; thus $\sigma=\mathrm{id}$ on $K$, and we use the identity on its coefficient extensions.

Put
$$ \widebar{C}=C\otimes_{\bbF_q}\widebar{\bbF}_q, \qquad \widebar{S}=S\otimes_{\bbF_q}\widebar{\bbF}_q, \qquad \widebar{U}=\widebar{C}-\widebar{S}. $$
For each $x\in\widebar{S}$, choose a tame $\widebar{\bbQ}_\ell$-local system $\mathscr{R}_x$ of rank $n$ on
$$ \widebar{C}_{(x)}^* = \widebar{C}_{(x)}-\{x\}, $$
where $\widebar{C}_{(x)}$ is the henselisation of $\widebar{C}$ at $x$. Write $\mathscr{R}=(\mathscr{R}_x)_{x\in\widebar{S}}$.

Let $E_n(\mathscr{R})$ be the set of isomorphism classes of irreducible $\widebar{\bbQ}_\ell$-local systems $\mathscr{L}$ of rank $n$ on $\widebar{U}$ such that
$$ \mathscr{L}|_{\widebar{C}_{(x)}^*} \cong\mathscr{R}_x $$
for every $x\in\widebar{S}$.

Let $\Frob$ denote the endomorphism of $\widebar{C}$ obtained by base change from the $q$-power Frobenius of $C$. Suppose that
\begin{equation}\label{02}
\Frob^*\mathscr{R}_{\Frob(x)} \cong\mathscr{R}_x
\end{equation}
for every $x\in\widebar{S}$. Then $\Frob^*$ induces a permutation of $E_n(\mathscr{R})$. This condition also implies that every $\mathscr{R}_x$ is quasi-unipotent.

Let $\Weil(U)\otimes\widebar{\bbQ}_\ell$ be the category of smooth $\widebar{\bbQ}_\ell$-Weil sheaves on $U$. Let $F$ be the $q$-power Frobenius morphism of $U$, and let $\FIsoc^\dagger(U)\otimes\widebar{\bbQ}_p$ be the category of overconvergent $F$-isocrystals on $U$ with coefficients in $\widebar{\bbQ}_p$.

The following form of the companion correspondence follows from Abe's theorem by constant twists.

\begin{thm}[Abe]\label{companions-curves}
Fix an isomorphism
$$ \iota:\widebar{\bbQ}_\ell \xrightarrow{\sim}\widebar{\bbQ}_p. $$
There is a unique bijection between the isomorphism classes of irreducible objects of $\Weil(U)\otimes\widebar{\bbQ}_\ell$ and those of $\FIsoc^\dagger(U)\otimes\widebar{\bbQ}_p$ such that, at every closed point of $U$, the Frobenius characteristic polynomials of corresponding objects agree under $\iota$.
\end{thm}

\begin{proof}
For objects with determinant of finite order, this follows from \cite[Theorems 4.4.1 and 4.4.5]{Abe}. Every irreducible object admits a constant twist whose determinant has finite order; see \cite[Lemma 2.4]{KedlayaCompanionsI}. Applying the finite-order determinant case and twisting back gives the assertion. Uniqueness follows from the uniqueness of irreducible companions.
\end{proof}

\begin{remark}
The correspondence also preserves geometric irreducibility. On the $\ell$-adic side, this means irreducibility after restriction to $\widebar{U}$; on the $p$-adic side, it means irreducibility after forgetting Frobenius in
$$ \mathrm{Isoc}^{\dagger}(U/K) \otimes_K\widebar{\bbQ}_p. $$
Indeed, geometric irreducibility is equivalent to irreducibility after every finite extension of the field of constants, and the companion correspondence is compatible with these extensions; see \cite[Remark 2.27]{KedlayaCompanionsI}.
\end{remark}

Recall that an $\ell$-adic local system on $\widebar{U}$ is tame if its monodromy representation factors through the tame fundamental group.

\begin{thm}[Kedlaya]\label{companions-tame}
Under the correspondence of Theorem \ref{companions-curves}, an irreducible Weil sheaf is tame if and only if its overconvergent $F$-isocrystal companion is tame in the sense of Definition \ref{tame}.
\end{thm}

\begin{proof}
Companions have the same Swan conductor at every point of $S$, by \cite[Proposition 3.17]{KedlayaCompanionsI}. Consequently, tameness is preserved; see also \cite[Corollary 3.15]{KedlayaCompanionsI}. In the crystalline setting, the resulting notion of tame local monodromy agrees with Definition \ref{tame} by the local classification and \cite[Proposition 3.14 and Remark 3.15]{Shiho}.
\end{proof}

\subsubsection{Matching monodromy representations}

Choose a lift $(C_W,S_W)$ of $(C,S)$, where $C_W$ is a smooth projective curve over $W$ and $S_W$ is a relative finite \'etale divisor. Let $(C_K,S_K)$ be its generic fiber, and denote the associated rigid analytic spaces by $(\mathfrak{C}_K,\mathfrak{S}_K)$.

Let $\widebar{\eta}$ be a geometric point over the generic point of $\widebar{C}$. For each $x\in\widebar{S}$, put
$$ \mathrm{I}_x^{\mathrm{t}} := \pi_1(\widebar{C}_{(x)}^*,\widebar{\eta})^{\mathrm{t}}. $$ The tame inertia group is isomorphic to $$ \widehat{\bbZ}^{\,p'}(1) := \varprojlim_{\substack{d\geq 1\\(d,p)=1}} \mu_d(\widebar{\bbF}_q), $$
where the positive integers prime to $p$ are ordered by divisibility, and, for $d\mid m$, the transition map is
$$ \mu_m(\widebar{\bbF}_q)\longrightarrow \mu_d(\widebar{\bbF}_q), \qquad \zeta\longmapsto\zeta^{m/d}. $$
Thus $\mathscr{R}_x$ corresponds to a continuous representation of $\mathrm{I}_x^{\mathrm{t}}$ of rank $n$.

Choose a uniformizer $T$ in $\cO_{\widebar{C},x}^{h}$. Kummer theory gives a pairing
\begin{equation}\label{Kummer}
\bbZ_{(p)}/\bbZ\times\mathrm{I}_x^{\mathrm{t}} \longrightarrow\widebar{\bbF}_q^\times.
\end{equation}
For $\alpha=a/d\bmod\bbZ$, with $(d,p)=1$, it is given by
$$ (\alpha,g)\longmapsto \frac{g(T^{a/d})}{T^{a/d}}, $$
where $T^{a/d}$ is chosen in the separable closure of the local field. This pairing is independent of the choice of the root, the representative of $\alpha$, and the uniformizer $T$.

Composing with the Teichm\"uller lifting
$$ \widebar{\bbF}_q^\times \longrightarrow (K^{\mathrm{ur}})^\times $$
gives a homomorphism
\begin{equation}\label{canep}
\varepsilon: \bbZ_{(p)}/\bbZ \longrightarrow \operatorname{Hom}_{\mathrm{cont}} \bigl(\mathrm{I}_x^{\mathrm{t}}, (K^{\mathrm{ur}})^\times\bigr).
\end{equation}
Its image consists of the finite-order tame characters.

Put
$$ K_0:=\widehat{K^{\mathrm{ur}}}. $$
We also write $T$ for a lift of the local parameter to the formal disc above $x$. The Robba ring $\mathcal{R}:=\mathcal{R}_{K_0}$ consists of Laurent series
$$ f(T)=\sum_{j\in\bbZ}a_jT^j, \qquad a_j\in K_0, $$
that converge on an annulus $\mathbf{A}_{K_0}^1[\rho,1)$ for some $0<\rho<1$ depending on $f$.

The bounded Robba ring $\cE^\dagger\subseteq\mathcal{R}$ consists of those series for which
$$ |f|_1:=\sup_{j\in\bbZ}|a_j|<\infty. $$
It is a henselian discretely valued field for the $1$-Gauss norm, with residue field $\widebar{\bbF}_q((T))$. For every finite separable extension $L/\widebar{\bbF}_q((T))$, there is a unique, up to isomorphism, finite unramified extension $\cE^\dagger(L)/\cE^\dagger$ with residue field $L$. Put
$$ \mathcal{R}(L) := \mathcal{R}\otimes_{\cE^\dagger}\cE^\dagger(L). $$
If $L/\widebar{\bbF}_q((T))$ is Galois, these extensions carry the natural action of $\operatorname{Gal}(L/\widebar{\bbF}_q((T)))$. The derivation $\partial=\rmd/\rmd T$ extends uniquely to them; see \cite[\S\S 3.2.1-3.2.2]{Marmora}.

Let $\mathcal{M}$ be a finite free $\mathcal{R}$-module of rank $n$, equipped with a connection
$$ \nabla:\mathcal{M}\longrightarrow\mathcal{M}\,\rmd T. $$
Assume that $\mathcal{M}$ satisfies the Robba condition on an annulus $\mathbf{A}_{K_0}^1[\rho,1[$ on which it is defined, and that its exponents lie in $\bbZ_{(p)}/\bbZ$. These conditions hold for the local differential modules associated to tame overconvergent isocrystals.

By the theorem of Christol-Mebkhout \cite[Th\'eor\`eme 12.1 and its proof]{CM02}, there is an isomorphism
$$ (\mathcal{M},\nabla) \cong \left(\mathcal{R}^n,\rmd+J\frac{\rmd T}{T}\right), $$
where $J\in\operatorname{Mat}_n(K_0)$ is in Jordan canonical form. Its eigenvalues can be chosen to be the representatives of $\exp(\mathcal{M})$ in any fixed section of $\bbZ_{(p)}\rightarrow\bbZ_{(p)}/\bbZ$.

Choose an integer $e$ prime to $p$ such that
$$ \exp(\mathcal{M}) \subseteq \frac{1}{e}\bbZ/\bbZ, $$ and put $$ \mathcal{B}_e := \mathcal{R}[T^{1/e}][\log T]. $$
Here $\log T$ is a formal variable, and the derivation is extended by
$$ \partial(T^{1/e})=\frac{1}{e}T^{1/e-1}, \qquad \partial(\log T)=T^{-1}. $$ The space of horizontal sections $$ V_{\mathcal{M}} := \bigl(\mathcal{B}_e\otimes_{\mathcal{R}} \mathcal{M}\bigr)^{\nabla=0} $$
is a $K_0$-vector space of dimension $n$. Enlarging $e$ gives the same horizontal space under the natural identification.

The tame inertia group acts on $\mathcal{B}_e$ by
$$ g(T^{a/e}) = \varepsilon(a/e)(g)T^{a/e}, \qquad g(\log T)=\log T, $$
and acts trivially on $\mathcal{M}$. This action commutes with the connection and induces a representation
$$ \rho_{\mathcal{M}}: \mathrm{I}_x^{\mathrm{t}} \longrightarrow \operatorname{GL}(V_{\mathcal{M}}). $$

Let $\delta$ be the derivation of $\mathcal{B}_e$ that annihilates $\mathcal{R}[T^{1/e}]$ and satisfies $\delta(\log T)=1$. It commutes with the connection and induces an endomorphism
$$ N := (\delta\otimes 1)|_{V_{\mathcal{M}}}. $$
This is the monodromy operator, with the convention of \cite[\S 3.2]{Marmora}.

\begin{prop}\label{localmonodromy}
The representation $\rho_{\mathcal{M}}$ has finite image and is semisimple. With multiplicities, it is isomorphic to
$$ \bigoplus_{\alpha\in\exp(\mathcal{M})} \varepsilon(-\alpha). $$
Moreover, $N$ is nilpotent and commutes with $\rho_{\mathcal{M}}$. If $J=J_{\mathrm{s}}+J_{\mathrm{n}}$ is the Jordan decomposition of the constant matrix above, then $N$ is represented by $-J_{\mathrm{n}}$ in the corresponding horizontal basis.
\end{prop}

\begin{proof}
A horizontal fundamental matrix is
$$ Y = T^{-J_{\mathrm{s}}} \exp(-J_{\mathrm{n}}\log T). $$
The exponential is a polynomial in $\log T$ because $J_{\mathrm{n}}$ is nilpotent. The assertions follow by applying the inertia action and $\delta$ to this matrix.
\end{proof}

We next compare this local normal form with the residue of a logarithmic extension.

\begin{prop}\label{reslt}
Let $(\cE,\nabla)$ be a convergent log-$\nabla$-module on $(\mathfrak{C}_{K_0},\mathfrak{S}_{K_0})$. For $x\in\widebar{S}$, let $x_{K_0}$ be the corresponding point of $\mathfrak{S}_{K_0}$, and suppose that the exponents at $x_{K_0}$ lie in $\tau_x(\bbZ_{(p)}/\bbZ)$ for a fixed section $\tau_x$. Put
$$ A_x:=\res_{x_{K_0}}(\nabla). $$
On the open unit disc above $x$, the log-connection is isomorphic to
$$ \left( \cO_{\mathbf{A}_{K_0}^1[0,1[} \otimes_{K_0}\cE|_{x_{K_0}}, \, d+A_x\frac{\rmd T}{T} \right). $$
Consequently, the conjugacy class of $A_x$ agrees with that of the constant matrix in the local normal form normalized by $\tau_x$.
\end{prop}

\begin{proof}
The set $\tau_x(\bbZ_{(p)}/\bbZ)$ satisfies the conditions {\rm (NID)} and {\rm (NLD)} of \cite[Definition 1.8]{Shiho}. The restriction to the disc is log-convergent, and hence is $\tau_x(\bbZ_{(p)}/\bbZ)$-unipotent by \cite[Proposition 2.12]{Shiho}. The assertion follows from \cite[Corollary 1.15]{Shiho}, applied to the constant extension functor of \cite[Definition 1.5]{Shiho}.
\end{proof}

These constructions are compatible with finite extensions of the coefficient field.

For an overconvergent $F$-isocrystal $\cE$ on $U$ and a closed point $v\in S$, the local arithmetic differential module defines a Weil-Deligne representation $\operatorname{WD}_v(\cE)$ of $W_{\kappa(v)((T))}$; see \cite[\S 3.4]{Marmora}. In the tame case, its inertia representation and monodromy operator recover the pair constructed above after extension to a common complete coefficient field.

\begin{thm}\label{companions-local}
Let $\mathscr{L}$ and $\cE$ be corresponding irreducible objects under Theorem \ref{companions-curves}. For every $v\in S$, there is an isomorphism
$$ \operatorname{WD}_v(\cE)^{\mathrm{F\text{-}ss}} \cong \iota_* \left( \operatorname{WD}_v(\mathscr{L})^{\mathrm{F\text{-}ss}} \right), $$
where $\mathrm{F\text{-}ss}$ denotes Frobenius semisimplification. In particular, the inertia representations, together with their nilpotent monodromy operators, agree under $\iota$.
\end{thm}

\begin{proof}
After a constant twist, we may assume that the determinants have finite order. Local-global compatibility for the Langlands correspondences of Lafforgue and Abe identifies the two Frobenius-semisimplified Weil-Deligne representations with the local parameter of the same cuspidal automorphic representation; see \cite[Theorem 4.4.5 and its proof]{KisinZhouWD}. Twisting back gives the assertion.
\end{proof}

Fix a section $\tau$ as above, and write $\tau_x$ for the section assigned to the point $x\in\widebar{S}$.

\begin{definition}\label{log-local-type}
Write the tame quasi-unipotent local system $\mathscr{R}_x$ in the form
$$ \mathscr{R}_x \cong \bigoplus_{\chi,j}\chi\otimes U_{k_{\chi,j}}, $$
where $\chi$ ranges over finite-order tame characters and $U_k$ denotes the indecomposable unipotent tame local system of rank $k$. For each $\chi$, let $\alpha_\chi\in\bbZ_{(p)}/\bbZ$ be determined by
$$ \varepsilon(-\alpha_\chi)=\iota\circ\chi. $$
We define $\log_\tau(\mathscr{R}_x)$ to be the conjugacy class of
$$ \bigoplus_{\chi,j} J_{k_{\chi,j}}\bigl(\tau_x(\alpha_\chi)\bigr), $$
where $J_k(a)$ denotes the Jordan block of size $k$ with eigenvalue $a$. We write
$$ \log_\tau(\mathscr{R}) = \bigl(\log_\tau(\mathscr{R}_x)\bigr)_{x\in\widebar{S}}. $$
\end{definition}

Thus $\log_\tau(\mathscr{R}_x)$ records both the semisimple characters and the unipotent Jordan blocks of $\mathscr{R}_x$.

Put
$$ C_{\widebar{\bbQ}_p} = C_K\otimes_K\widebar{\bbQ}_p, \qquad S_{\widebar{\bbQ}_p} = S_K\otimes_K\widebar{\bbQ}_p. $$
We call a log-connection on $(C_{\widebar{\bbQ}_p},S_{\widebar{\bbQ}_p})$ convergent if it descends to a finite extension $K'/K$ and its rigid analytification over $K'$ is convergent.

Proposition \ref{extension-coefficients} identifies convergent log-$\nabla$-modules on $(C_{\widebar{\bbQ}_p},S_{\widebar{\bbQ}_p})$ with exponents normalized by $\tau$ with objects of
$$ \mathrm{Isoc}^{\dagger,\mathrm{t}}(U/K) \otimes_K\widebar{\bbQ}_p. $$
Here extension to $\widebar{\bbQ}_p$ is understood as the $2$-colimit over finite coefficient extensions. We use $F_\tau^*$ for the Frobenius functor transported through this equivalence.

We conclude with the following theorem.

\begin{thm}\label{clc}
For every integer $k\geq 1$, there is a bijection between
$$ E_n(\mathscr{R})^{(\Frob^*)^k} $$
and the set of isomorphism classes of convergent log-$\nabla$-modules $(\cE,\nabla)$ of rank $n$ on $(C_{\widebar{\bbQ}_p},S_{\widebar{\bbQ}_p})$ satisfying the following conditions:
\begin{enumerate}
\item
The associated overconvergent isocrystal is irreducible.
\item
For every $x\in\widebar{S}$, the residue at the corresponding point of $S_{\widebar{\bbQ}_p}$ belongs to the conjugacy class $\log_\tau(\mathscr{R}_x)$.
\item
There is an isomorphism (the isomorphism itself is not part of the datum)
$$ (F_\tau^*)^k(\cE,\nabla)\cong(\cE,\nabla). $$
\end{enumerate}
\end{thm}

\begin{proof}
Recall that a Weil structure over $\bbF_{q^k}$ on an irreducible local system $\mathscr{L}$ on $\widebar{U}$ is an isomorphism $(\Frob^*)^k\mathscr{L}\cong\mathscr{L}$. Any two such structures differ by a constant twist (see \cite[Lemma~2.1.2]{Yu}).

By Theorem~\ref{companions-curves} applied over $\bbF_{q^k}$, we have a bijection between the isomorphism classes of geometrically irreducible Weil sheaves on $U_{\bbF_{q^k}}$ and those of geometrically irreducible overconvergent $F$-isocrystals on $U_{\bbF_{q^k}}$. This bijection is compatible with constant twists and, by Theorems~\ref{companions-tame} and~\ref{companions-local}, preserves tame local monodromy.

On the other hand, by extension of coefficients as in \S3.1, giving an overconvergent $F$-isocrystal on $U_{\bbF_{q^k}}$ with coefficients in $\widebar{\bbQ}_p$ amounts to giving an object
$$ \cE\in\mathrm{Isoc}^{\dagger}(U/K)\otimes_K\widebar{\bbQ}_p $$
together with an isomorphism $(F^*)^k\cE\cong\cE$. If $\cE$ is irreducible, any two such isomorphisms differ by a nonzero scalar. Thus, taking the quotient by constant twists on both sides, we obtain the desired bijection by applying $\operatorname{Ext}_\tau$ and rigid GAGA (\Cref{GAGA} with $r=1$).

Indeed, by Proposition~\ref{reslt} and Definition~\ref{log-local-type}, the condition on local monodromy translates into {\rm (2)}, while {\rm (3)} follows from the definition of $F_\tau^*$.
\end{proof}

\section{Parabolic connections and iterated root stack}
\subsection{Parabolic connections}
\subsubsection{Setup}
Let ${\widetilde{K}}$ be a perfect field of characteristic $p$. Let $X_{{\widetilde{K}}}$ be a smooth projective geometrically connected scheme over ${\widetilde{K}}$. Let $D_{\widetilde{K}}$ be a simple normal crossing divisor over ${\widetilde{K}}$ on $X_{\widetilde{K}}$. Suppose that 
$$ D_{{\widetilde{K}}}=D_{1,{\widetilde{K}}}+\cdots+D_{m,{\widetilde{K}}} $$
is a decomposition of $D_{\widetilde{K}}$ into irreducible components. 

Let $K$ be a complete discretely valued field of mixed characteristic $(0,p)$ with ring of integers $\mathfrak{o}_K$ and residue field ${\widetilde{K}}$.  Suppose that there is a smooth projective $\mathfrak{o}_K$-scheme  $X$  lifting $X_{{\widetilde{K}}}$, and
$$ D=D_1+\cdots+D_m $$
an $\mathfrak{o}_K$-relative simple normal crossings divisor in $X$ lifting $D_{{\widetilde{K}}}$. 

We will need the following proposition applied to intersections of $D_i$. 
\begin{prop}\label{Stein}
Let $Z$ be a smooth proper scheme over the ring $\mathfrak{o}_K$. Then there is a bijection between irreducible components of the generic fiber $Z_K$ and those of the special fiber $Z_{{\widetilde{K}}}$. 
\end{prop}
\begin{proof}
Consider the Stein factorization
$$ Z\longrightarrow T :=\operatorname{Spec}H^0(Z,\cO_Z) \longrightarrow\operatorname{Spec}\mathfrak{o}_K. $$
Then $T$ is finite \'etale over $\mathfrak{o}_K$ and $Z\rightarrow T$ has geometrically connected fibers. These fibers are smooth, hence geometrically irreducible. Because $\mathfrak{o}_K$ is henselian, we have a decomposition of $T$ into irreducible components
$$ T=\coprod_{a=1}^c\operatorname{Spec}R_a, $$
where each $R_a$ is a finite \'etale local $\mathfrak{o}_K$-algebra, hence a discrete valuation ring. In particular, each $R_a$ has a unique generic point and unique closed point. The decomposition of $T$ induces a decomposition of $Z$ into irreducible components over $\mathfrak{o}_K$. The special fiber of each irreducible component is geometrically irreducible over the residual field of $R_a$, hence is irreducible. The generic fiber of each irreducible component is open and hence is itself irreducible. This proves the proposition. 
\end{proof}

\subsubsection{Parabolic sheaves and parabolic connections}
Let $\kappa$ be a field and $s:\Spec(\kappa)\to \Spec(\mathfrak{o}_K)$ be a point.   Put $X_s=X\otimes_{\Spec(\mathfrak{o}_K)} s$ and $D_s=D\otimes_{\Spec(\mathfrak{o}_K)} s$.

We fix a positive integer $r\in \mathbb{N}^\ast$ coprime to $p$ from now on.  

\begin{definition}\label{parabolic-sheaf}
We define a partial order on $(1/r)\mathbb{Z}^m$ by requiring that $$(\alpha_1, \ldots, \alpha_m)\leq (\beta_1, \ldots, \beta_m)$$ if and only if $\alpha_i\leq \beta_i$ for all $i$. A parabolic sheaf on $(X_s,D_s)$ with parabolic weights in $(1/r)\mathbb{Z}^m$ is a collection $ \mathcal{E}_\bullet = \{\mathcal{E}_{ \alpha}\}_{ \alpha\in(1/r)\mathbb{Z}^m}$ of torsion free coherent $\mathcal{O}_{X_s}$-modules, together with inclusions
$$ \mathcal{E}_{ \alpha}\hookrightarrow \mathcal{E}_{ \beta}  , $$
for all $\alpha\leq \beta$, compatible with the partial order.  These data are required to satisfy the periodicity condition
$$ \mathcal{E}_{ \alpha+ e_i} = \mathcal{E}_{ \alpha}(D_{i,s}), $$
and the inclusion $\mathcal{E}_{ \alpha}\hookrightarrow \mathcal{E}_{ \alpha+ e_i}$ is induced by the tautological section $\mathcal{O}_{X_s}\hookrightarrow\mathcal{O}_{X_s}(D_{i, s})$. Here $ e_i=(0, \ldots, 0, 1, 0, \ldots, 0)$ where $1$ is put at the $i$-th component. 

A morphism of parabolic sheaves is a morphism of the underlying coherent sheaves that commutes with all the inclusions. \end{definition}

\begin{definition}\label{quasi-parabolic}
A quasi-parabolic connection on $(X_s,D_s)$ is a parabolic sheaf $\mathcal{E}_\bullet$, together with log-connections
$$ \nabla_{ \alpha}: \mathcal{E}_{ \alpha} \longrightarrow \mathcal{E}_{ \alpha}\otimes \Omega^1_{X_s/\Spec(\kappa)}(\log D_s) $$
which are compatible with all inclusions $\mathcal{E}_{ \alpha}\hookrightarrow \mathcal{E}_{ \beta}$.
\end{definition}
 \begin{remark}\label{quasi-parabolic-connection}
The same definition applies, mutatis mutandis, to the formal completion $(\mathfrak{X},\mathfrak{D})$ of $(X,D)$, replacing $\Omega^1_{X_s/\Spec(\kappa)}(\log D_s)$ by the corresponding sheaf of continuous logarithmic differentials. It also applies on the Raynaud generic fiber. \end{remark}

For a quasi-parabolic connection $(\mathcal{E}_\bullet,\nabla_\bullet)$, compatibility of the connections with the inclusions implies that the residue $$
        \res_i(\nabla_{ \alpha}) : \mathcal{E}_{ \alpha}|_{D_{i,s}} \longrightarrow \mathcal{E}_{ \alpha}|_{D_{i,s}}
$$
preserves the image of $\mathcal{E}_{ \alpha-\frac{1}{r} e_i}\bigr|_{D_{i, s}}$.  Hence it induces an $\cO_{D_{i,s}}$-linear endomorphism 
$$ \overline{\res}_{i, \alpha} : \operatorname {gr}^{i}_{ \alpha}(\mathcal{E}_\bullet) \longrightarrow \operatorname {gr}^{i}_{ \alpha}(\mathcal{E}_\bullet), $$ where $$ \operatorname {gr}^{i}_{ \alpha}(\mathcal{E}_\bullet) := \mathcal{E}_{ \alpha}/\mathcal{E}_{ \alpha-e_i/r}. $$ This quotient is an $\cO_{D_{i,s}}$-module since it is annihilated by the ideal of $D_{i,s}$.

Fix $\alpha\in\frac1r\mathbb Z^m$. Since $D_{i,s}$ is proper over $\kappa$, the $\kappa$-algebra $\operatorname{End}_{D_{i,s}}(\cE_\alpha|_{D_{i,s}})$ is finite-dimensional. We call the roots in $\overline\kappa$ of the minimal polynomial of $\res_i(\nabla_\alpha)$ over $\kappa$ its eigenvalues. Since $D_{i,s}$ is not assumed to be connected, it may happen that the minimal polynomials of $\res_i(\nabla_\alpha)$ restricted to different connected components of $D_{i,s}$ are different. 

\begin{definition}\label{parabolic-connection}
A quasi-parabolic connection $(\mathcal{E}_\bullet,\nabla_\bullet)$ is called parabolic if every $(\cE_\alpha, \nabla_\alpha)$ is integrable and, for every $i=1, \ldots, m$ and every $ \alpha\in \frac{1}{r}\bbZ^m$, the endomorphism
$$ \overline{\res}_{i, \alpha} + \alpha_i\operatorname{id} $$
is nilpotent on $\operatorname {gr}^{i}_{ \alpha}(\mathcal{E}_\bullet)$. 
\end{definition}
\begin{remark}
In characteristic zero, for $\alpha=(\alpha_1,\ldots, \alpha_m)$,  the above parabolicity condition implies that the eigenvalues of $\res_i(\nabla_\alpha)$ lie in $[-\alpha_i, -\alpha_i+1[$ for $i=1, \ldots, m$. 
\end{remark}

One should be careful that our terminology differs from that of \cite{BL}. 

We denote by
$$ \mathrm{qPar}^{\mathrm{dR}}_{1/r}(X_s,D_s) $$
the category of quasi-parabolic  connections with weights in $\frac{1}{r}\mathbb{Z}^m$, and by
$$ \mathrm{Par}^{\mathrm{dR}}_{1/r}(X_s,D_s) $$
the full subcategory of parabolic connections in the sense of Definition \ref{parabolic-connection}.

\subsection{Parabolic connections as log-connections on the root stack}\label{rootp}

\subsubsection{$r$-th iterated root stacks}
We fix a positive integer $r$ which is invertible in $\mathfrak{o}_K$.

Recall first the root-stack construction as presented in \cite[\S 2.2]{Cadman}. Giving a morphism
$$ X\longrightarrow [\mathbb A^1/\mathbb G_{\mathrm{m}}] $$
is equivalent to giving a line bundle with a section on $X$.  Associated to each divisor $D_i$ is a pair
$$ \bigl(\mathcal{O}_X(D_i),s_i:\mathcal{O}_X\to\mathcal{O}_X(D_i)\bigr), $$ and the collection of these pairs defines a morphism $$ X\longrightarrow [\mathbb A^m/\mathbb G_{\mathrm{m}}^{\, m}]. $$
We define the $r$-th iterated root stack of $(X,D)$ to be 
\begin{equation}\label{root-stack}
        \mathscr{X}=X_{D/r} := X\times_{[\mathbb A^m/\mathbb G_{\mathrm{m}}^{\, m}],(\cdot)^r} [\mathbb A^m/\mathbb G_{\mathrm{m}}^{\, m}],
\end{equation}
where $(\cdot)^r$  denotes the morphism induced by the coordinatewise $r$-th power maps on $\mathbb A^m$ and $\mathbb G_{\mathrm{m}}^m$. We write
$$ \pi:\mathscr{X}\longrightarrow X
$$
for the natural projection.

For each $i$, let $$\mathscr{D}_i:=(\pi^*D_i)_{\mathrm{red}}. $$
Let $\mathcal{T}_i=\mathcal{O}_{\mathscr{X}}(\mathscr{D}_i)$, and let $\tau_i$ be its tautological section. Then $(\mathcal T_i,\tau_i)$ is ``the tautological $r$-th root" of $(\mathcal{O}_X(D_i),s_i)$ on $\mathscr{X}$, i.e.   $\mathcal T_i^{\otimes r}\cong \pi^*\mathcal{O}_X(D_i),$ and $\tau_i^{\otimes r}= \pi^*s_i.$ Then we have $\pi^*D_i=r\mathscr{D}_i,$ and $\mathscr{D}=\bigcup_{i} \mathscr{D}_i$ is a relative simple normal crossings divisor on $\mathscr{X}/\mathfrak{o}_K$, as shown in \cite[Lemma 5.2]{Cadman}.  The coarse moduli space of $\mathscr{D}_i$ is $D_i$, by \cite[Corollary 2.3.7]{Cadman}; we denote the coarse moduli map by $\rho_i: \mathscr{D}_i\rightarrow D_i .$

We have the following proposition. 
\begin{prop}
The stack $\mathscr{X}=X_{D/r}$ is a separated tame smooth proper Deligne-Mumford stack over $\mathfrak{o}_K$.  The morphism $\pi:\mathscr{X}\to X$ is proper and flat, and $X$ is the coarse moduli space of $\mathscr{X}$.

\end{prop}
\begin{proof}
The Deligne-Mumford property when $r$ is invertible is proved in \cite[Theorem 2.3.3, Corollary 2.3.4]{Cadman}, and the assertion about the coarse moduli space is proved in \cite[Corollary 2.3.7]{Cadman}. Smoothness follows from the global quotient presentation. Finiteness and flatness of $\pi$ follow from the definition. Finally, since $\pi$ is finite and $X$ is projective over $\mathfrak{o}_K$, $\mathscr{X}$ is proper over $\mathfrak{o}_K$.
\end{proof}

\subsubsection{}

We recall the interpretation of parabolic structures on connections through root stacks 
as studied in detail by Iyer-Simpson \cite{IS},  Borne \cite{Bo07} and Borne-Laaroussi \cite{BL}.  

Let $\kappa$ be a field and $s:\Spec(\kappa)\rightarrow \Spec(\mathfrak{o}_K)$ be a point of $\Spec(\mathfrak{o}_K)$. Let $(\mathcal{F},\nabla)$ be a locally free sheaf with a log-connection on $(\mathscr{X}_s,\mathscr{D}_s)$ (see \cite[\S 3]{BL} for the recall of the sheaf of logarithmic differentials on a root stack).  The inclusion
$$ \mathcal T_{i, s}^\vee=\mathcal{O}_{\mathscr{X}_s}(-\mathscr{D}_{i,s}) \hookrightarrow \mathcal{O}_{\mathscr{X}_s} $$
induces the canonical log-connection on $\mathcal T_i^\vee$, and duality gives a canonical log-connection on $\mathcal T_i$.  Its residue along $\mathscr{D}_{i, s}$ is $-\mathrm{Id}$, cf. \cite[\S 3.3.2]{BL} and \cite[Lemma 2.7]{EV}.

For $ \alpha\in(1/r)\mathbb{Z}^m$, set $ \ell=r \alpha\in\mathbb{Z}^m$ and
$$ \mathcal T_s^{ \ell} := \bigotimes_{j=1}^m\mathcal T_{j,s}^{\otimes \ell_j}. $$ Define $$ \mathcal{E}_{ \alpha} := \pi_* \bigl( \mathcal{F}\otimes\mathcal T_s^{ \ell} \bigr), $$
and define $\nabla_{ \alpha}$ by pushing forward the tensor product connection on $\mathcal{F}\otimes\mathcal T^{ \ell}_s$.  Because $\mathcal T_i^{\otimes r}\cong \pi^*\mathcal{O}_{X_s}(D_{i,s})$, this construction satisfies
$$ \mathcal{E}_{ \alpha+ e_i} = \mathcal{E}_{ \alpha}(D_{i, s}). $$
Thus it produces a quasi-parabolic log-connection on $(X_s,D_s)$.

The following theorem is a refinement of Borne-Laaroussi's result \cite{BL}. 

\begin{thm}[Borne-Laaroussi]\label{BL}
The construction above induces an equivalence between the category of torsion free sheaves with a log-connection on $(\mathscr X_s,\mathscr D_s)$ and the category $\mathrm{qPar}^{\mathrm{dR}}_{1/r}(X_s,D_s)$.

The same assertions hold relatively over an $\mathfrak{o}_K$-scheme $T$ and are compatible with arbitrary base change in $T$.
\end{thm}
\begin{proof}
The proof is essentially the same as that of \cite[Proposition~4.30 and Theorem~4.20]{BL}, using \cite[Theorem~6.1]{BV} in place of \cite[Theorem~2.12]{BL}. 
\end{proof}

We have the following refinement.   
\begin{thm}\label{nilpotent}
Under the equivalence of Theorem \ref{BL}, a quasi-parabolic connection is parabolic in the sense of Definition \ref{parabolic-connection} if and only if the corresponding log-connection on the root stack is integrable and has nilpotent residues along each $\mathscr{D}_{i,s}$ for every $i$.

More precisely, let $(\mathcal{F},\nabla)$ be a log-connection on $(\mathscr{X}_s,\mathscr{D}_s)$, and let $(\mathcal{E}_\bullet,\nabla_\bullet)$ be the associated quasi-parabolic connection.  Fix $i$ and $ \alpha\in(1/r)\mathbb{Z}^m$, and put $ \ell=r \alpha$.  On
$$ \operatorname {gr}^{i}_{ \alpha}(\mathcal{E}_\bullet) = \mathcal{E}_{ \alpha}/\mathcal{E}_{ \alpha-e_i/r}, $$
the induced residue is
\begin{equation} \label{residue-formula}
        \overline{\res}_{i, \alpha} = -\alpha_i\operatorname{id} + \frac1r\, (\rho_{i,s})_{\ast} \left( \res_{\mathscr{D}_{i,s}}(\nabla)\otimes \operatorname{id}_{\mathcal T^{ \ell}|_{\mathscr{D}_{i,s}}} \right).
\end{equation} 
Consequently $\res_{\mathscr{D}_{i,s}}(\nabla)$ is nilpotent if and only if $\overline{\res}_{i, \alpha}+\alpha_i\operatorname{id}$ is nilpotent for all $ \alpha$.
\end{thm}

\begin{proof}
We denote the inclusion  $\mathscr{D}_{i,s}\hookrightarrow\mathscr{X}_s$ by $j_i$ and the inclusion $D_{i,s}\hookrightarrow X_s$ by $\iota_i$. We also denote the tensor product log-connection on $\mathcal{F}\otimes\mathcal T^\ell$ by  $\nabla^{(\ell)}$.  Let $$
(\mathcal{E}_{\ell/r},\nabla_{\ell/r}) = (\pi_s)_*(\mathcal{F}\otimes\mathcal T^\ell,\nabla^{(\ell)}).
$$

The canonical inclusion
$$ \left(\mathcal{F}\otimes\mathcal T^\ell\right)(-\mathscr{D}_{i,s}) = \mathcal{F}\otimes\mathcal T^{\ell-e_i} \longrightarrow \mathcal{F}\otimes\mathcal T^\ell $$ is horizontal for the canonical log-connections on the twisting line bundles.  It fits into the exact sequence $$ 0\longrightarrow \mathcal{F}\otimes\mathcal T^{\ell-e_i} \longrightarrow \mathcal{F}\otimes\mathcal T^\ell \longrightarrow (j_i)_*j_i^*\left(\mathcal{F}\otimes\mathcal T^\ell\right) \longrightarrow0. $$
Since the root stack is tame, $(\pi_s)_*$ is exact.  Applying it to this sequence gives, as in \cite[Lemma~4.21]{BL}, a canonical identification
\begin{equation}\label{graded}
\operatorname{gr}^{i}_{\alpha}(\mathcal{E}_\bullet) \cong (\rho_{i,s})_*j_i^*\left(\mathcal{F}\otimes\mathcal T^\ell\right), \qquad \ell=r\alpha.
\end{equation}

By \cite[Lemma~4.22]{BL}, under the identification \eqref{graded}, the residue induced by $\nabla_\alpha$ on $\operatorname{gr}^i_\alpha (\mathcal{E}_\bullet)$ is
$$ \overline{\res}_{i,\alpha} = \frac1r(\rho_{i,s})_* \left( \res_{\mathscr{D}_{i,s}}(\nabla^{(\ell)}) \right). $$
Here the factor $1/r$ comes from the identity $\mathrm d\log s_i=r\,\mathrm d\log t_i$ étale locally where the root stack is presented by adjoining an $r$-th root $t_i$ of a local equation $s_i$ of $D_{i,s}$.

The canonical logarithmic connection on $\mathcal T_j$ has residue $-\delta_{ij}\operatorname{id}$ along $\mathscr{D}_{i,s}$. Thus the tensor-product formula for residues gives
$$ \res_{\mathscr{D}_{i,s}}(\nabla^{(\ell)}) = \res_{\mathscr{D}_{i,s}}(\nabla) \otimes\operatorname{id}_{\mathcal T^\ell} -\ell_i\operatorname{id}. $$
Since $\ell_i=r\alpha_i$, it follows that
$$ \overline{\res}_{i,\alpha} = -\alpha_i\operatorname{id} + \frac1r(\rho_{i,s})_* \left( \res_{\mathscr{D}_{i,s}}(\nabla) \otimes \operatorname{id}_{\mathcal T^\ell|_{\mathscr{D}_{i,s}}} \right). $$
This proves \eqref{residue-formula}.

Finally, if $\res_{\mathscr{D}_{i,s}}(\nabla)$ is nilpotent, then
$$ (\rho_{i,s})_* \left( \res_{\mathscr{D}_{i,s}}(\nabla)\otimes \operatorname{id}_{\mathcal T^\ell|_{\mathscr{D}_{i,s}}} \right) $$
is nilpotent for every $\ell$. Conversely, suppose that these endomorphisms are nilpotent for every $\ell$. We work étale locally on $X_s$, where the root stack admits a presentation $[U/\mu_r^m]$. The restriction of $\mathcal{F}$ to $\mathscr{D}_{i,s}$ corresponds to a $\mu_r^m$-equivariant locally free sheaf $M$ on the divisor $V_i\subseteq U$ defined by $t_i=0$. Since $\mu_r^m$ is diagonalizable, we have
$$ M=\bigoplus_{\chi\in(\mathbb{Z}/r\mathbb{Z})^m}M_\chi. $$
The endomorphism $\res_{\mathscr{D}_{i,s}}(\nabla)$ preserves each $M_\chi$. Under this decomposition, tensoring by $\mathcal T^\ell$ shifts the characters, and taking $(\rho_{i,s})_*$ selects the invariant component. Hence, as $\ell$ varies modulo $r$, the induced endomorphisms recover the restrictions of $\res_{\mathscr{D}_{i,s}}(\nabla)$ to all character components.  Since there are finitely many such components and each restriction is nilpotent, $\res_{\mathscr{D}_{i,s}}(\nabla)$ is nilpotent. The assertion follows from \eqref{residue-formula}.
\end{proof}

\subsubsection{Exponents}
Let $S$ be an $\mathfrak{o}_K$-scheme. Let $(\mathcal{E},\nabla)$ be a locally free log-connection of rank $n$ on $(\mathscr{X}_S,\mathscr{D}_S)$. For each $i=1,\ldots, m$, denote by
$$ \chi_{\res_i(\nabla)}(t) \in \Gamma(\mathscr{D}_{i,S},\cO_{\mathscr{D}_{i,S}})[t] $$
 the characteristic polynomial of $\res_i(\nabla)$.

\begin{prop}\label{rcp}
Formation of these characteristic polynomials commutes with arbitrary base change on $S$. Moreover, for each $i$ and each monic polynomial $p_i(t)\in\mathbb Z[1/r][t]$ of degree $n$, the locus of points $s\in S$ such that $\chi_{\res_i(\nabla_s)}(t)=p_i(t)$ is closed in $S$.
\end{prop}
\begin{proof}
Note that the stack $\mathscr{D}_{i,S}$ is tame with coarse moduli space $D_{i,S}$, and the pushforward of the structural sheaf $\mathcal{O}_{\mathscr{D}_{i,S}}$ to $D_{i,S}$ is hence $\mathcal{O}_{D_{i,S}}$. We denote by $p_S:X_S\to S$ the structural morphism, and we use the same letter for its restriction to any subscheme of $X_S$. For each $i$, since $D_i$ is proper and smooth over $\mathfrak{o}_K$, it is cohomologically flat in degree $0$, and hence $\cA_{i,S}:=R^0p_{S,\ast}\cO_{D_{i,S}}$ is locally free of finite rank and 
$$\cA_{i,S}\cong H^0(D_i, \cO_{D_i})\otimes_{\mathfrak{o}_K} \cO_S
$$ (cf. \cite[7.8.4, 7.8.6]{EGA3}).  
It follows that formation of the characteristic polynomials commutes with arbitrary base change on $S$. The required locus is the common zero locus of the coefficients of $\chi_{\res_i(\nabla)}(t)-p_i(t)$, regarded as sections of the finite locally free $\cO_S$-module $\cA_{i,S}$.
\end{proof}

\begin{remark}
Let $\bar{s}\rightarrow S$ be a geometric point. Let $(\mathcal{E}_a,\nabla_a)$, $a=1,2$, be two integrable locally free log-connections of rank $n$ on $(\mathscr{X}_{\bar{s}},\mathscr{D}_{\bar{s}})$. If they are $S$-equivalent, then for $i=1, \ldots, m$, we have an equality of characteristic polynomials
$$\chi_{\res_i(\nabla_1)}(t)=\chi_{\res_i(\nabla_2)}(t),$$
and $(\mathcal{E}_1,\nabla_1)$ and $(\mathcal{E}_2,\nabla_2)$ share the same local weight data. 
\end{remark}

The following is a relative version of Iyer–Simpson \cite[Lemma 3.3]{IS}. Over $\mathbb{C}$, the construction uses the logarithmic extension theorem of Deligne, \cite[II, Proposition~5.4]{Deligne0}, who attributed it to Manin.

\begin{thm}\label{fIS}
 Let \(T\) be a scheme over $K$. Let \((\mathcal E,\nabla)\) be a $T$-family of locally free integrable log-connections on \((X_T,D_T)\). Suppose that all eigenvalues of residues along each $D_{i,\bar{s}}$ are in $\frac{1}{r}\mathbb{Z}$ for every geometric point $\bar{s}$ of $T$. Then there is a unique $T$-family of locally free parabolic connections \((\mathcal E_\bullet,\nabla_\bullet)\) with weights in \((\frac{1}{r}\mathbb Z)^m\) such that, for every \(\alpha\in(\tfrac1r\mathbb Z)^m\), $(\mathcal E_\alpha,\nabla_\alpha)$ extends $(\mathcal E,\nabla)|_{X_T-D_T}.$ Moreover, $(\cE,\nabla)\cong(\cE_{ 0},\nabla_{ 0})$ if and only if, for every $i$ and every geometric point $\bar{s}$ of $T$, all eigenvalues of $\res_{i}(\nabla_{\bar{s}})$ lie in $[0, 1[$. 
\end{thm}

\begin{proof} 
 We first prove uniqueness. 

Suppose that we have two locally free log extensions $(\mathcal{L},\nabla^\cL)$ and $(\mathcal M, \nabla^\cM)$ of $(\mathcal E,\nabla)|_{X_T-D_T}$ whose residue eigenvalues along each \(D_{i,T}\) lie in $[-\alpha_i,1-\alpha_i[$ for a fixed weight $\alpha\in(\tfrac1r\mathbb Z)^m$. We will show that there is a unique isomorphism between the restrictions of $(\cL,\nabla^{\cL})$ and $(\cM,\nabla^\cM)$ to $X_V$, extending the given identification off $D_V$, for any affine open subset $V$ of $T$. Then these unique isomorphisms glue to be an isomorphism over $X_T$. Therefore, we may suppose that $T$ is affine in the following. 

Since $T$ is affine, $X_T$ is quasi-compact. There are $n_i\geq 0$ large enough so that the identification between $(\cL, \nabla^\cL)\bigr|_{X_T-D_T}$ and $(\cM, \nabla^\cM)\bigr|_{X_T-D_T}$ extends to an element $h$ in 
\[\Hom_{\cO_{X_T}}\biggl( \cL, \cM\bigl(\sum_i n_iD_{i,T}\bigr)\biggr).\]
Let $\nabla^{\cH om}$ be the induced connection on $\mathcal{H}om(\cL,\cM)(\sum_i n_iD_{i,T})$. Since $X_T-D_T$ is schematically dense in $X_T$ and the target of $\nabla^{\cH om}$ is locally free, $\nabla^{\cH om}(h)|_{X_T-D_T}=0$ implies $\nabla^{\cH om}(h)=0$.

The residue of $\nabla^{\cH om}$ along $D_{i,T}$ sends a local section $\phi$ of $$\mathcal{H}om(\mathcal L,\mathcal M)\bigl(\sum_i n_iD_{i,T}\bigr)\biggr|_{D_{i,T}}$$ to 
\[ \res_i^{\mathcal M}\circ \phi-\phi\circ \res_i^{\mathcal L}-n_i\phi. \]
If some \(n_i\geq 1\), then all the eigenvalues of $\res_i(\nabla^{\cH om})$ are non-zero. Therefore, it is invertible. The horizontality of $h$ implies that it lies in the kernel of $\nabla^{\cH om}$, hence the kernel of $\res_i(\nabla^{\cH om})$. This implies that \(h|_{D_{i,T}}=0\). But then we can decrease $n_i$ by $1$ and $h$ still lies in this Hom set. Repeating this argument, we obtain $h\in\Hom(\cL,\cM)$. Similarly, the identity also extends to a morphism in $\Hom(\mathcal M,\mathcal L)$ which is nothing else but $h^{-1}$. This means that $h$ is an isomorphism. It is the unique isomorphism since \(X_T-D_T\) is schematically dense in $X_T$.

Now we prove the existence. This part can be deduced by arguments similar to those in the first part of Construction (I) of \cite[Lemma 3.3]{IS} with some modifications. 

By uniqueness, it suffices to prove existence with $T$ affine. For each $i$, cover $D_{i,T}$ by finitely many affine opens $\Spec B$ trivializing $\cE|_{D_{i,T}}$. On such an open let $\chi(z)$ be the characteristic polynomial of the residue. Inverting all $z-\alpha$ with $\alpha\in\tfrac1r\mathbb Z$ in $B[z]/(\chi)$ gives the zero ring, since any prime of this localization would give a geometric residue eigenvalue outside $\tfrac1r\mathbb Z$. Thus a finite product of these factors is zero in $B[z]/(\chi)$. By Cayley--Hamilton it annihilates the residue on this open. Taking the product over the finite cover gives a polynomial $P_i$ that annihilates $\res_i(\nabla)$ on $D_{i,T}$. The Chinese remainder theorem gives a decomposition
$$ \cE\bigr|_{D_{i,T}} = \bigoplus_{\alpha}  \cE\bigr|_{D_{i,T}}(\alpha) $$
where the sum runs over all roots of $P_i$ and $\cE|_{D_{i,T}}(\alpha) $ is the generalized eigensubspace, i.e.  $\ker\left((\res_i(\nabla)-\alpha)^N\right)$ for $N$ large enough. 

We first construct $(\cE_0,\nabla_0)$ in the desired parabolic extension. By twisting $(\cE,\nabla)$ with $(\mathcal{O}_{X_T}(lD_T), \mathrm{d}_{X_T/T})$ for some $l$ large enough, we may assume that all $\alpha$ such that $\cE\bigr|_{D_{i,T}}(\alpha) \neq 0$ are $<1$. If all such $\alpha$ lie in the interval $[0,1[$, then we define $(\cE_0,\nabla_0)$ to be $(\cE, \nabla)$ itself. Otherwise, we can do the following elementary modifications to bring it to this case. 

Suppose that there are $i$ and $\alpha$ as above such that $\alpha<0$. Consider
$$\cE'=\ker\biggl( \cE \rightarrow \frac{\cE\bigr|_{D_{i,T}}}{\bigoplus_{\alpha'\neq\alpha}\cE\bigr|_{D_{i,T}}(\alpha') }\biggr). $$
 Then $\cE'$ is locally free and stable under $\nabla$. On each geometric fiber, this elementary modification replaces each occurrence of the eigenvalue $\alpha$ by $\alpha+1$, leaving the other eigenvalues unchanged. Repeating this process, we may assume that all eigenvalues lie in $[0,1[$.
 
 The rest of the proof is exactly the same as Construction (I) of \cite[Lemma 3.3]{IS}. 
 \end{proof}

\subsection{\texorpdfstring{$p$-curvature}{p-curvature}}
Throughout this subsection we work in characteristic $p$. Let $S$ be a ${\widetilde{K}}$-scheme. We set $\mathscr{X}_S:=\mathscr{X}_{\widetilde{K}}\times S$ and we use analogous notation for other $\widetilde{K}$-schemes or stacks (and similarly for $\mathfrak{o}_K$-schemes or stacks, with the base understood). In this subsection, we work over $\mathscr{X}_{S}$, but it is clear that everything works on $X_S$ as well. 

We introduce logarithmic $p$-curvature, in the sense of Katz \cite{Ka70}, for the logarithmic tangent sheaf
$$T_{\mathscr{X}_S/S}(-\log\mathscr{D}_S) :=\mathscr Hom_{\mathcal{O}_{\mathscr{X}_S}}\left(\Omega^1_{\mathscr{X}_S/S}(\log\mathscr{D}_S), \mathcal{O}_{\mathscr{X}_S}\right). $$
A local section $\theta$ of $T_{\mathscr{X}_S/S}(-\log\mathscr{D}_S)$ is a logarithmic $S$-derivation of $\mathcal{O}_{\mathscr{X}_S}$. If $S$ has characteristic $p>0$, its $p$-fold iterate $\theta^{[p]}:=\underbrace{\theta\circ\cdots\circ\theta}_{p\text{ times}}$ is again a logarithmic $S$-derivation.

\begin{definition}\label{p-curvature} 
Let $\nabla:\mathcal{E}\longrightarrow \mathcal{E}\otimes\Omega^1_{\mathscr{X}_S/S}(\log \mathscr{D}_S)$ be an integrable log-connection.  For a local section $\theta$ of $T_{\mathscr{X}_S/S}(-\log\mathscr{D}_S)$, write $\nabla_\theta$ for the induced additive endomorphism of $\mathcal{E}$. The $p$-curvature of $\nabla$ is defined by
$$ \psi_\nabla(\theta) := \nabla_\theta^{\, p}-\nabla_{\theta^{[p]}}. $$
  We call $\psi_\nabla$ the $p$-curvature map of $\nabla$, viewed as an additive map of sheaves: 
$$ \psi_\nabla:  T_{\mathscr{X}_S/S}(-\log\mathscr{D}_S) \longrightarrow \mathscr{E}nd_{\cO_{\mathscr{X}_S}}(\cE).  $$
We say that $(\cE, \nabla)$ has nilpotent $p$-curvature if $\psi_\nabla(\theta)$ is nilpotent. Equivalently, there exists an integer $N\geq1$ such that
$$ \psi_\nabla(\theta_1)\circ\cdots\circ\psi_\nabla(\theta_N)=0 $$
for all local logarithmic derivations $\theta_1,\ldots,\theta_N$ defined on a common open subset of $\mathscr{X}_S$.
\end{definition}

\begin{lem}\label{lem:canonical-line-pcurv-zero}
The canonical log-connection on every $\mathcal T_i^{\otimes a}$, $a\in\mathbb{Z}$, has zero $p$-curvature.
\end{lem}

\begin{proof}
The connection on $\mathcal T_i^\vee=\mathcal{O}_{\mathscr{X}_S}(-\mathscr{D}_{i,S})$ is defined as the subconnection induced by the inclusion $ \mathcal T_i^\vee\hookrightarrow\mathcal{O}_{\mathscr{X}_S}$ and the trivial connection $d$ on $\mathcal{O}_{\mathscr{X}_S}$.  The trivial connection has zero $p$-curvature, so the induced connection on $\mathcal T_i^\vee$ has zero $p$-curvature. Duals and tensor powers preserve zero $p$-curvature.
\end{proof}

\begin{prop}\label{curvature}
Let $(\mathcal{F},\nabla)$ be an integrable log-connection on $(\mathscr{X}_S,\mathscr{D}_S)$, and let $(\mathcal{E}_\bullet,\nabla_\bullet)$ be the associated quasi-parabolic log-connection. For $\alpha\in(1/r)\mathbb{Z}^m$, put $\ell=r\alpha$, so that
$$ \mathcal{E}_\alpha = \pi_*(\mathcal{F}\otimes\mathcal T^\ell). $$
For every local section $\theta$ of $T_{X_S/S}(-\log D_S)$, let $\widetilde\theta$ denote its unique lift to $T_{\mathscr{X}_S/S}(-\log\mathscr{D}_S)$. Then
$$ \psi_{\nabla_\alpha}(\theta) = \pi_*\left( \psi_\nabla(\widetilde\theta) \otimes\operatorname{id}_{\mathcal T^\ell} \right) $$
as endomorphisms of $\mathcal{E}_\alpha$.

More generally, for every $N\geq1$ and any local logarithmic derivations $\theta_1,\ldots,\theta_N$ defined on a common open subset of $X_S$, we have
$$
\begin{aligned}
&\psi_{\nabla_\alpha}(\theta_1)\circ\cdots\circ \psi_{\nabla_\alpha}(\theta_N)\\
&\qquad = \pi_*\left( \bigl(\psi_\nabla(\widetilde\theta_1)\circ \cdots\circ\psi_\nabla(\widetilde\theta_N)\bigr) \otimes\operatorname{id}_{\mathcal T^\ell} \right).
\end{aligned}
$$
\end{prop}

\begin{proof}
The coarse moduli space morphism $\pi$ is log-étale and induces an isomorphism
$$ \pi^*\Omega^1_{X_S/S}(\log D_S) \cong \Omega^1_{\mathscr{X}_S/S}(\log\mathscr{D}_S). $$
Consequently, every logarithmic derivation on $X_S$ lifts uniquely to $\mathscr{X}_S$. This lifting is compatible with the restricted $p$-operation:
$$ \widetilde{\theta^{[p]}} = \widetilde\theta^{[p]}. $$
Indeed, $\widetilde\theta^{[p]}$ is again a logarithmic derivation lifting $\theta^{[p]}$, so the equality follows from uniqueness.

By Lemma \ref{lem:canonical-line-pcurv-zero}, the canonical connection $\nabla^{\mathrm{can}}$ on $\mathcal T^\ell$ has zero $p$-curvature. Hence we have
$$ \psi_{\nabla\otimes\nabla^{\mathrm{can}}} (\widetilde\theta) = \psi_\nabla(\widetilde\theta)\otimes \operatorname{id}_{\mathcal T^\ell}. $$
By construction, $\nabla_\alpha$ is the pushforward of this tensor-product connection. Since the lifting of logarithmic derivations preserves the restricted $p$-operation, we obtain
$$ \psi_{\nabla_\alpha}(\theta) = \pi_*\left( \psi_\nabla(\widetilde\theta)\otimes \operatorname{id}_{\mathcal T^\ell} \right). $$
The second assertion follows because pushforward preserves compositions of sheaf endomorphisms.
\end{proof}

\begin{thm}\label{pcrpa}
Let $k$ be a field extension of ${\widetilde{K}}$, and let $(\mathcal{F},\nabla)$ be a flat log-connection on $(\mathscr{X}_{{\widetilde{K}}},\mathscr{D}_{{\widetilde{K}}})$ with $\cF$ being torsion free.  Let $     (\mathcal{E}_\bullet,\nabla_\bullet) $ be the corresponding quasi-parabolic log-connection on $(X_{{\widetilde{K}}},D_{{\widetilde{K}}})$.  Then the following are equivalent:
\begin{itemize}
\item {$(\mathcal{F},\nabla)$ has nilpotent $p$-curvature,}
\item 
        \text{$(\mathcal{E}_{ \alpha},\nabla_{ \alpha})$ has nilpotent $p$-curvature for one } $ \alpha\in(1/r)\mathbb{Z}^m,$
\item 
        \text{$(\mathcal{E}_{ \alpha},\nabla_{ \alpha})$ has nilpotent $p$-curvature for every } $ \alpha\in(1/r)\mathbb{Z}^m.$

\end{itemize}
\end{thm}

\begin{proof}
The first assertion implies the third by Proposition~\ref{curvature}. Suppose that $(\cE_\alpha,\nabla_\alpha)$ has nilpotent $p$-curvature for some $\alpha$. Put $U=X_{\widetilde K}\setminus D_{\widetilde K}$. Under the identification $\pi^{-1}(U)=U$, we have
$$ (\cF,\nabla)|_U\simeq(\cE_\alpha,\nabla_\alpha)|_U. $$
Thus there exists $N\geq 1$ such that
$$ \bigl(\psi_\nabla(\theta_1)\circ\cdots\circ\psi_\nabla(\theta_N)\bigr)|_U=0 $$
for all local logarithmic derivations $\theta_1,\ldots,\theta_N$. Since $U$ is dense and $\cF$ is torsion free, the product vanishes everywhere.
\end{proof}

\begin{definition}
For a quasi-parabolic log-connection $(\mathcal{E}_\bullet,\nabla_\bullet)$, we say that it has nilpotent $p$-curvature if, equivalently by Theorem \ref{pcrpa} above, one of the log-connections $(\mathcal{E}_{ \alpha},\nabla_{ \alpha})$ has nilpotent $p$-curvature.
\end{definition}
 
\section{Moduli space of parabolic connections}
\subsection{Parabolic connections as Simpson's $\Lambda$-modules}
\subsubsection{} \label{LambdaM}
Put $S=\Spec \mathfrak{o}_K$ and let $f:X\to S$ be the structure morphism. We need to view parabolic connections on $(X,D)$ as a special case of Simpson's $\Lambda$-modules. We refer the readers to \cite[2.1.1-2.1.6]{Simpson1} for axioms on  $\Lambda$, which he calls a sheaf of rings of differential operators (see also \Cref{Lambda} below). 

Set 
$$ \Xi_0 := \bigoplus_{  a\in\{0,\ldots,r-1\}^m} \cT_1^{\otimes a_1}\otimes\cdots\otimes \cT_m^{\otimes a_m}. $$
This is a generating sheaf in the sense of Olsson-Starr and Nironi; see \cite[\S 5.2]{OS} and \cite[\S\S 2.6-2.7]{Nironi}. In fact, at every geometric point of $\mathscr{X}$, $\Xi_0$ is a multiple of the regular representation of the automorphism group.  The same is true for $\Xi_0^{\otimes i}$ $(i\geq 1)$. We will use in the following the generating sheaf $$\Xi:=\Xi_0^{\otimes d},$$ where $d$ is the relative dimension of $X$ over $\mathfrak{o}_K$. 

Let $\cT_{X/\mathfrak{o}_K}^{\log}:=(\Omega^1_{X/\mathfrak{o}_K}(\log D))^{\vee}$ be the logarithmic tangent sheaf equipped with its usual Lie bracket induced from the tangent sheaf $\cT_{X/\mathfrak{o}_K}\cong \mathscr{D}er_{\mathfrak{o}_K}(\cO_X)$. 
Let $\cD_{X/\mathfrak{o}_K}^{\log}$ be the sheaf of crystalline logarithmic differential operators, whose construction can be found in Langer \cite[Section 2.2]{Langer2}, where he calls it the universal enveloping algebra of differential operators associated to $\cT_{X/\mathfrak{o}_K}^{\log}$. Let $(\cD^{\log}_{X/\mathfrak{o}_K, n})_{n\geq 0}$ be the order filtration on $\cD_{X/\mathfrak{o}_K}^{\log}$. Let $$\cA:=\pi_\ast \mathscr{E}nd(\Xi).$$ It has a canonical log-connection $\nabla^{\cA}$ given by the pushforward of the log-connection $\nabla_{\mathscr{E}nd}$. This makes the $\cO_X$-algebra $\cA$ a left $\cD_{X/\mathfrak{o}_K}^{\log}$-module, which turns out to be a $\cD_{X/\mathfrak{o}_K}^{\log}$-module algebra, i.e. an associative algebra object in the tensor category of left $\cD_{X/\mathfrak{o}_K}^{\log}$-modules. 

 We define $\Lambda$ to be the sheaf of rings generated by $\cA$ and $\cD_{X/\mathfrak{o}_K}^{\log}$, with their common copy of $\cO_X$ identified, and subject to the cross relations determined by the $\cD_{X/\mathfrak{o}_K}^{\log}$-module algebra structure on $\cA$. More precisely, let $\cA \ast_{\cO_X} \cD_{X/\mathfrak{o}_K}^{\log}$ denote the amalgamated free product of $\cA$ and $\cD_{X/\mathfrak{o}_K}^{\log}$ over $\cO_X$.  Let
$$ \iota_{\cA}:\cA\longrightarrow \cA *_{\cO_X}\cD_{X/\mathfrak{o}_K}^{\log}, $$ and $$ \iota_{\cD}:\cD_{X/\mathfrak{o}_K}^{\log}\longrightarrow \cA *_{\cO_X}\cD_{X/\mathfrak{o}_K}^{\log} $$
be the canonical morphisms.  We define
\begin{equation}
    \Lambda := \bigl(\cA *_{\cO_X}\cD_{X/\mathfrak{o}_K}^{\log}\bigr)/\mathcal I,
\end{equation}
where $\mathcal I$ is the sheaf of two-sided ideals locally generated by
\begin{equation}
    \iota_{\cD}(\xi)\iota_{\cA}(a) - \iota_{\cA}(a)\iota_{\cD}(\xi) - \iota_{\cA}\bigl(\nabla_\xi^{\cA}(a)\bigr),
\end{equation}
for local sections $\xi\in\cT_{X/\mathfrak{o}_K}^{\log}$ and $a\in\cA$. We define a filtration on $\Lambda$ by $\Lambda_0=\mathcal{O}_X$ and for $n\geq 1$, \begin{equation} \Lambda_n:=\cD_{X/\mathfrak{o}_K,n}^{\log}+\cA\cD_{X/\mathfrak{o}_K, n-1}^{\log}. 
\end{equation}
\begin{prop}\label{Lambda}
The ring $\Lambda$ satisfies Simpson's axioms \cite[2.1.1-2.1.6]{Simpson1}, i.e., it has the following properties: 
\begin{enumerate}
\item $\Lambda=\bigcup_{i=0}^{\infty}\Lambda_i$ and $\Lambda_i\Lambda_j\subseteq\Lambda_{i+j}$. 
\item
The image of the morphism $\mathcal{O}_X\rightarrow\Lambda $ is equal to $\Lambda_0$.
\item
The image of $f^{-1}\mathcal{O}_S\rightarrow\mathcal{O}_X $ is contained in the center of $\Lambda$.
\item
The left and right $\mathcal{O}_X$-module structures on $\operatorname{Gr}_i(\Lambda):=\Lambda_i/\Lambda_{i-1}$ are equal.
\item
The sheaves of $\mathcal{O}_X$-modules $\operatorname{Gr}_i(\Lambda)$ are coherent.
\item
The sheaf of graded $\mathcal{O}_X$-algebras $ \operatorname{Gr}(\Lambda) := \bigoplus_{i=0}^\infty\operatorname{Gr}_i(\Lambda)$ is generated by $\operatorname{Gr}_1(\Lambda)$ in the sense that the morphism of sheaves
$$ \mathrm{Gr}_1(\Lambda)\otimes_{\cO_X}\ldots \otimes_{\cO_X}\mathrm{Gr}_1(\Lambda) \longrightarrow \mathrm{Gr}_i(\Lambda) $$
is surjective.
\end{enumerate}
\end{prop}
\begin{proof}
It is clear that the filtration on $\Lambda$ satisfies (1)-(3). The property (4) follows from a direct verification that $[\Lambda_n, \cO_X]\subseteq \Lambda_{n-1}$.

Now we verify the property (5). Since $D$ is a simple normal crossings divisor relative to $S$, the $\cO_X$-module $\cT_{X/\mathfrak{o}_K}^{\log}$ is locally free. By the Poincar\'e-Birkhoff-Witt theorem, $\mathrm{Gr}_1(\cD_{X/\mathfrak{o}_K}^{\log})\cong \cT_{X/\mathfrak{o}_K}^{\log}$ and $\mathrm{Gr}_i(\cD_{X/\mathfrak{o}_K}^{\log})\cong \mathrm{Sym}^{i}_{\cO_X}(\cT_{X/\mathfrak{o}_K}^{\log})$ for all $i\geq 1$ (cf. \cite[Section 2.2]{Langer1}). Therefore $\cA\otimes_{\cO_X}\cD_{X/\mathfrak{o}_K,n-1}^{\log}$ is coherent. As a quotient of $\cD_{X/\mathfrak{o}_K,n}^{\log}\bigoplus (\cA\otimes_{\cO_X} \cD_{X/\mathfrak{o}_K,n-1}^{\log})$ over the Noetherian scheme $X$, $\mathrm{Gr}_n(\Lambda)$ is coherent. 

Finally, we prove (6). Note that $\mathrm{Gr}_{1}(\Lambda)$ is generated by $\cT_{X/\mathfrak{o}_K}^{\log}$ and $\cA$. By the previous discussion, $\mathrm{Gr}_{i}(\cD_{X/\mathfrak{o}_K}^{\log})$ is generated by $\cT_{X/\mathfrak{o}_K}^{\log}$ and $\mathrm{Gr}_{i}(\Lambda)$ is generated by $\cT_{X/\mathfrak{o}_K}^{\log}$ and $\cA$. Thus, $\mathrm{Gr}_{i}(\Lambda)$ is generated by $\mathrm{Gr}_{1}(\Lambda)$. 
\end{proof}

For any log-connection $(\cE,\nabla)$ on $(\mathscr{X}, \mathscr{D})$ relative to $S$, we put $$\Phi_{\Xi}(\cE):=\pi_{\ast}(\cE\otimes \Xi),$$
and then $\Phi_{\Xi}(\cE)$ is naturally an $\cA$-module and is equipped with a log-connection $\nabla^{\Phi_\Xi(\cE)}:=\pi_\ast\nabla^{\cE\otimes\Xi}$. 
 
\begin{prop}\label{basic}
The functor $(\cE, \nabla^{\cE})\mapsto \Phi_{\Xi}(\cE)$ defines an equivalence of categories between the  category of coherent integrable log-connections on $(\mathscr{X},\mathscr{D})$ relative to $S$, and the category of $\Lambda$-modules on $X$ that are coherent as $\mathcal{O}_X$-modules. 
\end{prop}
\begin{proof}
As $\Xi$ is a generating sheaf on $\mathscr{X}$, we may invoke \cite[Proposition 2.3]{AC23}, which implies that the functor $\cE \mapsto \Phi_{\Xi}(\cE)$ defines an equivalence of categories between quasi-coherent sheaves on $\mathscr{X}$ and left $\cA$-modules on $X$. Its quasi-inverse functor sends an $\cA$-module $\cM$ to $$
    \Psi_\Xi(\cM) := \Xi^\vee\otimes_{\pi^*\cA}\pi^*\cM.
$$ 

We need to upgrade the construction with the connections. 

Let $(\cE,\nabla^\cE)$ be a coherent integrable log-connection on $(\mathscr{X},\mathscr{D})$ relative to $S$. We first show that the left $\cA$-module structure and the log-connection $\nabla^{\Phi_\Xi(\cE)}$ on $\Phi_{\Xi}(\cE)$ define a left $\Lambda$-module structure. It is equivalent to saying that $\nabla^{\Phi_\Xi(\cE)}$ is integrable and
\begin{equation}\label{compatibility}
    \nabla^{\Phi_\Xi(\cE)}_\xi(a v) = \nabla^\cA_\xi(a)v + a\nabla^{\Phi_\Xi(\cE)}_\xi(v),
\end{equation}
for local sections $\xi\in \cT_{X/\mathfrak{o}_K}^{\log}$ and $a\in \cA$ and $v\in \Phi_\Xi(\cE)$. 

The log-connection $\nabla^{\Phi_\Xi(\cE)}$ is integrable since those on $\cE$ and $\Xi$ are. We verify \eqref{compatibility}. By the definitions of the connections $\nabla^{\mathscr{E}nd(\Xi)}$ and $\nabla^{\cE\otimes \Xi}$, for all local sections $\xi\in  \cT_{\mathscr{X}/\mathfrak{o}_K}^{\log}$ and $a\in \mathscr{E}nd(\Xi)$, the action of $\nabla^{\mathscr{E}nd(\Xi)}_{\xi}(a)$ on $\Xi$ coincides with $\xi a - a\xi=\nabla^{\Xi}_\xi\circ a-a\circ\nabla^\Xi_\xi$. Therefore, a direct calculation shows that, for local sections $a\in \mathscr{E}nd(\Xi),$ $\xi\in  \cT_{\mathscr{X}/\mathfrak{o}_K}^{\log}$ and  $v=e\otimes s\in \cE\otimes{\Xi}$, we have 
\begin{equation}\label{EXi} \nabla_{\xi}^{\cE\otimes \Xi}(av) = \nabla_{\xi}^{\mathscr{E}nd(\Xi)}(a)v+a\nabla_{\xi}^{\cE\otimes\Xi}(v).  
\end{equation}
Note that since the coarse moduli morphism  $\pi$ for our root stack is log-\'etale, there is a canonical isomorphism
$$ \pi^\ast \cT_{X/\mathfrak{o}_K}^{\log} \cong  \cT_{\mathscr{X}/\mathfrak{o}_K}^{\log}. $$ 
Pushing forward \eqref{EXi} along $\pi$, we obtain \eqref{compatibility}. 

Conversely, let $\cM$ be a left $\Lambda$-module. Restriction of scalars gives a left $\cA$-module structure on $\cM$ and an integrable log-connection $\nabla^\cM$.  The defining cross relation of $\Lambda$ says that
\begin{equation}\label{converse}
    \nabla^\cM_\xi(a m) = \nabla^\cA_\xi(a)m + a\nabla^\cM_\xi(m).
\end{equation}
The $\cO_{\mathscr{X}}$-module $\Xi^\vee\otimes_{\cO_{\mathscr{X}}}\pi^*\cM$ is equipped with the tensor product connection. Using \eqref{converse} and the fact that the $\pi^*\cA$-module structure on $\Xi^\vee$ satisfies
$$ \nabla^{\Xi^\vee}_\xi(s a) = \nabla^{\Xi^\vee}_\xi(s)a + s\,\pi^*\nabla^\cA_\xi(a), $$
one checks directly that this log-connection descends to an integrable log-connection on $\Psi_\Xi(\cM)=\Xi^\vee\otimes_{\pi^*\cA}\pi^*\cM$. It is integrable because both $\nabla^{\Xi^\vee}$ and $\nabla^\cM$ are integrable.

It remains to check that the two constructions are quasi-inverse also after adding the connections.  

The adjoint pair $(\Psi_\Xi,\Phi_\Xi)$ has a counit, i.e. for every $(\cE, \nabla^\cE)$ on $(\mathscr{X},\mathscr{D})$, a morphism of $\cO_{\mathscr{X}}$-modules: 
$$ \varepsilon_\cE: \Psi_\Xi\Phi_\Xi(\cE)\longrightarrow\cE, $$
and a unit, i.e. for every $\cM$ on $X$,  a morphism of left $\cA$-modules
$$ \eta_\cM: \cM\longrightarrow\Phi_\Xi\Psi_\Xi(\cM). $$
It is enough to show that they are horizontal for the corresponding log-connections. 

The counit map is identified with the morphism 
$$ (\cE\otimes_{\cO_{\mathscr{X}}} \Xi)\otimes_{\mathscr{E}nd(\Xi)}\Xi^\vee\longrightarrow \cE. $$ From the previous discussions, it is enough to show that the morphism $$ (\cE\otimes_{\cO_{\mathscr{X}}} \Xi)\otimes_{\cO_{\mathscr{X}}}\Xi^\vee\longrightarrow \cE $$
 is horizontal with respect to the tensor product connection on the left-hand side. This follows from the horizontality of the evaluation map $\Xi^\vee\otimes\Xi\rightarrow \mathcal{O}_{\mathscr  X}$. 

For the unit map, again by previous discussions, it is enough to show that 
$$ \cM \longrightarrow \Phi_\Xi(\mathscr{E}nd(\Xi)\otimes_{\cO_{\mathscr{X}}}\cM) $$
is horizontal, which is then identified with $\cM\rightarrow \cA\otimes_{\cO_{X}}\cM$. The horizontality comes from that of the inclusion map $\cO_{\mathscr{X}}\hookrightarrow \mathscr{E}nd(\Xi)$ with respect to their canonical connections.  

Finally, since $\Xi$ is locally free and $\cA$ is finite over $\cO_X$, the equivalence preserves coherence. This proves the assertion.
\end{proof}

\subsection{Modified Hilbert polynomials and semistability}
Let $Z$ be a Noetherian Deligne--Mumford stack over a field $\kappa$. We use the notation $\mathrm{CH}^{i}(Z)_{\mathbb Q}$ for the rational Chow group of degree $i$. When $Z$ is smooth and $\kappa$ has characteristic zero, for a Chow class $\alpha\in \mathrm{CH}^{i}(Z)_{\mathbb Q}$, we denote its image in $H^{i}(Z, \Omega^{i}_{Z/\kappa})$ or de Rham cohomology  $\mathbb{H}^{2i}(Z, \Omega^{\ast}_{Z/\kappa})$ by $[\alpha]$ where the context is clear. 

We introduce modified Hilbert polynomials and semistability of parabolic connections in this section. It should be remarked that, except for the curve case, our semi-stability is different from the usual definition of Gieseker stability of parabolic connections.

\subsubsection{Modified Hilbert polynomials and semistabilities}\label{Hilbert}
We fix a relatively ample line bundle $\cO_X(1)$ on $X/\Spec(\mathfrak{o}_K)$. Let $\kappa$ be a field and $s$ be a $\kappa$-point of $\Spec(\mathfrak{o}_K)$. For a coherent sheaf $\cE$ on $\mathscr{X}_s$, define the modified Hilbert polynomial by
\begin{equation}
        P_{\Xi}(\cE)(l) := \chi\left( \mathscr{X}_s, \Xi_s\otimes \cE\otimes \pi_s^*\cO_{X_s}(l) \right),
\end{equation}
where $\chi$ is the Euler characteristic.  For $l \gg 0$, this is a polynomial in $l$.  

Recall that $d$ is the relative dimension of $X$ over $\mathfrak{o}_K$. If $\cE$ is torsion free, then it is pure of dimension $d$. We define the normalized Hilbert polynomial by
\begin{equation}
        p_{\Xi}(\cE) := \frac{1}{\operatorname{rk}\cE}P_{\Xi}(\cE).
\end{equation}
In a flat family, the formation of the modified Hilbert polynomial is locally constant on the base \cite[Lemma~4.3]{OS}.

Using the modified Hilbert polynomial, we can define Gieseker semistability. 
\begin{definition}
Let $(\cE,\nabla)$ be a log-connection on $(\mathscr{X}_s,\mathscr{D}_s)$. Let $\bar{s}$ be a geometric point lying over $s$.  We say that $(\cE,\nabla)$ is $p_{\Xi}$-semistable (resp. $p_{\Xi}$-stable), if $\cE_{\bar{s}}$ is torsion free and for every nonzero proper $\nabla$-invariant subsheaf $\cF_{\bar{s}}\subseteq \cE_{\bar{s}}$, one has
$$
        p_{\Xi}(\cF_{\bar{s}})(l)\leq p_{\Xi}(\cE_{\bar{s}})(l), \qquad \text{(resp. $ p_{\Xi}(\cF_{\bar{s}})(l)< p_{\Xi}(\cE_{\bar{s}})(l)$ )}
$$
for all $l\gg 0$.  
\end{definition}

We also need to introduce slope semistability. For a torsion free  coherent sheaf $\cE$, suppose that its reduced modified Hilbert polynomial has the expansion
$$ p_{\Xi}(\cE)(l) = c \cdot \left(\frac{l^d}{d!} + \frac{\mu_{\Xi}(\cE)}{\int_{X_s}c_1(\cO_{X_s}(1))^d}\frac{l^{d-1}}{(d-1)!} +\cdots\right), $$
where $c$ is a constant independent of $\cE$ (it depends on the polarization $\cO_{X}(1)$ and the generating sheaf $\Xi$). We call $\mu_{\Xi}(\cE)$ the $\Xi$-slope of $\cE$. We will also need slope semistability in some places.

\begin{definition}
Let $(\cE,\nabla)$ be a log-connection on $(\mathscr{X}_s,\mathscr{D}_s)$. It is said to be $\mu_{\Xi}$-semistable, if $\cE$ is torsion free and, for every nonzero saturated proper $\nabla$-invariant subsheaf $\cF\subseteq\cE$, one has
$$ \mu_{\Xi}(\cF)\leq \mu_{\Xi}(\cE). $$
\end{definition}

We will use $c_i(\cE)$ for the $i$-th Chern class of $\cE$, viewed as an element in the Chow group with rational coefficients $\mathrm{CH}^{i}(\mathscr{X}_s)_{\mathbb{Q}}$. 

\begin{prop}[Nironi]\label{Nslope}
Let $\mathcal{E}$ be a torsion free sheaf on $\mathscr{X}_s$. Then we have
\begin{equation}\label{idmu}\frac{\deg \cE}{\operatorname{rk}\cE}=\mu_{\Xi}(\cE) - \mu_{\Xi}(\cO_{\mathscr{X}_s}). \end{equation} 
In particular, if $\deg \cE=0$, then $$\mu_{\Xi}(\mathcal{E})=\mu_{\Xi}(\mathcal{O}_{\mathscr{X}_s}).$$  
\end{prop}
\begin{proof}
Recall that by the Hirzebruch-Riemann-Roch theorem, the degree of a coherent sheaf $\cE$ on $\mathscr{X}_s$ equals $\int_{\mathscr{X}_s}c_1(\cE)\cdot (\pi^{\ast}L)^{d-1}$, where $L=c_1(\cO_{X_s}(1))$ is the first Chern class of $\cO_{X_s}(1)$ in $\mathrm{CH}^{1}(X_s)_{\mathbb{Q}}$. If $\cE$ is locally free of finite rank on $\mathscr{X}_s$, the desired identity is \cite[Proposition~3.18]{Nironi}. In our setting, we can find a locally free resolution of $\cE$ of finite length and then apply the result to each locally free term of the resolution. 

Finally, the assertion follows from $\deg \cE=0$ under our assumption. 
\end{proof}
\begin{cor}\label{sl-mu}
The $\mu_\Xi$-semistability coincides with the usual slope semistability, i.e. semistability with respect to $\mu(\cE)=\deg\cE/\operatorname{rk}\cE$. 
\end{cor}

\begin{remark}\label{REM}
Since \Cref{basic} is an equivalence of abelian categories, it is exact and identifies subconnections of a log-connection $(\cE,\nabla^\cE)$ on $(\mathscr{X}_s, \mathscr{D}_s)$ with $\Lambda$-submodules of $\Phi_\Xi(\cE)$.  Moreover, by definition, 
$$ P_\Xi(\cF)=P(\Phi_\Xi(\cF)) $$
for every coherent $\cF$ on $\mathscr{X}_s$.  Hence the equivalence of Proposition~\ref{basic} identifies $p_\Xi$-semistable integrable log-connections on $(\mathscr{X}_s,\mathscr{D}_s)$ with $p$-semistable $\Lambda$-modules on $X_s$ used in Simpson's construction \cite{Simpson1}. A similar assertion holds for slope semistability. 
\end{remark}

As in Simpson \cite[p.90]{Simpson1}, suppose that $(\cE,\nabla)$ is a $p_\Xi$-semistable integrable log-connection on $(\mathscr{X}_s,\mathscr{D}_s)$. Then  (by \Cref{REM}) there exists a unique filtration by saturated subsheaves preserved by $\nabla$, such that the quotients are direct sums of $p_\Xi$-stable integrable log-connections with the same normalized modified Hilbert polynomial as that of $(\cE,\nabla)$.

We will use $\operatorname{gr}_{p_\Xi}(\cE,\nabla)$  to denote the Jordan $p_\Xi$-semisimplification of integrable log-connections on $(\mathscr{X}_s,\mathscr{D}_s)$. 
\begin{definition} 
We say that two $p_\Xi$-semistable integrable log-connections $(\cE,\nabla)$ and $(\cE',\nabla')$ are S-equivalent if $$\operatorname{gr}_{p_\Xi}(\cE,\nabla) \cong \operatorname{gr}_{p_\Xi}(\cE',\nabla').$$
\end{definition}

Note that this Jordan $p_\Xi$-semi-simplification should not be confused with the semi-simplification of $(\cE,\nabla)$ in the abelian category of integrable log-connections, obtained by taking its simple composition factors. However, we will see that in characteristic $0$, these two semi-simplifications coincide (see \Cref{irreducible}). 

\subsubsection{Modified Hilbert polynomial is determined by exponents}

In the following, we will prove that in characteristic $0$, all locally free flat log-connections with only nilpotent residues have vanishing cohomological Chern classes. 

Let $\kappa=\overline{\kappa}$ be an algebraically closed field and $s: \Spec(\kappa) \rightarrow \Spec(\mathfrak{o}_K)$ be a $\kappa$-point. Let $(\cE, \nabla)$ be a locally free sheaf together with a log-connection over $(\mathscr{X}_s, \mathscr{D}_s)$. Let $$
\delta: \bigoplus_{i=1}^m H^0\bigl(\mathscr{D}_{i, s},\mathscr End(\cE|_{\mathscr{D}_{i,s}})\bigr) \longrightarrow H^1\bigl(\mathscr{X}_s,\mathscr End(\cE)\otimes\Omega^1_{\mathscr{X}_s/\kappa}\bigr)
$$ be the connecting morphism of the long exact sequence associated to the exact sequence $$ 0\rightarrow \mathscr End(\cE)\otimes\Omega^1_{\mathscr{X}_s/\kappa} \rightarrow \mathscr End(\cE)\otimes\Omega^1_{\mathscr{X}_s/\kappa}(\log \mathscr{D}_s) \xrightarrow{\res} \bigoplus_{i=1}^m (j_i)_*\mathscr End(\cE|_{\mathscr{D}_{i,s}}) \rightarrow 0. $$ 
Set $$\mathrm{R}_{\nabla}:=(\res_1(\nabla),\ldots, \res_m(\nabla))\in \bigoplus_{i=1}^m H^0\bigl(\mathscr{D}_{i, s},\mathscr End(\cE|_{\mathscr{D}_{i,s}})\bigr). $$
Then we have the following result of Esnault-Viehweg \cite[B.1 Proposition]{EV}. 

\begin{prop}[Esnault-Viehweg]
The class $-\delta(\mathrm{R}_{\nabla})$ equals the Atiyah class of $\cE$ under the isomorphism $H^1\bigl(\mathscr{X}_s,\mathscr End(\cE)\otimes\Omega^1_{\mathscr{X}_s/\kappa}\bigr)\cong \mathrm{Ext}^1(\cE, \cE\otimes\Omega^1_{\mathscr{X}_s/\kappa})$. 
\end{prop}

Atiyah \cite[Proposition 13]{Atiyah} explained how to compute cohomological Chern classes using the Atiyah class, which can be expressed by the following identity. For every $i\geq 1$, we have
\begin{equation} [N_i(\cE)]=(-1)^i\Tr(\delta(\mathrm{R}_{\nabla})^i), 
\end{equation}
in $H^i(\mathscr{X}_s, \Omega^i_{\mathscr{X}_s/\kappa})$, where $N_i(\cE)$ is the Newton class, i.e. the sum over the $i$-th powers of the Chern roots and $[N_i(\cE)]$ is its cohomological class. In the above formula, the product is induced from wedge and cup products and $\Tr$ is the trace map: $H^{i}(\mathscr{E}nd(\cE)\otimes \Omega_{\mathscr{X}_s/\kappa}^i)\rightarrow H^i(\mathscr{X}_s, \Omega^i_{\mathscr{X}_s/\kappa})$. 

More concretely, it then gives the following corollary\footnote{In \cite[Corollary B.3]{EV}, the trace should be interpreted componentwise on the intersections of the divisors $D_i$, since these intersections need not be irreducible and the corresponding trace need not take the same value on different irreducible components.}. 

\begin{cor}[Esnault-Viehweg]\label{EsV}
For any subset $I$ of $\{1,\ldots, m\}$ and $Z\in\operatorname{Irr}(\mathscr{D}_{I,s})$, which must have codimension $|I|$, let $[Z]$ be the class of $Z$ in $H^{|I|}(\mathscr{X}_s, \Omega_{\mathscr{X}_s/\kappa}^{|I|})$. For $i\geq 1$, we have the following identity in $H^i (\mathscr{X}_s, \Omega_{\mathscr{X}_s/\kappa}^i):$
$$ [N_i(\cE)] = (-1)^i \sum_{|\alpha|=i} \binom{i}{\alpha_1,\ldots,\alpha_m} \sum_{Z\in\operatorname{Irr}(\mathscr{D}_{I(\alpha),s})} c_{\alpha,Z}[Z] \prod_{j\in I(\alpha)}[\mathscr{D}_{j,s}]^{\alpha_j-1} $$
where $I(\alpha)$ is the set of indices $j$ such that $\alpha_j>0$ and 
$$ c_{\alpha,Z} = \operatorname{tr}_{\mathcal{E}|_Z} \left( \prod_{j\in I(\alpha)} \bigl(\res_j(\nabla)|_Z\bigr)^{\alpha_j} \right)\in H^{0}(Z, \cO_Z)\cong \kappa. $$
\end{cor}

\begin{cor}\label{EVn}
Suppose that $\kappa$ has characteristic $0$. Let $(\cE,\nabla)$ be an integrable locally free log-connection on $(\mathscr{X}_s,\mathscr{D}_s)$ with nilpotent residues along each $\mathscr{D}_{j,s}$, $j=1,\ldots,m$. Then, for every $i\geq 1$,
$$ [c_i(\cE)]=0 \quad\text{in}\quad H^i\bigl(\mathscr{X}_s,\Omega^i_{\mathscr{X}_s/\kappa}\bigr). $$
\end{cor}

\begin{proof}
By integrability, the residues commute after restriction to any intersection of the components of $\mathscr{D}_s$. Since they are nilpotent, \Cref{EsV} therefore gives $[N_l(\cE)]=0$ for every $l\geq 1$. Newton's identities then imply $[c_i(\cE)]=0$ for every $i\geq 1$.
\end{proof}

\begin{prop}\label{mup}
Let $\kappa$ be a field of characteristic $0$. Let $(\cE,\nabla)$ be a locally free integrable log-connection on $(\mathscr X_s,\mathscr D_s)$ whose residues along the irreducible components of $\mathscr D_s$ are nilpotent. Then
$$ P_\Xi(\cE)=\operatorname{rk}(\cE)\, P_\Xi(\mathcal O_{\mathscr X_s}). $$
\end{prop}
\begin{proof} 
Assume that $\kappa$ is algebraically closed. In this proof, all the stacks are defined over $\kappa$. For simplicity, we omit the subscript $s$. 

We use To\"en's characteristic classes and the To\"en-Hirzebruch--Riemann--Roch theorem for Deligne--Mumford stacks (see \cite{Toen}, see also \cite[Appendix~C]{Bo07} for a convenient summary of the results we need). To\"en's theory requires a choice of a cohomology theory with pushforwards. We use the Chow-theoretic version. Note that then To\"en-Chern characters of coherent sheaves on $\mathscr{X}$ are elements in the rational Chow group of $\mathscr I_{\mathscr X}$, the inertia stack of $\mathscr X$.

 Given a locally free sheaf $\mathcal E$ on $\mathscr X$, we denote by $[\operatorname{ch}^{\mathrm{rep}}(\cE)]$ the image of its To\"en-Chern character in
$$ \bigoplus_{j\geq 0}H^j(\mathscr I_{\mathscr X},\Omega^j_{\mathscr I_{\mathscr X}/\kappa}). $$
It has the following concrete description in our situation.

We have a decomposition
\begin{equation}\label{decomp}
\mathscr I_{\mathscr X} \simeq \coprod_{\underline g\in\prod_{i=1}^m\mu_r(\kappa)} \mathscr D_{I(\underline g)},
\end{equation}
where $I(\underline g)=\{i\mid g_i\neq 1\}$, $\mathscr D_I=\bigcap_{i\in I}\mathscr D_i$ and $\mathscr D_{\varnothing}=\mathscr X$. Let $\phi:\mathscr I_{\mathscr X}\to\mathscr X$ be the projection. On the component indexed by $\underline g$, the element $\underline g$ acts on $(\phi^*\cE)|_{\mathscr D_{I(\underline g)}}$. These actions define the tautological automorphism of $\phi^*\cE$, whose $\zeta$-eigensheaf is denoted by $(\phi^*\mathcal E)_\zeta$, for $\zeta\in\mu_r(\kappa)$. Then
$$ \operatorname{ch}^{\mathrm{rep}}(\mathcal E) = \sum_{\zeta\in\mu_r(\kappa)} \zeta\,\operatorname{ch}\bigl((\phi^*\mathcal E)_\zeta\bigr). $$

Similarly, let $\operatorname{td}^{\mathrm{rep}}(\mathscr X)$ denote To\"en's Todd class. Restricting to the identity component, these classes are $[\operatorname{ch}(\cE)]$ and $[\operatorname{td}(\mathscr X)]$, respectively.

Applying To\"en's Hirzebruch--Riemann--Roch formula, we obtain
$$ P_\Xi(\cE)(l) = \int^{\mathrm{rep}}_{\mathscr X} \operatorname{ch}^{\mathrm{rep}}(\cE)\, \operatorname{ch}^{\mathrm{rep}}(\Xi)\, \operatorname{ch}^{\mathrm{rep}}\bigl(\pi^*\mathcal O_X(l)\bigr)\, \operatorname{td}^{\mathrm{rep}}(\mathscr X). $$
Here $\int^{\mathrm{rep}}_{\mathscr X}$ means integration over $\mathscr I_{\mathscr X}$, taking the top-degree part on each connected component. Since $\pi^*\mathcal O_X(l)$ has trivial stabilizer action, its representation-valued Chern character is
$$ \left[ \operatorname{ch}^{\mathrm{rep}}\bigl(\pi^*\mathcal O_X(l)\bigr)\right] = \phi^*\left[\operatorname{ch}\bigl(\pi^*\mathcal O_X(l)\bigr)\right]. $$

Recall that $\Xi=\Xi_0^{\otimes d}$, where $d=\dim\mathscr X$. Let $Z$ be a connected component of $\mathscr I_{\mathscr X}$ contained in the copy of $\mathscr D_{I(\underline g)}$ indexed by $\underline g\neq 1$. By the construction of $\Xi_0$, the degree-zero part of $\operatorname{ch}^{\mathrm{rep}}(\Xi_0)$ satisfies
$$ \left. [\operatorname{ch}^{\mathrm{rep}}(\Xi_0)_0\right|_Z] = \sum_{\zeta\in\mu_r(\kappa)} \zeta\,\operatorname{rk}\bigl((\phi^*\Xi_0)_\zeta|_Z\bigr) = \operatorname{Tr}(\underline g\mid\Xi_0|_Z) = 0. $$ Thus $$ \left[ \left.\operatorname{ch}^{\mathrm{rep}}(\Xi_0)\right|_Z\right] \in \bigoplus_{j\geq 1}H^j(Z,\Omega^j_{Z/\kappa}). $$ By multiplicativity, $$ [\left.\operatorname{ch}^{\mathrm{rep}}(\Xi)\right|_Z] = [\left(\left.\operatorname{ch}^{\mathrm{rep}}(\Xi_0)\right|_Z\right)^d] \in \bigoplus_{j\geq d}H^j(Z,\Omega^j_{Z/\kappa}) = 0, $$
where the last equality follows from $\dim Z\leq d-1$. All nonidentity inertia contributions therefore vanish, and the Riemann--Roch formula reduces to
$$ P_\Xi(\cE)(l) = \int_{\mathscr X} [\operatorname{ch}(\cE)]\, [\operatorname{ch}(\Xi)]\, \left[\operatorname{ch}\bigl(\pi^*\mathcal O_X(l)\bigr)\right]\, [\operatorname{td}(\mathscr X)]. $$

By \Cref{EVn}, we have $[c_i(\cE)]=0$ for $i>0$, hence $[\operatorname{ch}(\cE)]=\operatorname{rk}(\cE)$. Therefore,
$$
\begin{aligned}
P_\Xi(\cE)(l) &= \operatorname{rk}(\cE) \int_{\mathscr X} [\operatorname{ch}(\Xi)]\, \left[\operatorname{ch}\bigl(\pi^*\mathcal O_X(l)\bigr)\right]\, [\operatorname{td}(\mathscr X)]\\
&= \operatorname{rk}(\cE)\, P_\Xi(\mathcal O_{\mathscr X})(l).
\end{aligned}
$$
\end{proof}

\begin{thm}
\label{locallyfree}
Let $\kappa$ be a field of characteristic $0$. 
Let $(\cE,\nabla)$ be a torsion free integrable log-connection on $(\mathscr{X}_{s},\mathscr{D}_{s})$ with nilpotent residues. Then $\cE$ is locally free. 
\end{thm} 
\begin{proof}
It is a consequence of \cite[I.4.9]{AB01} which establishes a unique locally free log-extension for an integrable connection outside a simple normal crossing divisor. We prove that the uniqueness holds among all torsion free log-extensions, which will prove the theorem. 

Since the assertion is \'etale local, we may work on an affine \'etale chart $U\to\mathscr{X}_s$ such that $B:=\mathscr{D}_s\times_{\mathscr{X}_s}U=\bigcup_{i=1}^l B_i$, where $B_i=V(t_i)$. Let $j:U-B\hookrightarrow U$ be the open immersion. We denote the pullback of $(\cE,\nabla)$ to $U$ by the same notation.

Since $\cE$ is torsion-free, it is locally free at the generic point of each $B_i$. Hence $j^*(\cE,\nabla)$ is regular along $B$ with exponents zero modulo $\mathbb Z$. Taking a section $\tau:\overline{\kappa}/\mathbb Z\to\overline{\kappa}$ with $\tau(0)=0$, we obtain by \cite[I.4.9]{AB01} a locally free logarithmic extension $(\mathcal F,\nabla_{\mathcal F})$ of $j^*(\cE,\nabla)$ with nilpotent residues.

We regard both $\cE$ and $\mathcal F$ as subsheaves of $j_*j^*\cE$. Let $\alpha\in\mathbb N^l$ with $|\alpha|$ minimal such that $t^\alpha\mathcal F\subseteq\cE$. Suppose that there is some $\alpha_i>0$, multiplication by $t^\alpha$ induces a morphism
\[
u:\mathcal F|_{B_i}\longrightarrow\cE|_{B_i}
\]
satisfying
\[
\mathrm{Res}_i(\nabla)\circ u
=u\circ\bigl(\mathrm{Res}_i(\nabla_{\mathcal F})+\alpha_i\bigr).
\]
Since $\mathrm{Res}_i(\nabla)$ is nilpotent and $\mathrm{Res}_i(\nabla_{\mathcal F})+\alpha_i$ is invertible, we deduce that $u=0$. Thus $t^\alpha\mathcal F\subseteq t_i\cE$, whence $t^{\alpha-e_i}\mathcal F\subseteq\cE$, contradicting the minimality of $|\alpha|$. It follows that $\mathcal F\subseteq\cE$. Interchanging $\cE$ and $\mathcal F$ gives the reverse inclusion.
\end{proof}

\begin{cor}\label{irreducible}
Suppose that $\kappa$ has characteristic $0$. Let $(\mathcal{E},\nabla)$ be a locally free integrable log-connection on $(\mathscr{X}_s, \mathscr{D}_s)$ with nilpotent residues. With our choice of $\Xi$,  $(\mathcal{E},\nabla)$ is automatically $p_\Xi$-semistable and the following statements are equivalent:
\begin{enumerate}
\item[\rm (1)] $(\mathcal{E},\nabla)$ is geometrically irreducible;

\item[\rm (2)] $(\mathcal{E},\nabla)$ is $\mu_\Xi$-stable.

\item[\rm (3)] $(\mathcal{E},\nabla)$ is $p_\Xi$-stable.

\end{enumerate}
\end{cor}

\begin{proof}
Since any saturated sub-log-connection of $(\cE,\nabla)$ still has nilpotent residues, the first assertion is implied by \Cref{mup}. 

The implications $(1) \implies (2)\implies (3)$ are trivial. The implication $(3)\implies (1)$ follows from \Cref{mup}. 
\end{proof}

\subsection{Moduli of parabolic connections}

\subsubsection{}
The moduli space of log-connections was constructed by Nitsure \cite{Nitsure}; it also appears as a special case of Simpson's moduli spaces of $\Lambda$-modules \cite[Theorem~4.7]{Simpson1}.  For parabolic connections on curves, a moduli space was constructed by Inaba \cite{Inaba}.  However, these constructions are not well suited to our problem when we wish to prescribe residues, since Frobenius pullback, insofar as it can be meaningfully defined, changes these residues. This is the reason that we have introduced parabolic connections. After the discussions in \ref{rootp}, \ref{LambdaM} and \ref{Hilbert}, parabolic connections can be viewed either as a special case of Simpson's $\Lambda$-modules or as log-connections with nilpotent residues on $(\mathscr{X}, \mathscr{D})$.  

Let $T$ be an $\mathfrak{o}_K$-scheme. A $T$-family of $p_\Xi$-semistable torsion free (resp. locally free) flat log-connections on $\mathscr{X}_T$ is a coherent sheaf $\cE$ on $\mathscr{X}_T$ together with a flat logarithmic $T$-connection $$\nabla:\cE\longrightarrow \cE\otimes\Omega_{\mathscr{X}_T/T}^1(\log \mathscr{D}_T)$$ 
such that $\cE$ is $T$-flat and for every geometric point $t$ of $T$, the restriction of $(\cE,\nabla)$ to the fiber $\mathscr{X}_t$ is torsion free (resp. locally free) and $p_{\Xi}$-semistable  as a log-connection. Note that a flat family of coherent sheaves over $ \mathscr{X}_T \rightarrow T$ whose restrictions to the geometric fibers are locally free is itself a locally free sheaf on $\mathscr{X}_T $ (see \cite[Lemma 1.27]{Simpson1}). 

We introduce an equivalence relation on such $T$-families of log-connections on $(\mathscr{X}_T, \mathscr{D}_T)$ by declaring that $(\cE,\nabla) \sim (\cE',\nabla')$ if and only if there exists an invertible $\cO_T$-module $\cL$ such that
 $$(\cE',\nabla')\cong (\cE, \nabla) \otimes ((p_T\circ\pi_T)^*\cL, \nabla_{\mathrm{can}}),
$$
where $\nabla_{\mathrm{can}}$ is the trivial relative connection on $(p_T\circ\pi_T)^*\cL$. 

The main moduli problem that we consider is the moduli functor $\mathscr{M}_{\mathscr{X}, n}: (\mathbf{Sch}/\mathfrak{o}_K)^{\mathrm{op}} \to \mathbf{Sets}$ which assigns each $\mathfrak{o}_K$-scheme $T$ the set
$$
\mathscr{M}_{\mathscr{X},n}(T)=\left\{\begin{aligned} &\text{equivalence classes of $T$-families $(\cE,\nabla)$ of}\\
&\text{$p_\Xi$-semistable torsion-free flat log-connections}\\
&\text{of rank $n$ such that $P_\Xi(\cE_{\bar{s}})=nP_\Xi(\cO_{\mathscr{X}_{\bar{s}}})$}\\
&\text{for every geometric point $\bar{s}\to T$ and}\\
&\operatorname{Res}_{\mathscr{D}_{i,T}}(\nabla)^n=0 \text{ on $\cE|_{\mathscr{D}_{i,T}}$ for every $i$}
\end{aligned}\right\}.
$$
Note that by \Cref{mup}, the condition on the modified Hilbert polynomial is automatic if $\bar{s}$ has characteristic $0$. We also need the subfunctor $\mathscr{M}^{\mathrm{st}}_{\mathscr{X},n}$ parametrizing equivalence classes of families whose geometric fibers are stable.

Let $\mathscr{F} : (\mathbf{Sch}/S)^{\mathrm{op}} \to \mathbf{Sets}$ be a moduli functor. Recall that $\mathscr{F}$ is corepresented by a scheme $M$ over $S$ if there is a morphism $\pi: \mathscr{F} \to M$ that is initial among morphisms from $\mathscr{F}$ to $S$-schemes. We say that $\pi$ universally (resp. uniformly) corepresents $\mathscr{F}$ if, for every morphism (resp. flat morphism) $T\to M$, the projection $\mathscr{F}\times_M T\to T$ corepresents $\mathscr{F}\times_M T$.

Applying Simpson's construction and Langer's extension, we deduce the following theorem. 
\begin{thm}\label{moduli}
The moduli problem $\mathscr{M}_{\mathscr{X},n}$ is uniformly corepresented by a quasi-projective $\mathfrak{o}_K$-scheme $M_{n}$ of finite type. The moduli problem $\mathscr{M}^{\mathrm{st}}_{\mathscr{X}, n}$ is universally corepresented by an open sub-scheme $M_n^{\mathrm{st}}$ of $M_n$. For every geometric point $\Spec(\kappa)$ of $\Spec(\mathfrak{o}_K)$, the set $M_n(\kappa)$ is naturally identified with the set of $S$-equivalence classes of semistable $\Lambda$-modules on $X_\kappa$ satisfying the conditions defining $\mathscr{M}_{\mathscr{X},n}$. 
\end{thm}
\begin{remark} 
\begin{enumerate}\item
We need to address the fact that these moduli are only uniformly corepresented. This causes some extra difficulties in the sequel of the article.
\item If $\kappa$ is algebraically closed of characteristic $0$, then $M_n(\kappa)$ is naturally identified with the set of isomorphism classes of semisimple objects of rank $n$ in the category of locally free flat log-connections with nilpotent residues on $(\mathscr{X}_\kappa,\mathscr{D}_\kappa)$. Indeed, by \Cref{mup}, every nonzero saturated $\nabla$-invariant subsheaf of $\cE$ has the same reduced modified Hilbert polynomial as $\cE$.
\item Being locally free $\mathcal{O}_X$-modules is an open condition for families, but we will not restrict to this open subspace of the moduli space. The local freeness is automatic in characteristic $0$.  
\end{enumerate}
\end{remark}
We remark that Simpson constructs the moduli space of Gieseker semistable $\Lambda$-modules with fixed Hilbert polynomial over $\mathbb{C}$ in \cite[Theorem~4.7]{Simpson1}. His construction also works over any field of characteristic zero. In mixed characteristic, Langer proved the boundedness theorem for pure sheaves on the geometric fibers of a projective morphism in \cite[Theorem~4.4]{Langer0}. Combining this with Seshadri's relative geometric invariant theory, he constructed the moduli spaces of semistable sheaves \cite[Theorem~4.1]{Langer1} and of semistable $\Lambda$-modules \cite[Theorem~1.1]{Langer2} for projective families with geometrically connected fibers over a base of finite type over a noetherian universally Japanese ring. Langer later extended the construction to projective families over an arbitrary noetherian base in \cite[Theorem~1.1]{Langer21}.

We need the following GIT presentation of Simpson underlying the construction.
\begin{prop}\label{framemoduli}
Let $P=nP_\Xi(\cO_{\mathscr X_{\bar s}})$ be the Hilbert polynomial of the corresponding $\Lambda$-module, where $\bar s$ is a geometric point of $\Spec \mathfrak{o}_K$. For $N$ sufficiently large, consider the functor assigning to an $\mathfrak{o}_K$-scheme $T$ the set of isomorphism classes of pairs $(\cF_T,\alpha_T)$, where $\cF_T$ is a $T$-family of semistable $\Lambda_T$-modules on $X_T$ satisfying the conditions defining $\mathscr{M}_{\mathscr{X},n}$, with underlying $\cO_{X_T}$-module flat over $T$ and torsion free on each geometric fiber with Hilbert polynomial $P$, and
$$ \alpha_T: \mathcal{O}_T^{\oplus P(N)} \xrightarrow{\sim} p_{T,*}\bigl(\cF_T(N)\bigr) $$
is an isomorphism, which we call a frame. Here $p_T:X_T\to T$ denotes the projection. This functor is represented by a quasi-projective $\mathfrak{o}_K$-scheme $Q_{n}$.

The group $G=\operatorname{SL}_{P(N), \mathfrak{o}_K}$ acts on $Q_{n}$ by change of framing. There exists a relatively ample $G$-linearized line bundle on $Q_{n}$ for which every geometric point is GIT-semistable, and the GIT quotient is identified with $M_{n}$:
$$ \psi:Q_{n}\longrightarrow Q_{n}\mathbin{/\!/}G \xrightarrow{\sim}M_{n}. $$
The morphism $\psi$ is affine and surjective. Two geometric points of $Q_{n}$ have the same image under $\psi$ if and only if their underlying $\Lambda$-modules are $S$-equivalent. Each geometric fiber of $\psi$ contains a unique closed orbit, corresponding to the polystable representative of that $S$-equivalence class.
\end{prop}
\begin{proof}[Proof of \Cref{moduli} and \Cref{framemoduli}]
We first omit the residue condition. In view of \ref{LambdaM} and \ref{Hilbert}, both assertions then follow from Simpson's construction \cite[Theorem~3.8, Corollary~4.6 and Theorem~4.7]{Simpson1} as extended in \cite[Theorem~1.1]{Langer21}. Let $q:Q\to M$ be the corresponding GIT quotient and $(\cE,\nabla)$ the universal log-connection on $\mathscr{X}_Q$.

By torsion-freeness, $\cE(-\mathscr{D}_{i,Q})\to\cE$ is injective on every geometric fiber. Hence $\cE|_{\mathscr{D}_{i,Q}}$ is flat over $Q$ by \cite[Tag~046Y]{Stacks}. Thus the equations $\operatorname{Res}_{\mathscr{D}_{i,Q}}(\nabla)^n=0$ define a $G$-invariant closed subscheme $Q_n\subseteq Q$ representing the functor in \Cref{framemoduli}.

Simpson's construction ensures that every geometric point of $Q_n$ is semistable for the restricted linearization. By \cite[Lemma~5.2.11, Theorems~6.3.3 and~9.1.4]{Alper}, the quotient $M_n=Q_n\mathbin{/\!/}G$ is finite over $M$, hence quasi-projective over $\mathfrak{o}_K$. The assertions on closed orbits and $S$-equivalence follow from those for $Q$, since on each geometric fiber $Q_n$ contains the orbit closures of its points.

The same argument as in the proof of \cite[Theorem~1.21]{Simpson1} gives uniform corepresentability, using \cite[Proposition~5.2.9 and Theorem~7.2.1]{Alper}. Over the stable locus, the $\mathrm{PGL}_{P(N),\mathfrak{o}_K}$-torsor $Q^{\mathrm{st}}\to M^{\mathrm{st}}$ (cf.~\cite[p.~253]{Langer0}) restricts by faithfully flat descent to a torsor $Q_n^{\mathrm{st}}\to M_n^{\mathrm{st}}$, whence universal corepresentability.
\end{proof}

\subsubsection{}
For the moduli problem we have constructed, its generic fiber allows a natural decomposition. 

In this part, we discuss a decomposition of $M_n$. 

For every nonempty subset $I\subseteq\{1,\ldots,m\}$, put
$$ D_I:=\bigcap_{i\in I}D_i, \qquad D_I^\circ:=D_I\setminus\bigcup_{j\notin I}D_j. $$
Similarly defined is $\mathscr{D}_I^\circ$. We know that $\mathscr{D}_I^\circ$ is a gerbe over $D_I^\circ$ banded by $\mu_r^{I}$. 

Let $S$ be an $\mathfrak{o}_K$-scheme. Any quasi-coherent sheaf $\cF$ on $\mathscr{D}_{I,S}^\circ$ has a canonical character decomposition 
$$\cF=\bigoplus_{\chi\in \mathrm X^\ast(\mu_r^{I})} \cF_{\chi}
$$
where the inertia action of $\mu_r^I$ on $\cF_{\chi}$ is via $\chi$. If $\cF$ is locally free, then each $\cF_\chi$ is locally free as well. It therefore has constant rank on each connected component. 

\begin{prop} 
Let $\cE$ be a locally free sheaf of rank $n$ on $\mathscr{X}_S$. For every nonempty $I\subseteq\{1,\ldots,m\}$, every irreducible component $Z$ of $D_I^\circ$, and every $\chi\in (\frac{1}{r}\mathbb{Z}/\mathbb{Z})^I$, fix integers $n_{Z,\chi}\geq 0$ with 
$$\sum_{\chi}n_{Z,\chi}=n.$$
Then the locus in $S$ consisting of points $s$ such that, for every geometric point $\bar{s}\rightarrow S$ over $s$ and every $I,Z, \chi $,  the rank of the locally free sheaf $(\cE_{\bar{s}}|_{ \pi^{-1}(Z)_{\bar{s}}})_\chi$ is $n_{Z,\chi}$,  is open and closed in $S$. 
\end{prop}
\begin{proof}
The only issue is that $Z$ may not have geometrically irreducible fibers. Indeed, if all its fibers are geometrically irreducible, then $S$ is a disjoint union of the loci obtained by varying the rank data. Each locus is open and hence closed. 

In general, we can take a finite \'etale base change $R'$ of $\mathfrak{o}_K$ so that $Z_{R'}$ is a disjoint union of irreducible components with geometrically irreducible fibers (see the proof of \Cref{Stein}). Our locus becomes open and closed in $S_{R'}$, so it must itself be open and closed by fpqc descent.
\end{proof}

We make the following definition.
\begin{definition}\label{lwd}
A geometric local weight datum of rank $n$ is a collection
$$ (n_{Z,\chi})_{I,Z,\chi} $$
of nonnegative integers indexed by nonempty subsets $I\subseteq\{1,\ldots,m\}$, $Z\in\operatorname{Irr}(D_{I,\overline K}^\circ)$ and $\chi\in(\frac1r\mathbb Z/\mathbb Z)^I$, such that
$$ \sum_\chi n_{Z,\chi}=n. $$
The group $\operatorname{Gal}(\overline K/K)$ acts naturally on geometric local weight data by permuting the irreducible components $Z$.  A local weight datum $\cR$ is an orbit under this action. 

Let $q$ be a positive integer prime to $r$. We say that $\cR$ is $q$-invariant if, for some $(n_{Z,\chi})_{I,Z,\chi}\in\cR$, we have
$$ (n_{Z,q\chi})_{I,Z,\chi}\in\cR. $$
\end{definition}
Let $\bar{s}$ be a geometric point of a $K$-scheme $S$. The local weight datum of a locally free sheaf $\cE$ on $\mathscr X_{\bar{s}}$ is the orbit of
$$ n_{Z,\chi}=\operatorname{rk}\bigl((\cE|_{\pi^{-1}(Z)_{\bar{s}}})_\chi\bigr), $$
where we have chosen a $K$-embedding $\overline K\hookrightarrow\kappa(\bar{s})$. This orbit is independent of the choice of the embedding.

Let $\cR$ be a local weight datum of rank $n$. Consider the moduli problem $\mathscr{M}_{\mathscr{X}_K, \cR}: \mathbf{Sch}_{K}^{\mathrm{op}}\rightarrow \mathbf{Set}$, which assigns to a $K$-scheme $T$ the set
$$
\mathscr{M}_{\mathscr{X}_K, \cR}(T) = \left\{
\begin{aligned}
&\text{objects in $\mathscr{M}_{\mathscr{X}, n}(T)$ such that for every geometric point $\bar{s}$ of $T$} \\
&\text{$(\cE_{\bar{s}},\nabla_{\bar{s}})$ is locally free and has local weight datum $\mathcal{R}$}
\end{aligned}
\right\}. $$
Similarly, $\mathscr{M}^{\mathrm{st}}_{\mathscr{X}_K, \cR}$ is defined. 

The moduli problem $\mathscr{M}_{\mathscr{X}_K,\cR}$ is universally corepresented by an open and closed subscheme $M_{\cR,K}$ of $M_{n,K}$. Indeed, after a finite unramified Galois extension of $K$ as in the proof of \Cref{Stein}, this follows from the preceding proposition applied to each representative of $\cR$. The union of the corresponding open and closed subschemes is Galois invariant and hence descends to $K$.

We therefore have a decomposition
$$ M_{n,K}=\coprod_{\cR}M_{\cR,K}, $$
where the disjoint union is taken over all compatible local weight data of rank $n$. We denote by
$$ M_{\cR}:=\overline{M_{\cR,K}}^{M_n} $$
the Zariski closure of $M_{\cR,K}$ in $M_n$.

\subsection{Analytification}
\subsubsection{GAGA}
Recall that $K$ is the fraction field of our base ring $\mathfrak{o}_K$. It is an affinoid field. In this subsection, let $S=\Spec(A)$ with $A$ an affinoid $K$-algebra.  Recall that for any $A$-scheme $Y$ locally of finite type, its relative analytification is a final object $Y^{\mathrm{an}}\rightarrow Y$ in the category of classical rigid spaces over $\Sp(A)$ equipped with a map to $Y$ as locally-ringed Grothendieck-topologized spaces over $A$. We also write $Y^{\mathrm{an}}$ for the associated adic space over $S^{\mathrm{an}}=\Spa(A)$. 

The following proposition is a direct corollary of K\"opf's relative analytification GAGA theorem. 
\begin{prop}\label{GAGA}
The analytification induces an equivalence of categories
$$ \mathrm{Conn}((X_S, D_S)/S) \xrightarrow{\sim} \mathrm{Conn}((X^{\mathrm{an}}_S,D^{\mathrm{an}}_S)/S^{\mathrm{an}}) $$
between coherent relative log-connections on $(X_S, D_S)/S$ and those on 
$$(X^{\mathrm{an}}_S,D^{\mathrm{an}}_S)/S^{\mathrm{an}},$$ where the latter are defined using analytic differentials as usual.  This equivalence preserves local freeness, integrability and Hilbert polynomials, and matches up residues. Hence it restricts to an equivalence between the algebraic and analytic semistable parabolic connections.
\end{prop}

\begin{proof}
By relative GAGA for proper schemes, analytification induces an equivalence between coherent sheaves on $X_S$ flat over $S$ and coherent sheaves on $X_S^{\mathrm{an}}$ flat over $S^{\mathrm{an}}$; see \cite[\S5-\S6]{Ko} and also \cite[Example~3.2.6]{Conrad2}. We need to check that the additional datum of a log-connection is also preserved.

Let $\cE$ be a coherent sheaf on $X_S$. Recall that the logarithmic Atiyah extension of $\cE$ is a short exact sequence:
$$ 0 \longrightarrow \cE\otimes \Omega^1_{X_S/S}(\log D_S) \longrightarrow P^{1,\log}_{(X_S,D_S)/S}(\cE) \longrightarrow \cE \longrightarrow 0. $$
Here $P^{1,\log}_{(X_S,D_S)/S}(\cE)$ is the sheaf of first logarithmic principal parts of $\cE$. Equivalently, it is obtained from the usual first principal parts by replacing $\Omega^1_{X_S/S}$ with $\Omega^1_{X_S/S}(\log D_S)$. There is a natural bijection between log-connections
$$ \nabla:\cE\longrightarrow \cE\otimes \Omega^1_{X_S/S}(\log D_S) $$
and $\cO_{X_S}$-linear splittings of the logarithmic Atiyah extension. The same statement also holds in the setting of rigid spaces over $S^{\mathrm{an}}$. 

Since analytification carries closed immersions to closed immersions and is exact on coherent sheaves, we have $\bigl(\Omega^1_{X_S/S}(\log D_S)\bigr)^{\mathrm{an}}$ (resp. $\bigl(P^{1,\log}_{(X_S,D_S)/S}(\cE)\bigr)^{\mathrm{an}}$) canonically isomorphic to $\Omega^1_{X_S^{\mathrm{an}}/S^{\mathrm{an}}}(\log D_S^{\mathrm{an}})$ (resp. $P^{1,\log}_{(X_S^{\mathrm{an}},D_S^{\mathrm{an}})/S^{\mathrm{an}}}(\cE^{\mathrm{an}})$). Thus the logarithmic Atiyah sequence analytifies to the logarithmic Atiyah sequence of $\cE^{\mathrm{an}}$:
$$ 0 \longrightarrow \cE^{\mathrm{an}}\otimes \Omega^1_{X_S^{\mathrm{an}}/S^{\mathrm{an}}}(\log D_S^{\mathrm{an}}) \longrightarrow P^{1,\log}_{(X_S^{\mathrm{an}},D_S^{\mathrm{an}})/S^{\mathrm{an}}} (\cE^{\mathrm{an}}) \longrightarrow \cE^{\mathrm{an}} \longrightarrow 0. $$
Under the analytification functor, splittings of the algebraic logarithmic Atiyah sequence correspond exactly to splittings of the analytic logarithmic Atiyah sequence. Thus log-connections on $\cE$ are in bijection with log-connections on $\cE^{\mathrm{an}}$. 

By the definition of parabolic connections, the equivalence of categories certainly establishes an equivalence of categories between algebraic and analytic parabolic connections, and the rest of the assertions are immediate. 
\end{proof}

Recall that \Cref{framemoduli} provides a quasi-projective $\mathfrak{o}_K$-scheme $Q_{n}$ that is our moduli of framed torsion free semistable parabolic connections. We denote by $Q_{n}^{\mathrm{an}}=(Q_{n,K})^{\mathrm{an}}$ the analytification of the generic fiber of $Q_{n}$. 

\begin{cor}\label{analytic}
Let $N$ be the same integer as in \Cref{framemoduli}. For any rigid analytic space $T$ over $K$, there is a bijection between $Q_{n}^{\mathrm{an}}(T)$ and the set of isomorphism classes of pairs $(\cF_T,\alpha_T)$, where $\cF_T$ is a $T$-family of semistable $\Lambda_T$-modules on $X_T^{\mathrm{an}}:=X_K^{\mathrm{an}}\times_{\Spa(K)}T$ satisfying the conditions of \Cref{framemoduli}, with underlying $\cO_{X_T^{\mathrm{an}}}$-module locally free by \Cref{locallyfree} and Hilbert polynomial $P$ on each geometric fiber, and
$$ \alpha_T: \mathcal{O}_T^{\oplus P(N)} \xrightarrow{\sim} p_{T,*}\bigl(\cF_T(N)\bigr) $$
is a framing. Here $p_T:X_T^{\mathrm{an}}\to T$ denotes the projection. 

Moreover, any $T$-family $\cF_T$ of semistable $\Lambda_T$-modules on $X_T^{\mathrm{an}}:=X_K^{\mathrm{an}}\times_{\Spa(K)}T$ satisfying the same conditions defines a unique morphism $\beta: T\rightarrow M^{\mathrm{an}}_{n}$ so that for any affinoid open $U\subseteq T$ and any framing $\alpha_U$ of the restricted family $\cF_T|_{X^{\mathrm{an}}_U}$, the associated morphism $u: U\rightarrow Q_{n}^{\mathrm{an}}$ satisfies $\beta|_U=\psi^{\mathrm{an}}\circ u$. 
\end{cor}
\begin{proof}
Suppose first that $T=\Spa(A)$ for a $K$-affinoid algebra $A$.  By \cite[Proposition~A.3.1]{ConradU}, there is a natural bijection $Q_{n,K}(A)\xrightarrow{\sim}Q_{n}^{\mathrm{an}}(T)$. By \Cref{GAGA}, the families occurring in the statement correspond to the families on $X\times \Spec(A)$ occurring in \Cref{framemoduli}. Again, by the GAGA theorem (see \cite[Example 3.2.6]{Conrad2}), the framings also correspond under analytification. This establishes the assertion in the affinoid case. 

The bijections in the affinoid cases are compatible with restriction. For general $T$, the local classifying morphisms on an admissible affinoid covering glue uniquely to a morphism $T\to Q_{n}^{\mathrm{an}}$. The local isomorphisms between the given family and the pullback of the universal framed family also glue, since framing-preserving isomorphisms are unique. This gives the asserted bijection. 

The final assertion follows because frames exist locally and the induced morphisms to $M^{\mathrm{an}}_{n}$ are independent of the frames and hence glue together. 
\end{proof}

\begin{prop}\label{pKp}
Let $K'/K$ be a finite extension, and let $\mathfrak{o}_{K'}$ be its valuation ring. Denote by $\mathfrak{Q}_{n}$ the formal completion of $Q_{n}$ along its special fiber and $\mathfrak{Q}_{n, K}$ the Raynaud generic fiber of $\mathfrak{Q}_{n}$. Then, the set $\mathfrak{Q}_{n, K}(K')$ consists of isomorphism classes of framed parabolic connections $\bigl((\mathcal{E}_{K'},\nabla_{K'}),\alpha_{K'}\bigr)$ on $(X_{K'},D_{K'})$ that extend to framed $\mathfrak{o}_{K'}$-flat families $\bigl((\mathcal{E}_{\mathfrak{o}_{K'}},\nabla_{\mathfrak{o}_{K'}}),\alpha_{\mathfrak{o}_{K'}}\bigr)$ on $(X_{\mathfrak{o}_{K'}},D_{\mathfrak{o}_{K'}})$ satisfying the conditions of \Cref{framemoduli}, whose geometric fibers are torsion free and $p_{\Xi}$-semistable. 
\end{prop}
\begin{proof}
Since $\mathfrak{o}_K$, hence $\mathfrak{o}_{K'}$, is complete and $\mathfrak{o}_{K'}=(K')^{\circ}$, we have natural bijections,  $$Q_{n}(\mathfrak{o}_{K'})\xrightarrow{\sim}\mathfrak{Q}_{n}(\mathfrak{o}_{K'})\xrightarrow{\sim}\mathfrak{Q}_{n,K}(K').$$
Moreover, $Q_{n}$ is separated over $\mathfrak{o}_K$, hence $Q_{n}(\mathfrak{o}_{K'})\rightarrow Q_{n}(K')$ is injective. The assertion of the proposition then follows. 
\end{proof}

We will show that if a parabolic connection admits a lattice, then it admits a $p_{\Xi}$-semistable lattice with torsion free special fiber. 

\subsubsection{Semistable lattices}

We need the following variant of Langer's Langton-type semistable replacement theorem  \cite[Theorem 5.3]{Langer2}.

\begin{thm}
\label{smimod}
Let $S=\operatorname{Spec} V$ be an $\mathfrak{o}_K$-scheme, where $V$ is a discrete valuation ring.  Let $(\mathcal{E},\nabla_{\mathcal{E}})$ be an $S$-flat coherent log-connection on $(\mathscr{X}_S, \mathscr{D}_S)$. Assume that the geometric generic fiber $(\mathcal{E}_{\bar\eta},\nabla_{\mathcal{E},\bar\eta})$ is $p_\Xi$-semistable.  Then there exists a coherent subsheaf $ \mathcal G\subseteq \mathcal{E} $ such that $\mathcal G$ is preserved by $\nabla_{\mathcal{E}}$, the induced log-connection on $\mathcal G$ satisfies
$$ (\mathcal G_\eta,\nabla_{\mathcal G,\eta}) = (\mathcal{E}_\eta,\nabla_{\mathcal{E},\eta}), $$
and the special fiber $     (\mathcal G_s,\nabla_{\mathcal G,s})$ is $p_\Xi$-semistable as a log-connection.  In particular, $\mathcal G_s$ is pure of dimension $d$. 
\end{thm}

\begin{proof}
The proof is the same Langton-Langer elementary modification argument as in \cite[Theorem~5.3]{Langer2}, applied to the corresponding logarithmic Lie algebroid $L$ on $\mathscr{X}_S$, with the Hilbert polynomial replaced throughout by Nironi's modified Hilbert polynomial $P_\Xi$.

Indeed, the properties of the Hilbert polynomial used in the proof of \cite[Theorem~5.3]{Langer2} remain valid for $P_\Xi$.  The modified Hilbert polynomial is additive in short exact sequences \cite[Remark~3.11]{Nironi}, and it is constant in flat families \cite[Lemma~3.16]{Nironi}.  Moreover, the coefficients of $P_{\Xi}$ have the same discreteness properties as those of an ordinary Hilbert polynomial and the quotient categories $\mathrm{Coh}^L_{d,d'}$, their reduced Hilbert polynomials, and the numerical inequalities appearing in the proof of \cite[Theorem~5.3]{Langer2} carry over with $P_\Xi$ in place of the ordinary Hilbert polynomial (by \cite[Proposition~3.6, Corollary~3.7]{Nironi}).

Therefore the arguments in \cite{Langer2} can be used unchanged and we obtain an $L$-submodule $\mathcal G\subseteq\mathcal{E}$ with $\mathcal G_\eta=\mathcal{E}_\eta$ whose special fiber is $p_\Xi$-semistable.  In particular, $\mathcal G_s$ is torsion free.\end{proof}

\begin{thm}\label{semired}
Let $L$ be a finite extension of $K$ and $x\in \mathfrak{M}_{n,K}(L)\cong M_{n}(L^{\circ})$. Then there is a finite extension $L'/L$ such that, viewed as a point in $\mathfrak{M}_{n,K}(L')\subseteq M_{n}^{\mathrm{an}}(L')$, $x$ corresponds to an $S$-equivalence class of  $p_\Xi$-semistable torsion free parabolic connections $(\mathcal{E}_{L'},\nabla_{L'})$ on $(X_{L'},D_{L'})$ that has a representative which can be extended to framed $(L')^{\circ}$-flat families $(\mathcal{E}_{(L')^{\circ}},\nabla_{(L')^{\circ}})$ on $(X_{(L')^{\circ}},D_{(L')^{\circ}})$ whose geometric fibers are $p_{\Xi}$-semistable and have modified Hilbert polynomial $nP_{\Xi}(\mathcal{O}_{\mathscr{X}_K})$. 
\end{thm}
\begin{proof}
After replacing $L$ by a finite extension, we may assume that $x$ lifts to a point in $Q^{\mathrm{an}}_{n}(L)$ which then lies in the subset $\mathfrak{Q}_{n,K}(L)\cong {Q}_{n}(L^{\circ})$. Applying the semistable reduction theorem \cite[Theorem A.8]{AHLH} to the map $[Q_{n}/GL_{P(N), \mathfrak{o}_K}]\rightarrow M_{n}$ (see \Cref{framemoduli}), we deduce that there is a further field extension $L'/L$ such that $x$ comes from a point in $[Q_{n}/GL_{P(N), \mathfrak{o}_K}]\bigl((L')^{\circ}\bigr)$. 
\end{proof}

\section{Construction of the Verschiebung map}\label{Versc}
\subsection{Radius of convergence map} 
\subsubsection{Norms}
\label{norms}
Let $L$ be a complete non-archimedean field. 

Let $U=\operatorname{Spa}(A,A^+)$ be an affinoid space over $\Spa(L, L^{\circ})$, and endow $A$ with the supremum seminorm
$$ \lVert f\rVert_U := \sup_{x\in \mathcal{M}(A)}\lvert f(x)\rvert. $$
Here $\mathcal{M}(A)$ is the Berkovich spectrum of $A$, the set of rank one points of $U$. It is a norm if $A$ is reduced, and in this case, it is equivalent to any Banach norm defining the topology of $A$ \cite[1.3.2, 2.1.4]{Berkovich0}. Let $\operatorname{Sh}(U)$ denote the Shilov boundary of $U$ and put $\operatorname{Sh}(A)=\operatorname{Sh}(U)$. It is a non-empty finite set (cf. \cite[2.4.5]{Berkovich0}) of $\cM(A)$ characterized by the property that every analytic function attains its supremum on $\operatorname{Sh}(U)$: 
\begin{equation}  \lVert f\rVert_U = \max_{\xi\in\operatorname{Sh}(U)} \lVert f(\xi)\rVert_\xi.\end{equation} 
The reduction map identifies $\operatorname{Sh}(U)$ with the generic points of the irreducible components of the canonical reduction of $U$; see \cite[2.4.4]{Berkovich0}. In particular,  if the canonical reduction of $U$ is integral, then $\operatorname{Sh}(U)$ consists of a single point $\xi$, namely the rank-one point lying above its generic point. In this case,
\begin{equation}
\label{genericpt}
\lVert f\rVert_U = \lVert f(\xi)\rVert_\xi.
\end{equation}
Note that any formal model of an affinoid $K$-analytic space with reduced special fiber is the canonical model. 

Let $\mathcal{E}$ be a vector bundle of rank $n$ on $U$. Assume that $\mathcal{E}$ is free on $U$ and admits a basis $e_1,\ldots,e_n$. For a section $s$ of $\cE$ over $U$, if 
$$ s=\sum_{\nu=1}^n f_\nu e_\nu \in\Gamma(U,\mathcal{E}), $$ then we set $$ \lVert s\rVert_U := \max_{1\leq\nu\leq n}\lVert f_\nu\rVert_U. $$
This defines a seminorm on $\Gamma(U,\mathcal{E})$ and any choice of basis gives an equivalent seminorm. For every $x\in\mathcal{M}(A)$, the chosen basis induces the seminorm
$$ \lVert s(x)\rVert_x:= \max_{1\leq\nu\leq n}\lvert f_\nu(x)\rvert. $$
Thus $\lVert s\rVert_U$ is equal to the supremum of $\lVert s(x)\rVert_x$ over all points $x\in \cM(A)$, and this supremum is achieved  on the Shilov boundary:
\begin{equation*}  \lVert s\rVert_U = \max_{\xi\in\operatorname{Sh}(U)} \lVert s(\xi)\rVert_\xi.\end{equation*}
When $ \mathrm{Sh}(U)$ consists of a single point $\xi$, we have
\begin{equation}  \lVert s\rVert_U =  \lVert s(\xi)\rVert_\xi.\end{equation}
Thus, if $U$ is reduced and $\operatorname{Sh}(U)=\{\xi\}$, a series of sections of $\cE$ converges on $U$ if and only if its terms evaluated at $\xi$ tend to zero.

Let $E$ be a Banach space over $K$. Recall that the spectral radius of a bounded operator $D$ on $E$ is defined by $$\rho_E(D):= \lim_{s\to\infty} \left\lVert D^{s} \right\rVert _{E, \mathrm{op}} ^{1/s}, $$ 
 where $\lVert \cdot\rVert _{E, \mathrm{op}}$ denotes the associated operator norm.  

If $E$ is a finite module over an affinoid $K$-algebra, it has a Banach module norm (i.e. a Banach norm compatible with its topology). Since all Banach module norms on a finite module over an affinoid algebra are equivalent, the spectral radius $\rho_E(D)$ is defined and is independent of the choice of such a norm.

The following technical lemma will be used multiple times.  
\begin{lem}\label{radge}
Let $A$ be an integral affinoid algebra over $K$ such that $\operatorname{Sh}(A)=\{\xi\}$, and let $E$ be a non-zero finite projective $A$-module. Put $E_\xi=E\widehat{\otimes}_A \cH(\xi).$  Let $D$ be a bounded $K$-linear differential operator of finite order on $E$.  Extend $D$ to $E_\xi$. For any Banach $A$-module norm on $E$ and $\cH(\xi)$-vector space norm on $E_\xi$, there is a constant $c\geq 1$, such that for all $n$ we have 
$$
c^{-1}\lVert D^n \rVert_{E,\mathrm{op}}   \leq \lVert D^n \rVert_{E_{\xi},\mathrm{op}} \leq c \lVert D^n \rVert_{E,\mathrm{op}}. $$
In particular,
$$ \rho_E(D)=\rho_{E_\xi}(D). $$
\end{lem}
\begin{proof}
Indeed, we will choose special norms so that $$\lVert D^n \rVert_{E,\mathrm{op}}=\lVert D^n \rVert_{E_\xi,\mathrm{op}}$$ for all $n$. Since all Banach $A$-module norms are equivalent on the finite $A$-module $E$ and $\cH(\xi)$-vector space norms on $E_\xi$ are also equivalent, this suffices to prove the result. 

We equip $A$ with the multiplicative norm $|\cdot|_{\xi}$.  By projectivity, $E$ is a direct summand of $A^N$ for some $N\geq 1$.  We equip $E$ and $E_\xi$ with the induced norms from $A^N$ and $\mathcal{H}(\xi)^N$, respectively. Then the inclusion $E\hookrightarrow E_\xi$ is isometric and $\lVert as\rVert_{E_\xi}=|a|\lVert s\rVert_{E_\xi}$ for $a\in \mathcal{H}(\xi)$ and $s\in E_{\xi}$. 

By definition of the operator norms, for all $n\geq 1$ we have $$\lVert D^n \rVert_{E, \mathrm{op}} \leq \lVert D^n \rVert_{E_\xi, \mathrm{op}}. $$

We prove the reverse inequality. Suppose that $D$ is a differential operator of order $f$. Recall the standard binomial identities: for $k=0, 1, \ldots, nf$, we have
$$ \sum_{j=0}^{nf+1}(-1)^j\binom{nf+1}{j} j^k=0. $$
For $a\in A\setminus\{0\}$ and $s\in E$, since $D^n$ is then a differential operator of order at most $nf$, $a^{-j}D^n(a^{j-1}s)$ is a linear combination of elements of $E[1/a]$, independent of $j$, with coefficients given by polynomials in $j$ with coefficients in $\mathbb{Q}$ of degree at most $nf$. We deduce that  
$$D^{n}(s/a)=\sum_{j=1}^{nf+1}(-1)^{j-1}\binom{nf+1}{j}\,a^{-j}D^n(a^{j-1}s).$$
Consequently,
\begin{equation}\label{frac}
\lVert D^n(s/a)\rVert_{E_\xi} \leq \max_{1\leq j\leq nf+1}|a|_\xi^{-j}\lVert D^n(a^{j-1}s)\rVert_{E} \leq \lVert D^n\rVert_{E, \mathrm{op}}\lVert s/a\rVert_{E_{\xi}}.
\end{equation}
Since $E\otimes_A \mathrm{Frac}(A)$ is dense in $E_\xi$, \eqref{frac} implies that for all $s\in E_\xi$ we have
$$\lVert D^n(s)\rVert_{E_\xi}\leq \lVert D^n \rVert_{E, \mathrm{op}} \lVert s \rVert_{E_\xi}.
$$
Therefore, $$\lVert D^n\rVert_{E_\xi,\mathrm{op}}\leq \lVert D^n \rVert_{E, \mathrm{op}}.
$$

The equality of spectral radii is immediate. 
\end{proof}

\subsubsection{}
Recall that $(\fX,\fD)$ denotes the formal completion of the pair $(X,D)$ along the special fiber. Let $\xi_{{\widetilde{K}}}$ be the generic point of $X_{{\widetilde{K}}}$. Then the preimage of $\xi_{{\widetilde{K}}}$ under the specialization map
$$ \mathrm{sp}: \fX_K \longrightarrow X_{{\widetilde{K}}} $$
consists of a single point of rank one. We denote this point by $\xi$. Let $(\cE,\nabla)$ be a coherent integrable log-connection on $(\fX_K,\fD_K)$. 


Let $\fU\subseteq \fX-\mathfrak{D}$ be an open affine formal subscheme admitting an étale coordinate system $x_1, \ldots, x_d$. For $1\leq i\leq d$, let $\partial_i:=\frac{\partial}{\partial x_i}$. The restriction $(\mathcal{E}|_{\mathfrak{U}_K}, \nabla|_{\mathfrak{U}_K})$ is a connection (i.e. there is no log-pole). We define the (generic) radius of convergence $$ \operatorname{rad}(\cE,\nabla):=\omega \cdot \lim_{\substack{s \rightarrow \infty}} \left( \max_{|\underline{k}|=s} \lVert \partial^{\underline{k}} \rVert _{\cE_{\xi}, \mathrm{op}}\right)^{-1/s},
$$
where for $\underline{k}=(k_1,\ldots,k_d)\in\mathbb N^d$, we denote $|\underline{k}|:=k_1+\cdots+k_d $ and $\partial^{\underline{k}}=\nabla_{\partial_1}^{k_1}\cdots \nabla_{\partial_d}^{k_d}$, where a norm on $\cE_{\xi}$ as a finite-dimensional $\cH(\xi)$-vector space is chosen. Note that the definition is certainly independent of such a norm on ${\cE_\xi}$ as long as the limit exists. 

\begin{remark}
Let $(\cE,\nabla)$ be a locally free log-connection on $(X_K, D_K)$. We can then define its radius of convergence using the analytification functor given by \Cref{GAGA}. Since the radius of convergence depends only on the restriction to an open neighborhood of the point $\xi$, the definition extends to log-connections on $(\mathscr{X}_K, \mathscr{D}_K)$ and parabolic connections on $(X_K, D_K)$. 
\end{remark}

It is proved in \cite{AOSY} that the limit exists and is independent of the chosen coordinate system. When $d=1$, it agrees with Kedlaya's intrinsic generic radius of convergence defined in \cite[Def. 9.4.7]{Kedlaya}. In fact, we have the following theorem.

\begin{prop}[AOSY]\label{separating}
The radius of convergence $\operatorname{rad}(\cE,\nabla)$ is well-defined, and is independent of the chosen formal coordinate system.  Moreover, we have \begin{equation}\label{dimensionsep} \operatorname{rad}(\cE,\nabla)=\omega\cdot \min_{i=1,\ldots, d} \left \{ \rho_{\cE_{\xi}}(\nabla_{\partial_{i}})^{-1} \right\}\in\ ] 0,1]. 
\end{equation}
\end{prop}

For a rigid analytic space $M$ over $K$, let $|M|^{\mathrm{Berk}}$ denote the set of maximal points of $M$. Associating to each point its maximal generalization defines a surjective map
$$ \operatorname{sep}_M\colon M\longrightarrow |M|^{\mathrm{Berk}}, $$
and we endow $|M|^{\mathrm{Berk}}$ with the quotient topology; see \cite[Ch.~0, 2.3(c)]{FK} and \cite[8.1.6, Lemma~8.1.7(ii)]{Huber}. If $z$ is a point of $M$ with completed residue field $(\cH(z), \cH(z)^+)$, then $\operatorname{sep}_M(z)$ is the image of the unique point of $\Spa(\cH(z))$ under the natural morphism $\Spa(\cH(z))\to M$. 

If $M$ is taut, for instance if $M$ is quasi-compact and quasi-separated, then $|M|^{\mathrm{Berk}}$ is Hausdorff \cite[Definition~5.1.2, Lemma~8.1.8(ii)]{Huber}. There is an equivalence between the category of taut rigid analytic spaces over $K$ and the category of Hausdorff strictly $K$-analytic spaces in the sense of Berkovich. Under this equivalence, for a taut rigid analytic space $M$, the underlying topological space of the associated Berkovich space is precisely $|M|^{\mathrm{Berk}}$; see \cite[Proposition~8.3.1, Remark~8.3.2]{Huber} and \cite[Ch.~II, Corollary~C.6.9, Theorem~C.6.12]{FK}. 

\begin{thm}[AOSY]\label{AOSY}
 Let $P$ be a taut rigid space over $K$. Let $\mathcal{E}$ be a locally free sheaf on $(\fX-\fD)_\eta\times_{K} P$, which is flat over $P$, and is endowed with a  relative  flat connection $\nabla:\mathcal{E}\rightarrow\mathcal{E}\otimes\Omega^1_{(\fX-\fD)_\eta\times_{K} P/P}$. Then, there exists a unique continuous function $$\mathrm{rad}_{(\mathcal{E},\nabla)}\colon P\rightarrow\left]0,1\right]$$ such that the following condition holds: given a point $z\in P$ with completed residue field $(\cH(z), \cH(z)^+)$, we have 
 $$\mathrm{rad}_{(\mathcal{E},\nabla)}(z)=\mathrm{rad}(\mathcal{E}_{z}, \nabla_z), $$
 where $(\mathcal{E}_{z},\nabla_z)$ is the pullback of $(\mathcal{E},\nabla)$ to $(\fX-\fD)_\eta\times_{K}\Spa(\cH(z))$.
\end{thm}
The proof appears in a companion article by the authors with K. Shimizu and G. Oh.  

\begin{thm-def}\label{formal-quotient}
Applying \Cref{AOSY} to the universal family on $Q_n^{\mathrm{an}}$, we obtain a map, which we still call the radius of convergence map
$$ \operatorname{rad}_{Q}:Q_{n}^{\mathrm{an}}\longrightarrow ]0,1]. $$
It descends uniquely to a continuous function along $\psi^{\mathrm{an}}$
$$ \operatorname{rad}_{M}:M_{n}^{\mathrm{an}}\longrightarrow ]0,1]. $$
\end{thm-def}
\begin{proof}
The universal framed parabolic connection on $\mathfrak{X}_\eta\times Q_n^{\mathrm{an}}$ restricts to a framed connection on $(\mathfrak{X}-\mathfrak{D})_\eta\times Q_n^{\mathrm{an}}$ (i.e. a connection without logarithmic poles and independent of multi-indices), so we can apply \Cref{AOSY}. By construction, $\operatorname{rad}_Q$ is $G^{\mathrm{an}}$-invariant. If $x,x'\in Q_n^{\mathrm{an}}$ have the same image in $M_n^{\mathrm{an}}$, then the closures (taken in the Berkovich analytic topology) of their $G^{\mathrm{an}}$-orbits intersect \cite[Chapter 3, Thm.~1.6(2)]{Maculan}. Since $\operatorname{rad}_Q$ is continuous and $G^{\mathrm{an}}$-invariant, it is constant on the closure of every $G^{\mathrm{an}}$-orbit. Hence
$$ \operatorname{rad}_Q(x)=\operatorname{rad}_Q(x'). $$ Thus there is a unique function $$ \operatorname{rad}_M: |M_n^{\mathrm{an}}|^{\mathrm{Berk}}\longrightarrow ]0,1] $$ such that $$ \operatorname{rad}_Q = \operatorname{rad}_M\circ\psi^{\mathrm{an}}. $$
Finally, since $\psi: Q_{n}\to M_{n}$ is a good quotient, it is affine, hence $\psi^{\mathrm{an}}: |Q_n^{\mathrm{an}}|^{\mathrm{Berk}}\rightarrow |M_n^{\mathrm{an}}|^{\mathrm{Berk}}$ is a topological quotient map by \cite[Chapter 3, Coro.~1.7(3)]{Maculan}. Since $\operatorname{rad}_Q$ is continuous, the quotient property implies that $\operatorname{rad}_M$ is continuous.
\end{proof} 

\begin{thm}\label{minip}
Suppose that we are in the setting of \Cref{AOSY}. If, moreover, $P$ is quasi-compact, then the minimum of $\mathrm{rad}_{(\mathcal{E},\nabla)}$ exists and is attained at a classical point of $P$. 
\end{thm}
\begin{proof}
By continuity, the image of $|P|$ under $\mathrm{rad}_{(\mathcal{E},\nabla)}$ is compact, so the minimum exists. We need to prove that it attains its minimum at a classical point. We need the following lemma. 
\begin{lem}\label{clpoint} Let $B$ be a strict $K$-affinoid space, and let $\mathcal{F}$ be a vector bundle with a $B$-relative connection on $B\times_{\Spa(K)} \mathbf{A}^1_K[0,1[$. Fix $0<\rho<1$. For every rank $1$ point $x_0\in |B|^{\mathrm{Berk}}$, there exists a classical point $x_1$ of $B$ such that
$$ \mathrm{IR}(\mathcal{F}_{x_1},\rho) \leq \mathrm{IR}(\mathcal{F}_{x_0},\rho), $$
where $\mathrm{IR}(\mathcal{F}_{x},\rho)$ is the intrinsic generic radius of convergence of the connection $\mathcal{F}_{x}$ at $\rho$ as defined in \cite[1.1.2]{Kedlaya2}. 
\end{lem}
\begin{proof}[Proof of the Lemma] 
If $\mathrm{IR}(\mathcal{F}_{x_0},\rho)=1$, then any classical point suffices. Otherwise, we can find $0<\varepsilon<-\log \mathrm{IR}(\mathcal{F}_{x_0},\rho)$. By \cite[2.1.4]{Kedlaya2}\footnote{The definition of strongly subharmonic functions in \cite[2.1.1]{Kedlaya2} should be corrected by the following one: locally on $|X|^{\mathrm{Berk}}$ (in the Berkovich topology) and $I$, they are of the form $$
\max_{\nu=1,\ldots,m} \left\{ c_\nu+a_\nu\log \lVert t_\nu\rVert_{x,\rho} \right\},
$$
where $c_\nu\in\mathbb R,$ $a_\nu\in\mathbb Q_{>0}$, and $t_\nu\in\mathcal{O}(X\times_K \mathbf{A}^1_K[I])$. The logarithmic form is just conventional, but it is important to allow $a_\nu$ in the formula and use the Berkovich topology instead of the adic space topology.} for this constant $\varepsilon$, the function $(x, r)\mapsto -\log \mathrm{IR}(\mathcal{F}_{x}, r)$ is strongly subharmonic near $(x_0, \rho)$ in the sense of \cite[2.1.1]{Kedlaya2}. Hence, after shrinking $B$,  it suffices to assume that there are finitely many functions $t_\nu$ over $B\times \mathbf{A}_K^1[a,b]$ for some $a,b\in \sqrt{|K^\times|}$ such that $0< a<\rho<b<1$, $c_\nu \in \mathbb{R}$ and positive rational numbers $a_\nu> 0$ such that 
$$ -\log \mathrm{IR}(\mathcal{F}_{x}, r)=\max_{\nu}\{c_\nu+ a_\nu \log\lVert t_\nu\rVert_{x, r}\}, $$
for all $r\in [a,b]$ and $x\in B$. Here $\lVert \cdot\rVert_{x, r}$ denotes the $r$-Gauss point in $\mathbf{A}_{\cH(x)}^1[a,b]$. Suppose that $\nu_0$ is an index achieving the above maximum at $(x_0, \rho)$: $$c_{\nu_0}+a_{\nu_0}\log \lVert t_{\nu_0}\rVert_{x_0, \rho} = \max_{\nu}\{c_\nu+ a_\nu \log \lVert t_\nu\rVert_{x_0, \rho}\}=-\log \mathrm{IR}(\mathcal{F}_{x_0}, \rho).$$
By definition of the $\rho$-Gauss norm, there are an index $j_0\in\mathbb{Z}$ and an element $g_{j_0}\in \mathcal{O}({B})$ such that 
$$\lVert t_{\nu_0}\rVert_{x_0, \rho}=|g_{j_0}(x_0)|\rho^{j_0}. $$
By \cite[Theorem 15, p.38]{Bosch}, we know that there is a classical point $x_1$ of $B$ such that 
$$|g_{j_0}(x_1)|\geq |g_{j_0}(x_0)|.$$
It is then clear that this $x_1$ fulfils the desired inequality. 
\end{proof}

Now we come back to the proof of the theorem. We first reduce our consideration to a connection on the open unit disk. 

Let $\mathfrak V\subseteq \mathfrak{X}-\mathfrak{D}$ be an open affine formal subscheme that admits an \'etale coordinate system $u_1,\ldots,u_d$. For a rank-one point $z\in P$, we claim that the Shilov boundary of $\mathfrak V_{\cH(z)}=\mathfrak{V}_{K}\times \Spa(\cH(z))$ is a singleton. In fact, let $\cH$ be the completion of an algebraic closure of $\cH(z)$. Then $\mathfrak V\times \Spf(\cH^\circ)$ is a formal model of $\mathfrak V_{\cH}$ whose special fiber identifies with $\mathfrak V_{\widetilde{K}}\times_{{\widetilde{K}}}\widetilde{\mathcal H}$ where $\widetilde{\mathcal H}$ is the residual field of the integer ring $\mathfrak{o}_{\cH}$. Since $\mathfrak V_{\widetilde{K}}$ is geometrically integral, $\mathfrak V_{\widetilde{K}}\times_{{\widetilde{K}}}\widetilde{\mathcal H}$ is reduced and irreducible. By reducedness, $\mathfrak V\times \Spf(\cH^\circ)$ is already the canonical model of $\mathfrak V_{\cH}$ (cf. \cite[Proposition 3.13]{BPR}) and the Shilov boundary is a singleton by irreducibility of the special fiber. Since extension of scalars induces a surjection on Berkovich spectra, the image of this point attains the supremum of every function on $\mathfrak V_{\cH(z)}$. We denote the unique Shilov boundary point of $\mathfrak V_{\cH(z)}$ by $\xi_z$. 

We put
$$ r_i(z) := \omega\lim_{s\to\infty} \bigl\lVert \delta_{i,z}^{\,s}\bigr\rVert _{\mathcal{E}_{\xi_z}, \mathrm{op}}^{-1/s}, $$
where $\delta_i=\nabla_{\partial_{u_i}}$. By \Cref{separating}, we have 
\begin{equation}\label{mini}\operatorname{rad}_{(\mathcal{E},\nabla)}(z)=\min_{1\leq i\leq d}r_i(z). \end{equation}

Using formal \'etaleness, for each $i=1, \ldots, d$, we have a unique morphism 
$$ \mathfrak{V} \times \Spf(\mathfrak{o}_K[\![t]\!])\rightarrow \mathfrak{V}
$$
covering the morphism 
\begin{align*}\mathfrak{A}^d\times \Spf(\mathfrak{o}_K[\![t]\!])&\longrightarrow \mathfrak{A}^d, \\
(u_1,\ldots,u_d,t) &\longmapsto (u_1,\ldots,u_i+t,\ldots,u_d)
\end{align*}
and restricting to the identity at $t=0$, where $\mathfrak{A}^d$ is the formal completion of $\mathbb{A}^d_{\mathfrak{o}_K}$ and $\mathfrak{o}_K[\![t]\!]$ is equipped with the $(\varpi, t)$-adic topology. Taking the Raynaud generic fiber, we obtain the translation morphism: 
$$ \tilde{\tau}_i: \mathfrak{V}_\eta \times \mathbf{A}_K^{1}[0,1[\longrightarrow \mathfrak{V}_\eta. 
$$
 Put $B=\mathfrak{V}_\eta\times P$, and denote $\tau_{i}:=\tilde{\tau}_i\times \id_P$. For $0<\rho<1$, let $\eta_{z,\rho}$ be the $\rho$-Gauss point of $\mathbf{A}_{\cH(\xi_z)}^1[0,1[\cong \Spa(\cH(\xi_z))\times \mathbf{A}_K^1[0,1[$, and then by our construction, $\tau_i$ induces an isometric embedding of fields 
 $$\cH(\xi_z)\longrightarrow \cH(\eta_{z,\rho}) \cong \widehat{\cH(\xi_z)(t)}^{|\cdot|_{\rho}}, $$
and the derivation $\partial_t$ on $\cH(\eta_{z,\rho})$ restricts to $\partial/\partial u_i$ on $\cH(\xi_z)$. The corresponding covariant derivative on $\cE_{\xi_z}$ is $\delta_{i,z}$.
 
 Let $\mathcal{F}_{i}=\tau_{i}^*\mathcal{E}$. Equip $\mathcal{F}_{i}$ with the $B$-connection $\nabla_{i}$ obtained by composing the pulled-back $P$-connection $\nabla$ with the map
$$ \Omega^1_{B \times \mathbf{A}_K^{1}[0,1[ /P} \longrightarrow \Omega^1_{B \times \mathbf{A}_K^{1}[0,1[/B} = \mathcal{O}_{B \times \mathbf{A}_K^{1}[0,1[}\,\mathrm \rmd t. $$
By our construction $\tau_{i}^*(\mathrm du_j)$ maps to $0$ for $j\neq i$, and to $\mathrm d t$ for $j=i$. Thus, $\nabla_i$ is indeed $\mathcal{O}_{B}$-linear. Therefore, by \cite[Corollary 6.2.7]{Kedlaya} and the fact that $|\partial_t|_{\mathrm{sp}, \cH(\eta_{z,\rho})}=\omega/\rho$, we have
\begin{equation}\label{IR}
\mathrm{IR}(\mathcal{F}_{i,\xi_{z}},\rho) = \min\left\{1, \frac{ r_i(z)}{\rho}\right\}. 
\end{equation}

Now come back to the assertion of the theorem. It is harmless to assume that $P$ is affinoid. If $\operatorname{rad}_{(\cE,\nabla)}$ is constantly $1$, then any classical point suffices. Otherwise, the minimum is achieved at a rank $1$ point $z_0\in |P|^{\mathrm{Berk}}$ and by some index $i_0$:
$$r_{i_0}(z_0)=\min_{z\in |P|}\operatorname{rad}_{(\cE,\nabla)}(z).$$ 
Moreover, we can fix a constant $\rho$ satisfying $r_{i_0}(z_0)<\rho<1$. By \eqref{mini} and \eqref{IR}, we deduce that 
$$\operatorname{rad}_{(\cE,\nabla)}(z_0) = \rho \mathrm{IR}(\mathcal{F}_{i_0,\xi_{z_0}},\rho) .  $$
Applying \Cref{clpoint} to $\mathcal{F}_{i_0}$ and the point $\xi_{z_0}$, we obtain a classical point $x_1$ of $B$ such that $\mathrm{IR}(\mathcal{F}_{i_0, x_1},\rho)$ is smaller than or equal to $\mathrm{IR}(\mathcal{F}_{i_0,\xi_{z_0}},\rho)$. Let $z_1\in P$ be the projection of $x_1$. It is also a classical point. By \cite[Proposition 3.5]{GR25}, a strongly subharmonic function is a classically psh function in their definition, and such functions attain their maximum on the Shilov boundary for every affinoid space. Therefore, we have (also claimed in \cite[2.1.6]{Kedlaya2}): 
$$\mathrm{IR}(\mathcal{F}_{i_0,\xi_{z_1}},\rho)\leq  \mathrm{IR}(\mathcal{F}_{i_0, x_1},\rho) \leq \mathrm{IR}(\mathcal{F}_{i_0,\xi_{z_0}},\rho). $$
By \eqref{mini} and \eqref{IR} again, this shows that $\mathrm{rad}_{(\cE,\nabla)}$ achieves its minimum at the classical point $z_1$. 
\end{proof}
We have the following corollary. 
\begin{cor}\label{minim}
Let $V$ be a quasi-compact adic subspace of $\mathfrak{M}_{n,K}$. Then $\operatorname{rad}_M|_{V}$ attains a minimum at a classical point of $V$. 
\end{cor}
\begin{proof}
Let $\widehat{\psi}_K: \mathfrak{Q}_{n,K}\rightarrow \mathfrak{M}_{n,K}$ be the map on the Raynaud generic fibers induced by $\psi$. For quasi-compact $V$, $\widehat{\psi}_K^{-1}(V)$ is quasi-compact. Applying \Cref{minip} to the universal framed family on $Q_{n}^{\mathrm{an}}$, we see that $\operatorname{rad}_Q|_{\widehat{\psi}_K^{-1}(V)}$ achieves its minimum at a classical point of $\widehat{\psi}_K^{-1}(V)$ of $Q^{\mathrm{an}}_{n}$. This implies the desired assertion about $\operatorname{rad}_M$.  
\end{proof}


\subsection{Tubular neighborhood of the de Rham nilpotent cone}
For an interval $I\subseteq ]0,1]$, set $|M_{n, I}^{\mathrm{an}}|:=\operatorname{rad}^{-1}(I)\subseteq |M_{n}^{\mathrm{an}}|.$ If $I$ is open in $]0,1]$, then $|M_{n, I}^{\mathrm{an}}|$ is an open subset of $|M_{n}^{\mathrm{an}}|$. In this case we endow it with the induced open adic subspace structure, and denote the resulting adic space by $M_{n, I}^{\mathrm{an}}$. 

Let $C$ be a closed subset of $M_{n, \widetilde{K}}$, and denote by $]C[$ the tubular neighborhood of $C$ in $M_{n}^{\mathrm{an}}$. It is the adification of the tubular neighborhood in Tate's rigid geometry used by Berthelot, which is also the topological interior of $\mathrm{sp}_{\mathfrak{M}_{n}}^{-1}(C)$, where 
$$\mathrm{sp}_{\mathfrak{M}_{n}}: \mathfrak{M}_{n, K}\rightarrow M_{n, \widetilde{K}}$$
is the specialization map with respect to the formal model $\mathfrak{M}_{n}$. 

Denote by $N_{n,\widetilde{K}}$ the reduced locus of classes with nilpotent $p$-curvature in $M_{n,\widetilde{K}}$.


The aim of this subsection is to prove the following theorem \ref{largeradius}. 
\begin{thm}
\label{largeradius}
We have
$$ M^{\mathrm{an}}_{n, ]\omega,1]} = ]N_{n, {\widetilde{K}}}[, $$
under the natural inclusion of $\mathfrak{M}_{n,K}$ into $M^{\mathrm{an}}_n$. 
\end{thm} 
The proof is given in \ref{ProofCom} after we make some preparations. We have the following important corollary. 

\begin{cor}\label{quasico}
 For a closed interval $I\subseteq ]\omega,1]$, the subset $\operatorname{rad}_M^{-1}(I)$ of $M_n^{\mathrm{an}}$ is quasi-compact.
\end{cor}
\begin{proof}
By \Cref{largeradius}, $\operatorname{rad}_M^{-1}(I)\subseteq ]N_{n,\widetilde K}[\subseteq\mathfrak M_{n,K}$. By continuity of $\operatorname{rad}_M$, this subset is closed in the quasi-compact space $\mathfrak M_{n,K}$, hence is quasi-compact.
\end{proof}

\subsubsection{}
We first start with the existence of a formal lattice of a log-connection on the Raynaud generic fiber of $(\fX,\fD)$ and under finite base extensions. 

\begin{prop}\label{largerad}
Let $L/K$ be a complete discretely valued extension. Let $ (\mathcal{E}_\bullet,\nabla_\bullet)$ $=\bigl\{(\mathcal{E}_{ \alpha}, \nabla_{ \alpha}) \bigr\}_{ \alpha\in\frac1r\mathbb{Z}^m}$ be an integrable logarithmic parabolic connection on $(\mathfrak{X}_L,\mathfrak{D}_L)$, with locally free terms. Assume that
$$ \operatorname{rad} (\mathcal{E}_{ 0},\nabla_{ 0}) > \omega=p^{-1/(p-1)}. $$
Then there exists a torsion free parabolic connection $(\mathcal{E}^\circ_\bullet,\nabla^\circ_\bullet)$ on $(\mathfrak{X}_{L^\circ},\mathfrak{D}_{L^\circ})/L^\circ$ whose Raynaud generic  fiber is identified with $(\mathcal{E}_\bullet,\nabla_\bullet)$, such that every $\mathcal{E}^\circ_{ \alpha}$ is reflexive and $L^\circ$-flat.
\end{prop}
\begin{remark}
In \cite{AOSY}, we have established a stronger result for connections without logarithmic structure where $L$ need not be discretely valued and we can assume only $\operatorname{rad}(\mathcal{E}_{0},\nabla_{0})\geq \omega=p^{-1/(p-1)}$. The main point here is to allow parabolic structure. 
\end{remark}

\begin{proof}
We first construct a coherent formal model for $(\cE_0, \nabla_0)$, then extend it to every $(\cE_\alpha, \nabla_\alpha)$. 

Let $\varpi_L$ be a uniformizer of $L^\circ$. Without the connection part, every coherent sheaf on $\fX_L$ admits a formal model on $\fX_{L^\circ}$ (see \cite[II, Proposition~5.2.2]{FK}), so there exists a coherent $L^\circ$-flat formal lattice $\mathfrak{M}_0\subseteq\mathcal{E}_{ 0}.$ Recall that we have introduced  the sheaf of crystalline logarithmic differential operators $\cD_{X}^{\log}$ in \ref{LambdaM}. Let 
$$\widehat{\cD}_{\mathfrak{X}}^{\log}:=\varprojlim_l\cD_{X^{(l)}}^{\log}$$ be the formal completion of $\cD_{X}^{\log}$. It coincides with Berthelot's definition of the sheaf of differential operators of level $0$ in the logarithmic case and there is a natural equivalence of the category of coherent integrable log-connections on $(\mathfrak{X}, \mathfrak{D})$ with the category of $\widehat{\cD}_{\mathfrak{X}}^{\log}$-modules with coherent underlying $\cO_{\fX}$-modules. Define $$ \mathfrak{M}_1 = \widehat{\cD}_{\mathfrak{X}}^{\log}\cdot\mathfrak{M}_0. $$ 
By construction, $\mathfrak{M}_1$ is a $\widehat{\cD}_{\mathfrak{X}}^{\log}$-module, is $\varpi_L$-torsion-free, and satisfies $$ \mathfrak{M}_1[1/\varpi_L] = \mathcal{E}_{ 0}.$$

We first prove that $\mathfrak{M}_1$ is coherent. This is local on $\mathfrak{X}_{L^\circ}$. Let $\mathfrak U$ be an affine formal open of $\mathfrak{X}_{L^\circ}$ admitting an \'etale coordinate system $x_1,\ldots,x_d$ such that
$$ \mathfrak{D}_{L^\circ}\cap\mathfrak U = V(x_1\cdots x_l). $$
We denote $M_0=\Gamma(\mathfrak U,\mathfrak{M}_0),$ and $E_0=M_0[1/\varpi_L]$. We endow $E_0$ with the lattice norm defined by $M_0$. With this norm, for all $a\in \Gamma(\fU, \cO_\mathfrak{U})$, we have \begin{equation}\label{<=1}\lVert a\rVert_{E_0,\mathrm{op}}\leq 1. \end{equation}

Let $\xi$ be the unique Shilov boundary point of $\mathfrak{U}_{L}$. Equip $E_{0,\xi}$ with any $\cH(\xi)$-vector space norm. By \Cref{separating} and \Cref{radge}, our assumption $\operatorname{rad}(\mathcal{E}_{ 0},\nabla_{ 0})>\omega$ is equivalent to the condition that for each $1\leq i\leq d$, we have
$$\rho_{E_{0, \xi}}(\nabla_{\partial_i})<1. $$
This implies that the sequence $\left(\lVert  \nabla_{\partial_i}^{s} \rVert _{E_{0,\xi}, \mathrm{op}}\right)_{s\geq 1}$ is bounded. Note that we have $$
 {x_i\partial_{i}}\cdots ({x_i\partial_{i}}-s+1)=x_i^s {\partial_i^s}. 
$$
By induction, this implies that the sequence $\left(\lVert \nabla_{x_i \partial_i}^s \rVert _{E_{0,\xi}, \mathrm{op}}\right)_{s\geq 1}$ is bounded. Note that $x_i\partial_i$ acts on $E_0$ via the log-connection, and by \Cref{radge}, $\left(\lVert \nabla_{x_i \partial_i}^s \rVert _{E_{0}, \mathrm{op}}\right)_{s\geq 1}$ is also bounded. Since $\widehat{\cD}^{\log}_{\mathfrak{X}}(\fU)$ is generated as a left $\Gamma(\fU, \cO_\mathfrak{U})$-module by monomials in $x_1\partial_1, \ldots, x_l\partial_l,$ and $\partial_{l+1}, \cdots, \partial _d$, there exists an integer $N\geq0$, such that for $Q$ in $\widehat{\cD}^{\log}_{\mathfrak{X}}(\fU)$, its action on $E_0$ satisfies
$$\lVert Q\rVert_{E_0,\mathrm{op}}\leq |\varpi_L|^{-N}.
$$ Therefore $$ \widehat{\cD}^{\log}_{\mathfrak{X}}(\fU) \cdot M_0\subseteq\varpi_L^{-N}M_0. $$
This implies that $\mathfrak{M}_1$ is coherent as $\Gamma(\fU, \cO_\mathfrak{U})$ is Noetherian.

Let $\mathfrak{M}:=\mathfrak{M}_1^{\vee\vee}$ be the reflexivization of $\mathfrak{M}_1$. We know that over a normal scheme, the reflexive hull of a coherent sheaf is coherent and reflexive. Therefore $\mathfrak{M}$ is coherent and reflexive. Clearly,
$$ \mathfrak{M}[1/\varpi_L] = \mathcal{E}_{ 0}, $$
and the special fiber of $\mathfrak{M}$ is torsion free. 

Let $\mathcal{E}_{ 0}(*\mathfrak{D}_L)$ be the localization of $\cE_0$ along $\mathfrak{D}_L$, i.e. 
$$ \mathcal{E}_0(*\mathfrak{D}_{L}):=\varinjlim_{n\geq0}\mathcal{E}_0(n\mathfrak{D}_{L}). $$
Then $\mathcal{E}_0(*\mathfrak{D}_{L})$ is torsion free and every $\cE_{\alpha}$ can be viewed as a subsheaf of $\mathcal{E}_{ 0}(*\mathfrak{D}_L)$. Similarly $\mathfrak{M}(*\mathfrak{D}_{L^\circ})$ is defined.  We put 
$$ \mathcal{E}^\circ_{ \alpha}:=\mathfrak{M}(*\mathfrak{D}_{L^\circ})\cap\mathcal{E}_{ \alpha}, $$
where the intersection is taken inside $\mathcal{E}_0(*\mathfrak D_L)$. Work locally and let $f$ be an equation of $\mathfrak D_{L^\circ}$. By periodicity and monotonicity there is an integer $N\geq 0$ such that $f^N\cE_0\subseteq\cE_\alpha\subseteq f^{-N}\cE_0$. Since $\mathfrak M$ is reflexive and $V(f,\varpi_L)$ has codimension at least two, we have
$$f^N\cE_\alpha^\circ\subseteq \mathfrak M[1/f]\cap\mathfrak M[1/\varpi_L]=\mathfrak M.$$
Thus $\cE_\alpha^\circ$ is coherent. Its localizations at $f$ and $\varpi_L$ are respectively $\mathfrak M[1/f]$ and $\cE_\alpha$, both reflexive. Hence $(\cE_\alpha^\circ)^{\vee\vee}\subseteq\mathfrak M[1/f]\cap\cE_\alpha=\cE_\alpha^\circ$. This proves that $\cE_\alpha^\circ$ is a coherent reflexive lattice of $\cE_\alpha$.

For every $ \alpha\leq \beta$, the construction gives an injection $$\mathcal{E}^\circ_{ \beta}/\mathcal{E}^\circ_{ \alpha}\hookrightarrow\mathcal{E}_{ \beta}/\mathcal{E}_{ \alpha}.
$$
Since $\varpi_L$ is invertible on the right-hand side, the left-hand side is $\varpi_L$-torsion-free and therefore $L^\circ$-flat. Consequently, the map $\cE_\alpha^\circ\hookrightarrow\cE_\beta^\circ$ remains injective after reduction modulo $\varpi_L$. Moreover, 
$$
\begin{aligned}
\mathcal{E}^\circ_{ \alpha+  e_i} &= \mathfrak{M}(*\mathfrak{D}_{L^\circ}) \cap \mathcal{E}_{ \alpha}(\mathfrak{D}_{i,L})\\
&= \bigl( \mathfrak{M}(*\mathfrak{D}_{L^\circ}) \cap\mathcal{E}_{ \alpha} \bigr)(\mathfrak{D}_{i,L^\circ})\\
&= \mathcal{E}^\circ_{ \alpha} (\mathfrak{D}_{i,L^\circ}).
\end{aligned}
$$
This shows that $(\mathcal{E}^\circ_{ \bullet})$ is an $L^\circ$-flat parabolic coherent sheaf on $\mathfrak{X}_{L^\circ}$. 

Finally, by the construction, each $\mathcal{E}^\circ_\alpha$ is $\cD_{X/\mathfrak{o}_K}^{\log}$-stable. On each graded quotient a power of $\overline{\res}_{i,\alpha}+\alpha_i\id$ vanishes on the generic fiber, hence on the quotient itself by $L^\circ$-flatness. Thus $(\cE^\circ_\bullet,\nabla^\circ_\bullet)$ is a parabolic connection. 
\end{proof}

\begin{remark} \label{formalGAGA}
Note that by the formal GAGA theorem, any coherent $L^\circ$-flat $\mathcal{O}_{\mathfrak{X}_{L^\circ}}$-module with integrable log-connection along $\mathfrak{D}_{L^\circ}$ is the formal completion of a coherent $L^\circ$-flat $\mathcal{O}_{X_{L^\circ}}$-module with integrable log-connection along $D_{L^\circ}$. Therefore, the coherent lattice $(\cE^\circ_\bullet,\nabla^\circ_\bullet)$ in the above theorem comes from an algebraic one on $(X_{L^\circ},D_{L^\circ})$. 
\end{remark}

\begin{prop}\label{pcurvature}
Let $L/K$ be a complete discretely valued extension, with residue field $\widetilde L$. Let $(\mathcal{E},\nabla)$ be an integrable logarithmic connection on $(\mathfrak{X}_L,\mathfrak{D}_L)$, with $\mathcal{E}$ locally free. Let $(\mathcal{E}^\circ,\nabla|_{\mathcal{E}^\circ})$ be a coherent $L^\circ$-flat formal lattice of $(\mathcal{E},\nabla)$, and denote its special fiber by $(\mathcal{E}_{\widetilde L},\nabla_{\widetilde L})$. Then the following conditions are equivalent:
\begin{enumerate}
\item[$\mathrm{(i)}$] The radius of convergence satisfies
$$ \operatorname{rad}(\mathcal{E},\nabla) > \omega=p^{-1/(p-1)}. $$

\item[$\mathrm{(ii)}$] The logarithmic $p$-curvature of $(\mathcal{E}_{\widetilde L},\nabla_{\widetilde L})$ is nilpotent.
\end{enumerate}
\end{prop}

\begin{proof}
It suffices to work on a finite affine formal covering of $\mathfrak{X}_{L^\circ}$ in which we may assume that each affine formal open admits a coordinate system adapted to $\mathfrak{D}_{L^\circ}$.

As in the proof of \Cref{largerad}, let $\varpi_L$ be a uniformizer of $L^\circ$, and let $\mathfrak U$ be one of these opens, with an \'etale coordinate system $x_1,\ldots,x_d$ such that
$$ \mathfrak{D}_{L^\circ}\cap\mathfrak U = V(x_1\cdots x_l). $$
Put $M=\Gamma(\mathfrak U,\mathcal{E}^\circ)$ and $E=M[1/\varpi_L].$ We endow $E$ with the lattice norm defined by $M$. Let
$$
\theta_i=
\begin{cases}
x_i\partial_i,&1\leq i\leq l,\\
\partial_i,&l+1\leq i\leq d
\end{cases}.
$$
As $\mathcal{E}^\circ$ is stable under $\nabla$, for $i=1, \ldots, d$ and for all $j\in \mathbb{Z}$, the operators $\nabla_{\theta_i}-j$  preserve $M$. In particular, $$\lVert \nabla_{\theta_i}-j\rVert_{E,\mathrm{op}}\leq1.$$
For $s\geq1$, define
$$
Q_{i, s}=
\begin{cases}
\displaystyle\prod_{j=0}^{s-1}(\theta_i-j)=x_i^{s}\partial_i^s, &1\leq i\leq l, \\ 
\theta_i^s,&l+1\leq i\leq d
\end{cases}.
$$

We use bars to denote reduction modulo $\varpi_L$. The restricted $p$-powers of the coordinate derivations satisfy
$$
\bar\theta_i^{[p]}=
\begin{cases}
\bar\theta_i,&1\leq i\leq l,\\
0,&l+1\leq i\leq d.
\end{cases}
$$
By definition (\Cref{p-curvature}), the corresponding values of the $p$-curvature map of $\nabla_{\widetilde{L}}$ are
$$
\psi_{\nabla_{\widetilde L}}(\bar\theta_i) =
\begin{cases}
 \nabla_{\widetilde{L}, \bar{\theta}_i}^{p}-  \nabla_{\widetilde{L}, \bar{\theta}_i},&1\leq i\leq l,\\
 \nabla_{\widetilde{L}, \bar{\theta}_i}^{p},&l+1\leq i\leq d.
\end{cases}
$$
Integrability implies that the $\nabla_{\widetilde{L}, \bar{\theta}_i}$, and therefore the $\psi_{\nabla_{\widetilde L}}(\bar\theta_i)$, commute. Since the $\bar\theta_i$ form a local basis of the logarithmic tangent sheaf, the $p$-curvature is nilpotent if and only if each $\psi_{\nabla_{\widetilde L}}(\bar\theta_i) $ is nilpotent.

Note that for  every $N\geq1$, we have the polynomial identity in $\widetilde L[T]$
$$ \prod_{j=0}^{pN-1}(T-j)=(T^p-T)^N. $$
It gives,  for every $N$ and $i$,
$$ \overline{Q_{i,pN}}=\psi_{\nabla_{\widetilde L}}(\bar\theta_i) ^N. $$ 

By \Cref{radge}, the condition (i) implies
$$ \limsup_{s\to\infty}\lVert Q_{i,s}\rVert_{E,\mathrm{op}}^{1/s}=\limsup_{s\to\infty}\lVert x_i^s\partial_{i}^{s}\rVert_{E_{\xi},\mathrm{op}}^{1/s}<1. $$
Therefore, when $N$ is sufficiently large, we have
$$ \lVert Q_{i,pN}\rVert_{E,\mathrm{op}}\leq|\varpi_L|. $$
Then $Q_{i,pN}(M)\subseteq\varpi_LM$ and $\overline{Q_{i,pN}}=0$. Therefore $\psi_{\nabla_{\widetilde L}}(\bar\theta_i)^N=0$ for every $i$ and $N$ large. This implies the assertion (ii).

Conversely, suppose that the $p$-curvature is nilpotent. Choose $N\geq1$ such that $\psi_{\nabla_{\widetilde L}}(\bar\theta_i)^N=0$ for every $i$. Therefore, for $a\geq 1$, we have $$Q_{i, apN}(M)\subseteq \varpi_L^a M.$$
Therefore, for any $h\geq 0$, we have $$Q_{i, apN+h}(M)\subseteq \varpi_L^a M.$$
It follows that
$$ \lVert Q_{i, s}\rVert_{E,\mathrm{op}} \leq|\varpi_L|^{\lfloor s/{pN}\rfloor}. $$ This implies that $$ \limsup_{s\to\infty}\lVert Q_{i,s}\rVert_{E,\mathrm{op}}^{1/s}\leq|\varpi_L|^{1/(pN)}<1 \qquad\text{for every }i. $$
Again by \Cref{radge}, we conclude that $\operatorname{rad}(\mathcal{E},\nabla)>\omega$.
\end{proof}

\subsubsection{}
With all the preparations we have, we now show the proof of \Cref{largeradius}.
\begin{proof}[Proof of \Cref{largeradius}]\label{ProofCom} 
Now we prove the equality
\begin{equation}\label{MNM}
        M^{\mathrm{an}}_{n, ]\omega,1]} = ]N_{n, {\widetilde{K}}}[, 
\end{equation}
as open analytic subspaces of $M^{\mathrm{an}}_{n}$. 

We first verify that the classical rigid points on the two sides coincide.

Let $L/K$ be a finite extension of complete discretely valued fields, and let
$$ x\in M^{\mathrm{an}}_{n, ]\omega,1]}(L). $$
After replacing $L$ by a finite extension we may assume that $x$ corresponds to an $S$-equivalence class of $p_\Xi$-semistable parabolic connections $(\cE_{\bullet},\nabla_{\bullet})$ on $(X_L^{\mathrm{an}},D_L^{\mathrm{an}})$ such that $\mathrm{rad}(\cE_0,\nabla_0)>\omega.$ By \Cref{largerad}, the parabolic connection $(\cE_\bullet,\nabla_\bullet)$ admits an $L^{\circ}$-formal lattice. Then by \Cref{formalGAGA}, the formal lattice indeed comes from a parabolic connection $(E_{\bullet},\nabla_{\bullet}^E)$ on $(X_{L^{\circ}},D_{L^{\circ}})$. Now Langer's semistable modification theorem \Cref{smimod} says we may require the parabolic connection $(E_{\bullet},\nabla^E_{\bullet})$ to be semistable without changing the generic fiber. Finally, \Cref{pcurvature} implies that the special fiber of $(E_{\bullet},\nabla^E_{\bullet})$ has nilpotent $p$-curvature. This implies that $x\in   ]N_{n, {\widetilde{K}}}[(L)$. 

Conversely, let $$x\in ]N_{n, {\widetilde{K}}}[(L)$$ be a classical rigid point. Again we can replace $L$ by a finite extension so that $x$ is represented by an $L^\circ$-family of torsion free semistable parabolic connections $(\cE_{\bullet},\nabla_{\bullet})$ on $(X_{L^\circ},D_{L^\circ})$ whose special fiber has nilpotent $p$-curvature (\Cref{semired}). Then \Cref{pcurvature} implies that the radius of convergence of the generic fiber of $(\cE_{\bullet},\nabla_{\bullet})$ is $>\omega$. This implies that $x\in   M^{\mathrm{an}}_{n, ]\omega,1]}(L)$. 

Let $V$ be a quasi-compact open subset of $M^{\mathrm{an}}_{n,]\omega,1]}$. Since $M_n^{\mathrm{an}}$ is separated, $V\cap\mathfrak M_{n,K}$ is a quasi-compact open subset of $V$. It contains every classical point of $V$ by the preceding argument. A finite affinoid covering of $V\cap\mathfrak M_{n,K}$ therefore covers $V$ by the admissible covering criterion, applied on each member of an affinoid covering of $V$. We may refine this finite covering so that each member lies in the generic fiber of an affine formal chart. On each member, lifts of a finite set of generators of the ideal of $N_{n,\widetilde K}$ have absolute value $<1$ at every classical point. By the maximum modulus principle their supremum norms are $<1$. Hence $V\subseteq ]N_{n,\widetilde K}[$.

Conversely, let $x$ be a point of $]N_{n, {\widetilde{K}}}[$. For any quasi-compact open neighborhood $U$ of $x$ in $]N_{n, {\widetilde{K}}}[$, by \Cref{minim} there is a classical point $y$ of $U$ such that $\operatorname{rad}_M|_{U}$ attains its minimum at $y$. Since $y$ is classical, it belongs to $M^{\mathrm{an}}_{n,]\omega,1]}$. Therefore $$\operatorname{rad}_M(x)\geq \operatorname{rad}_M(y)>\omega,$$
and $x$ belongs to $M^{\mathrm{an}}_{n, ]\omega,1]}$ as well. 
\end{proof}

\subsection{Frobenius pullback}

Now we assume that ${\widetilde{K}}$ is a finite field of cardinality $q$. Let $F$ denote the $q$-Frobenius. 

Let $K'$ be a finite field extension of $K$ with residual field $\widetilde{K}'$.  Berthelot defines a Frobenius pullback functor: $$F^\ast: \mathrm{Isoc}^{\dagger}(U_{\widetilde{K}}/K)\otimes_K K'\longrightarrow  \mathrm{Isoc}^{\dagger}(U_{\widetilde{K}}/K)\otimes_K K', $$ which is $K$-linear. The Verschiebung morphism we are going to construct gives a moduli space interpretation of this functor. 

\subsubsection{Frobenius pullback} We will construct the family version of Frobenius pullback. 
Our construction is based on gluing local liftings of Frobenius. Because of the presence of logarithmic structure, we need to require that the local Frobenius liftings be compatible with the logarithmic structure. 

\begin{definition}\label{logcom}
Let $\mathfrak U=\Spf(A)$ be a formal affine open subset of $\mathfrak{X}$ admitting étale coordinates $x_1,\ldots,x_l, x_{l+1},\ldots, x_d$ such that
$$ \mathfrak{D}\cap\mathfrak U=V(x_1\cdots x_l). $$
An endomorphism
$$F_{\mathfrak U}\colon
\mathfrak U\longrightarrow\mathfrak U
$$
is called a {log-compatible lifting of the $q$-power Frobenius} if the following conditions hold:
\begin{enumerate}
    \item Its reduction modulo $\varpi$ is the $q$-power Frobenius on the special fiber, i.e. for $1\leq j\leq d$, one has
\begin{equation}\label{DIV'} 
F_{\mathfrak U}^*x_j \equiv x_j^q\pmod{\varpi}.
\end{equation} 
    \item For every $1\leq i\leq l$, there exists $u_i\in A^\times$ with $u_i\equiv 1\pmod{\varpi}$ such that
    \begin{equation}\label{DIV}
    F_{\mathfrak U}^*x_i=x_i^q u_i.
    \end{equation}
\end{enumerate}
\end{definition}

\begin{remark}
Note that the pullback of a log-connection on $(\mathfrak{U}, \mathfrak{U}\cap \mathfrak{D})$ along a log-compatible Frobenius ensures that the poles of the resulting connection are logarithmic along $ \mathfrak{U}\cap \mathfrak{D}$. We know that log-compatible Frobenius liftings exist \'etale locally on $\mathfrak{X}$ by \cite[Prop~9.7 and Coro~9.10]{EV}. 
\end{remark}

The following Theorem-Definition is essentially a reformulation of the Frobenius pullback construction given in \cite{Berthelot96} (see \Cref{Berthelot}).  
\begin{thm-def}[Berthelot]\label{frobenius}
Let $T$ be a rigid analytic space over $K$, and let $(\mathcal E,\nabla)$ be a $T$-family of locally free integrable log-connections on $(X^{\mathrm{an}}_T,D^{\mathrm{an}}_T)$. Assume that the radius of convergence map
$$ \operatorname{rad}_{(\mathcal E,\nabla)}\colon T\longrightarrow ]0,1] $$
has image contained in $]|\varpi|,1]$.

Let $\mathfrak U\subseteq\mathfrak X$ be a formal affine open admitting an \'etale coordinate system, and let $F_{\mathfrak U}$ be a log-compatible lifting of the $q$-power Frobenius on the special fiber of $\mathfrak U$. Put
$$ \mathfrak U_T:=\mathfrak U_K\times T\subseteq X_T^{\mathrm{an}}, \text{ and } F_{\mathfrak U,T}:=F_{\mathfrak U,K}\times\mathrm{id}_T. $$
Take a covering of $\mathfrak X$ by such open formal subschemes $\mathfrak U$. The local Frobenius pullbacks $$ F_{\mathfrak U,T}^*\left((\mathcal E,\nabla)\bigr|_{\mathfrak U_T}\right) $$ can be glued together via logarithmic Taylor isomorphisms which gives a $T$-family of locally free integrable log-connections on $(X^{\mathrm{an}}_T,D^{\mathrm{an}}_T)$. Its isomorphism class depends only on $(\mathcal E,\nabla)$. We denote it by $\mathrm{Frob}^*(\mathcal E,\nabla)$ and call it the Frobenius pullback of $(\mathcal E,\nabla)$.

Moreover, $\mathrm{Frob}^*$ commutes with base change and for every $t\in T$, we have
$$ \operatorname{rad}\bigl(\mathrm{Frob}^*(\mathcal E_t,\nabla_t)\bigr)=\operatorname{rad}(\mathcal E_t,\nabla_t)^{1/q}. $$

\end{thm-def}

\begin{proof}
The assertion is local on $T$, so we may assume that $T=\Spa(B,B^\circ)$ is affinoid. We first compare the pullbacks associated with two local Frobenius liftings. Let $\mathfrak U=\Spf(A)$ be a formal affine open of $\mathfrak X$ admitting \'etale coordinates $x_1,\ldots,x_d$ such that $\mathfrak D\cap\mathfrak U=V(x_1\cdots x_l)$. Let $F,G\colon\mathfrak U\longrightarrow\mathfrak U$ be two log-compatible liftings of the $q$-power Frobenius as in \Cref{logcom}. For $1\leq i\leq l$, write
$$ F^*x_i=x_i^q u_{F,i}, \text{ and } G^*x_i=x_i^q u_{G,i}, $$
where $u_{F,i},u_{G,i}\in A^\times$ are units congruent to $1$ modulo $\varpi$. Put
$$
\epsilon_i(G,F):=
\begin{cases}
u_{G,i}/u_{F,i}-1, & 1\leq i\leq l,\\
G^*x_i-F^*x_i, & l<i\leq d.
\end{cases}
$$
Since $F$ and $G$ have the same reduction, $\epsilon_i(G,F)\in\varpi A$ for all $i$.

Let $A_K=A\otimes_{\mathfrak{o}_K} K$ and $C=A_K\widehat\otimes_K B$, so that $\mathfrak U_T=\Spa(C,C^\circ)$. Put $E=\Gamma(\mathfrak U_T,\mathcal E)$. For $\underline k=(k_1,\ldots,k_d)\in\mathbb N^d$, we define the differential operator
$$ Q_{\underline k} := \prod_{i=1}^l\prod_{h=0}^{k_i-1} \bigl(\nabla_{x_i\partial_i}-h\bigr) \cdot \prod_{i=l+1}^d\nabla_{\partial_i}^{k_i} $$
on $E$, where an empty product is the identity. To define a comparison map
$$ \Theta_{G,F}\colon G_T^*(\mathcal E|_{\mathfrak U_T}) \longrightarrow F_T^*(\mathcal E|_{\mathfrak U_T}), $$
it suffices to give a $C$-linear map
$$ E\widehat\otimes_{C,G_T^*}C \longrightarrow E\widehat\otimes_{C,F_T^*}C, $$
where $F_T^*$ and $G_T^*$ denote the induced maps on $C$. For $s\in E$ and $c\in C$, consider the series
\begin{equation}\label{Tsc}
\widetilde\Theta_{G,F}(s,c) = \sum_{\underline k\in\mathbb N^d} Q_{\underline k}(s)\otimes \frac{\epsilon_{\underline k}(G,F)}{\underline k!}\,c
\end{equation}
in $E\widehat\otimes_{C,F_T^*}C$, where $\epsilon_{\underline k}(G,F)=\prod_{i=1}^d\epsilon_i(G,F)^{k_i}$ and $\underline k!=\prod_{i=1}^d k_i!$. Once we know that the series is convergent, using the identity \begin{equation*} \frac{Q_{\underline k}(as)}{\underline k!} =\sum_{\underline j+\underline h=\underline k} \frac{Q_{\underline j}(a)}{\underline j!}\, \frac{Q_{\underline h}(s)}{\underline h!},
\end{equation*}
 we obtain
\[ \widetilde\Theta_{G,F}(as,c) =G_T^*(a)\,\widetilde\Theta_{G,F}(s,c) =\widetilde\Theta_{G,F}\bigl(s,G_T^*(a)c\bigr). \]
Thus \(\widetilde\Theta_{G,F}\) induces a \(C\)-linear map on \(E\otimes_{C,G_T^*}C\). 

To prove convergence, we use the following lemma. Recall that $A_K$ is integral and has a unique Shilov boundary point $\xi$, and that $E$ is a finite projective $C$-module.

\begin{lem}\label{lemrad}
Put
$$
C_\xi:=\mathcal H(\xi)\widehat\otimes_K B,$$
and $$
E|_{\xi\times B}:=E\otimes_C C_\xi.
$$
For each $\zeta\in\cM(B)$, put
$$ E|_{\xi\times\zeta}:=E\widehat\otimes_C \left(\mathcal H(\xi)\widehat\otimes_K\mathcal H(\zeta)\right). $$
Let $D$ be a bounded $B$-linear operator on $E|_{\xi\times B}$, and denote the induced operator on each $E|_{\xi\times\zeta}$ by the same letter. Then
$$ \rho_{E|_{\xi\times B}}(D) = \max_{\zeta\in\mathrm{Sh}(B)} \rho_{E|_{\xi\times\zeta}}(D). $$
\end{lem}

\begin{proof}
We first reduce to the case where $B$ is reduced. For this, recall that if
$$ 0\longrightarrow M' \longrightarrow M \longrightarrow M'' \longrightarrow0 $$
is an exact sequence of Banach spaces with continuous linear maps and $T$ is a bounded operator on $M$ preserving $M'$, then
\begin{equation}\label{quo}
\rho_M(T) = \max\bigl\{ \rho_{M'}(T'),\rho_{M''}(T'') \bigr\},
\end{equation}
where $T'$ and $T''$ denote the operators induced on $M'$ and $M''$, respectively.

Let $I$ be the nilradical of $B$, and put $B_0:=B/I$ and
$$ C_{\xi,0}:=C_\xi/IC_\xi \cong\mathcal H(\xi)\widehat\otimes_K B_0. $$
Since $B$ is Noetherian, $I^m=0$ for some $m>0$. By $B$-linearity, $D$ preserves the finite filtration
$$ E|_{\xi\times B} \supseteq IE|_{\xi\times B} \supseteq I^2E|_{\xi\times B} \supseteq\cdots \supseteq I^mE|_{\xi\times B}=0. $$
Each $I^jE|_{\xi\times B}$ is a finite $C_\xi$-submodule of $E|_{\xi\times B}$ and is therefore closed. For $0\leq j<m$, write
$$ \operatorname{gr}^j(E|_{\xi\times B}) = I^jE|_{\xi\times B}/I^{j+1}E|_{\xi\times B}. $$
Each $I^j$ is finitely generated. Thus we may choose $N>0$ such that, for every $0\leq j<m$, multiplication by generators of $I^j$ gives a $D$-equivariant surjection
$$ \bigl(\operatorname{gr}^0(E|_{\xi\times B})\bigr)^{\oplus N} \longrightarrow \operatorname{gr}^j(E|_{\xi\times B}). $$ By \eqref{quo}, it follows that $$ \rho_{\operatorname{gr}^j(E|_{\xi\times B})}(D) \leq \rho_{\operatorname{gr}^0(E|_{\xi\times B})}(D) $$
for every $0\leq j<m$. Applying \eqref{quo} to the filtration, we obtain
\begin{equation}
\rho_{E|_{\xi\times B}}(D) = \rho_{\operatorname{gr}^0(E|_{\xi\times B})}(D).
\end{equation}

Under the natural identification $\cM(B)=\cM(B_0)$, the two Shilov boundaries coincide. For every $\zeta\in\cM(B)$, the completed residue fields of $B$ and $B_0$ at $\zeta$ coincide, and
$$ E|_{\xi\times\zeta} \cong \bigl(E|_{\xi\times B}/IE|_{\xi\times B}\bigr) \widehat\otimes_{B_0}\mathcal H(\zeta). $$
Consequently, after replacing $B$, $C_\xi$, and $E|_{\xi\times B}$ by $B_0$, $C_{\xi,0}$, and $E|_{\xi\times B}/IE|_{\xi\times B}$, respectively, we may assume that $B$ is reduced.

Equipped with its spectral norm, $B$ embeds isometrically into
$$ \prod_{\zeta\in\mathrm{Sh}(B)}\mathcal H(\zeta). $$
By \cite[Lemma~3.1]{Poineau2013}, taking the completed tensor product with $\mathcal H(\xi)$ gives an isometric embedding
$$ C_\xi\longrightarrow \prod_{\zeta\in\mathrm{Sh}(B)} \bigl(\mathcal H(\xi) \widehat\otimes_K\mathcal H(\zeta)\bigr). $$
Since $E|_{\xi\times B}$ is finite projective over $C_\xi$, the natural map
$$ E|_{\xi\times B}\longrightarrow \prod_{\zeta\in\mathrm{Sh}(B)}E|_{\xi\times\zeta} $$
is also a strict injection.

Fix a Banach module norm on $E|_{\xi\times B}$, and equip each $E|_{\xi\times\zeta}$ with the corresponding completed tensor norm. By strict injectivity, there exists a constant $M>0$ such that, for all $v\in E|_{\xi\times B}$,
$$ \lVert v\rVert_{E|_{\xi\times B}} \leq M\max_{\zeta\in\mathrm{Sh}(B)} \lVert v\otimes1\rVert_{E|_{\xi\times\zeta}}. $$ Moreover, by the definition of the completed tensor norm, $$ \lVert v\otimes1\rVert_{E|_{\xi\times\zeta}} \leq\lVert v\rVert_{E|_{\xi\times B}}, \qquad \lVert D^n\rVert_{E|_{\xi\times\zeta},\mathrm{op}} \leq\lVert D^n\rVert_{E|_{\xi\times B},\mathrm{op}}. $$
Applying the bound from strict injectivity to $D^nv$ and using these inequalities, we obtain
$$ \max_{\zeta\in\mathrm{Sh}(B)} \lVert D^n\rVert_{E|_{\xi\times\zeta},\mathrm{op}} \leq \lVert D^n\rVert_{E|_{\xi\times B},\mathrm{op}} \leq M\max_{\zeta\in\mathrm{Sh}(B)} \lVert D^n\rVert_{E|_{\xi\times\zeta},\mathrm{op}}. $$
Since $\mathrm{Sh}(B)$ is finite, the assertion follows by taking $n$-th roots and letting $n$ tend to infinity.
\end{proof}

We now prove that the series in \eqref{Tsc} converges. Choose a submultiplicative Banach norm on $B$ with $\lVert 1\rVert_B=1$, and equip $A_K$ with its spectral norm and $C$ and $C_\xi$ with their completed tensor norms. Fix a Banach $C$-module norm on $E$.

For each $\zeta\in\cM(B)$, the space $\cM(A_K\widehat\otimes_K\mathcal H(\zeta))$ has a unique Shilov boundary point, as shown in the proof of \Cref{minip}. Denote this point by $\xi_\zeta$.
Recall that $A_K\widehat\otimes_K\mathcal H(\zeta)$ is integral. Since $\xi_\zeta$ lies above $\xi$, there is a natural bounded homomorphism
\begin{equation}\label{xize}
\mathcal H(\xi)\widehat\otimes_K\mathcal H(\zeta) \longrightarrow\mathcal H(\xi_\zeta).
\end{equation}
The map $A_K\widehat\otimes_K\mathcal H(\zeta)\to\mathcal H(\xi_\zeta)$ is a strict injection, since the norm defined by $\xi_\zeta$ is equivalent to the completed tensor norm. Passing to the completed localization at the nonzero elements of $A_K$, we see that \eqref{xize} is also a strict injection.

Since $\partial_i$ extends to $\mathcal H(\xi)$, the operator $\nabla_{\partial_i}$ is defined on $E|_{\xi\times B}$. Write $E|_{A\times\zeta}=E\widehat\otimes_B\mathcal H(\zeta)$ for the fiber at $\zeta$. By our assumption on its radius of convergence, we have
$$ \rho_{(E|_{A\times\zeta})_{\xi_\zeta}}(\nabla_{\partial_i}) <\frac{\omega}{|\varpi|}. $$ The natural map $$ E|_{\xi\times\zeta}\longrightarrow (E|_{A\times\zeta})_{\xi_\zeta} $$ is a strict injection. It follows that $$ \rho_{E|_{\xi\times\zeta}}(\nabla_{\partial_i}) \leq\rho_{(E|_{A\times\zeta})_{\xi_\zeta}}(\nabla_{\partial_i}) <\frac{\omega}{|\varpi|}. $$ Applying \Cref{lemrad}, we obtain $$ \rho_{E|_{\xi\times B}}(\nabla_{\partial_i}) =\max_{\zeta\in\mathrm{Sh}(B)} \rho_{E|_{\xi\times\zeta}}(\nabla_{\partial_i}) <\frac{\omega}{|\varpi|}. $$
Thus there exist constants $0<\epsilon<\omega/|\varpi|$ and $M>0$ such that, for every $1\leq i\leq d$ and every integer $s\geq 0$, we have
\begin{equation}\label{orq}
\lVert \nabla_{\partial_i}^{s}\rVert_{E|_{\xi\times B},\mathrm{op}} \leq M^{1/d}\left(\frac{\omega}{|\varpi|}-\epsilon\right)^s.
\end{equation}
For $1\leq i\leq l$, the Leibniz rule gives
$$ \nabla_{x_i\partial_i} (\nabla_{x_i\partial_i}-1)\cdots (\nabla_{x_i\partial_i}-s+1) =x_i^s\nabla_{\partial_i}^s. $$
Consequently, on $E|_{\xi\times B}$ we have
$$ Q_{\underline k} =x_1^{k_1}\cdots x_l^{k_l} \nabla_{\partial_1}^{k_1}\cdots\nabla_{\partial_d}^{k_d}. $$
By \eqref{orq}, for every $\underline k\in\mathbb N^d$ we obtain
$$ \lVert Q_{\underline k}\rVert_{E|_{\xi\times B},\mathrm{op}} \leq M\left(\frac{\omega}{|\varpi|}-\epsilon\right)^{|\underline k|}. $$

The map
$$ A_K\widehat\otimes_K B\longrightarrow\mathcal H(\xi)\widehat\otimes_K B $$
is isometric. Since $E$ is finite projective over $C$, the map $E\to E|_{\xi\times B}$ is a strict injection. Each $Q_{\underline k}$ preserves $E$, so, after increasing $M$ if necessary, we obtain
\begin{equation}\label{nes}
\lVert Q_{\underline k}\rVert_{E,\mathrm{op}} \leq M\left(\frac{\omega}{|\varpi|}-\epsilon\right)^{|\underline k|}.
\end{equation}
Moreover, since $\epsilon_i(G,F)\in\varpi A$ and $|\underline k!|\geq\omega^{|\underline k|}$, we have
\begin{equation}\label{stir}
\left\lVert\frac{\epsilon_{\underline k}(G,F)}{\underline k!}\right\rVert_C \leq\left(\frac{|\varpi|}{\omega}\right)^{|\underline k|}.
\end{equation}
Since $(\omega/|\varpi|-\epsilon)|\varpi|/\omega<1$, the bounds \eqref{nes} and \eqref{stir} show that the series in \eqref{Tsc} converges. 

Therefore, \eqref{Tsc} defines an $\mathcal{O}_{\mathfrak{U}_T}$-linear map $$
\Theta_{G,F}\colon G_T^*(\mathcal E|_{\mathfrak U_T}) \longrightarrow F_T^*(\mathcal E|_{\mathfrak U_T}). 
$$
Finally, by direct computations, we obtain that $\Theta_{F,F}=\mathrm{id}$ is the identity and for three log-compatible local Frobenius liftings $F,G,H$, we have $$\Theta_{F,H}\circ \Theta_{G,F}=\Theta_{G,H}.$$
This shows that these Frobenius pullbacks glue together and define a $T$-family of log-connections on $(X_T^{\mathrm{an}}, D_{T}^{\mathrm{an}})$. Applying the same construction to the union of two indexed covers shows that the resulting family is independent, up to canonical isomorphism, of the cover, the chosen adapted coordinates, and the local Frobenius liftings. 

It is clear from the construction that $\mathrm{Frob}^\ast$ commutes with base change. For the radius statement, it suffices to restrict to a small enough open subset $\mathfrak{U}_t$ of $X_t^{\mathrm{an}}$ that does not intersect with $\mathfrak{D}_{t}$ and choose a local Frobenius lifting so that \(F^*x_i=x_i^q\) in étale coordinates $x_1, \ldots, x_d$ of $\mathfrak{U}_t$. Then since \(|\varpi|\geq p^{-1}>p^{-p/(p-1)}\), the statement follows from \Cref{separating} and \cite[Corollary 10.4.3]{Kedlaya}.
\end{proof}

\begin{remark}\label{Berthelot}
Let $\mathfrak{U}\subseteq \mathfrak{X}$ be a formal open subscheme. For each integer $m\geq 0$, Berthelot has defined (cf. \cite[\S2.4.1, (2.4.1.1) and (2.4.1.4)]{Berthelot00}) the sheaf of completed differential operators of level $m$ on $\mathfrak{U}$, $\widehat{\mathcal D}^{(m)}_{\mathfrak U,\mathbb Q}$. 
It is direct to check (cf. the proof of \Cref{largerad}) that the category of integrable connections $(\mathcal E,\nabla)$ on $\mathfrak{U}_K$ with $$\operatorname{rad}(\mathcal E,\nabla)> \omega^{1/p^m}$$
is a full subcategory of $\widehat{\mathcal D}^{(m)}_{\mathfrak U,\mathbb Q}$-modules coherent over $\mathcal O_{\mathfrak U,\mathbb Q}$. Moreover, if $m$ is large so that the ideal $\mathfrak{a}$ is $m$-PD-nilpotent, Berthelot has constructed a Frobenius pullback functor (see \cite[4.1.3]{Berthelot} when the Frobenius element can be lifted and \cite[4.1.4(iv)-(v)]{Berthelot00} for the gluing), which turns out to be an equivalence of categories: $$ F^*:
\widehat{\mathcal D}^{(m)}_{\mathfrak U,\mathbb Q}\text{-Mod}
\xrightarrow{\sim}
\widehat{\mathcal D}^{(m+s)}_{\mathfrak U,\mathbb Q}\text{-Mod},$$
where $s$ is the integer so that $q=p^s$. It is direct to see that on specializing to the Raynaud generic fiber, Berthelot's construction coincides with the construction of \Cref{frobenius} with $T=\Spa(K)$. Indeed, Berthelot's construction allows coefficients in an auxiliary algebra (cf. \cite[\S4.1.1]{Berthelot00}) and hence applies in particular to families parametrized by $\Spa(A)$, where $A$ is a finite-dimensional commutative $K$-algebra. 

Let $\Sigma\subseteq \frac{1}{r}\mathbb{Z}$. By an argument similar to that of Berthelot, we can show that $\mathrm{Frob}^\ast$ induces an equivalence between the category of $T$-families of locally free integrable log-connections on $(X_T^{\mathrm{an}} , D^{\mathrm{an}}_T)$ with exponents in $\Sigma$ whose radius of convergence takes values in $]|\varpi|,1]$ and that of such families whose radius of convergence takes values in $]|\varpi|^{1/q},1]$ with exponents in $q\Sigma$. 

\end{remark}

By \Cref{fIS} and \Cref{GAGA}, we have the following corollary. 
\begin{cor}
Let $T$ be a rigid analytic space over $K$, and let $(\mathcal E_{\bullet},\nabla_{\bullet})$ be a $T$-family of  parabolic connections on $(X^{\mathrm{an}}_T,D^{\mathrm{an}}_T)$. Assume that the radius of convergence map
$$ \operatorname{rad}_{(\mathcal E_0,\nabla_0)}\colon T\longrightarrow ]0,1] $$
has image contained in $]|\varpi|,1]$. Then there is a unique isomorphism class of $T$-families of parabolic connections $(\cF_\bullet, \nabla^{\cF_\bullet})$ such that for all $\alpha\in \frac{1}{r}\mathbb{Z}^m$
$$(\cF_0, \nabla^{\cF_0} )|_{X^{\mathrm{an}}_T-D^{\mathrm{an}}_T} \cong \mathrm{Frob}^*(\mathcal E_\alpha,\nabla_\alpha)|_{X^{\mathrm{an}}_T-D^{\mathrm{an}}_T}. $$
We denote $\mathrm{Frob}^\ast(\cE_{\bullet},\nabla_{\bullet}):= (\cF_\bullet, \nabla^{\cF_\bullet})$. 
\end{cor}
\begin{proof}
This is a direct corollary of \Cref{frobenius} where we use \Cref{GAGA} to pass to algebraic connections and then the logarithmic extension result \Cref{fIS} to obtain the required $T$-family of parabolic connections. 
\end{proof}
\begin{remark}
Let $(\cE, \nabla)$ be a locally free log-connection on $(\mathscr{X}_L, \mathscr{D}_L)$ of rank $n$ with nilpotent residues. Suppose that the radius of convergence of the analytification of the associated parabolic connection is $>|\varpi|$. Then we apply Frobenius pullback to the associated parabolic connection and, by \Cref{GAGA}, $\mathrm{Frob}^\ast(\cE, \nabla)$ is a well-defined locally free log-connection on $(\mathscr{X}_L, \mathscr{D}_L)$ of rank $n$ with nilpotent residues. 
\end{remark}

Let $L/K$ be a finite extension. We extend $F^*$ linearly to the coefficients in $L$ as in \Cref{extension-coefficients}, taking $\sigma_L=\mathrm{id}_L$. Thus on $U_{\widetilde L}$ we use the base change of the $q$-power Frobenius of $U_{\widetilde K}$.
\begin{prop}\label{divisible}
There is a natural bijection between isomorphism classes of rank $n$ tame overconvergent $F$-isocrystals on $U_{\widetilde K}$ with coefficients in $L$ and exponent classes in $\frac1r\mathbb Z/\mathbb Z$, and isomorphism classes of locally free integrable log-connections $(\cE,\nabla)$ on $(\mathscr X_L,\mathscr D_L)$ of rank $n$ with nilpotent residues and radius of convergence $1$, together with an isomorphism
$$\Phi:\mathrm{Frob}^*(\cE,\nabla)\xrightarrow{\sim}(\cE,\nabla).$$
If $q^{fi}-1\mid r$ for $1\leq i\leq n$ and every orbit length $f$ of Frobenius on the geometric irreducible components of $D_{\widetilde K}$, the condition on the exponents is automatic.
\end{prop}
\begin{proof}
Choose the sections $\tau_i$ in Theorem~\ref{Shi} with values in $[0,1[$. Let us first omit the datum of $\Phi$. By Theorems~\ref{BL}, \ref{nilpotent}, \ref{fIS} and \Cref{GAGA}, the functor
$$ (\cE,\nabla)\longmapsto \bigl(\pi_*(\cE,\nabla)\bigr)^{\mathrm{an}} $$
induces an equivalence between the category of log-connections in the statement and that of log-$\nabla$-modules of rank $n$ on $(\mathfrak X_L,\mathfrak D_L)$ with radius of convergence $1$ and exponents in $[0,1[\cap\frac1r\mathbb Z$.

We have proved in \cite{AOSY} that a locally free integrable connection on a smooth rigid space is convergent if and only if its radius of convergence is $1$. By \Cref{extension-coefficients}, restriction therefore induces an equivalence with the category of tame overconvergent isocrystals of rank $n$ on $U_{\widetilde K}$ with coefficients in $L$ and exponent classes in $\frac1r\mathbb Z/\mathbb Z$. By uniqueness of the logarithmic extension with exponents in $[0,1[$, we have a natural isomorphism
$$ \bigl(\pi_*\mathrm{Frob}^*(\cE,\nabla)\bigr)^{\mathrm{an}}\cong F_\tau^*\bigl((\pi_*(\cE,\nabla))^{\mathrm{an}}\bigr). $$
Thus the above equivalence induces an equivalence between the corresponding categories of objects with Frobenius structures. 

Finally, let $f$ be the length of the Frobenius orbit of a geometric irreducible component of $D_{\widetilde K}$. Since multiplication by $q^f$ permutes the exponent classes along this component, for every such class $a$ we have
$$ (q^{fi}-1)a=0 \qquad\text{for some }1\leq i\leq n. $$
Under our assumption on $r$, we have $ra=0$, as desired. 
\end{proof}

\subsection{Verschiebung morphism}
The aim of this subsection is to define Frobenius pullback as a morphism on the moduli space of parabolic connections with large radius of convergence, which we call the Verschiebung morphism. 

The main difficulty is that our moduli space is just a coarse moduli space and a universal family does not exist,  even in the \'etale topology or in other finer topologies (the issue only lies in the semistable but non-stable locus). Moreover, in the non-archimedean case, we do not know if taking a geometric invariant theoretical quotient commutes with analytification. However, we show in the following that it at least commutes with taking the Raynaud generic fiber and this suffices for our use. 

\subsubsection{}
In the following, $G$ is a reductive group scheme over $\mathfrak{o}_K$.  We write $G_K:=G\times_{\Spec(\mathfrak{o}_K)} \Spec(K)$.

Let $\mathcal{O}(G)$ be the coordinate Hopf algebra of $G$. An action of $G$ on $\Spec(A)$, where $A$ is an $\mathfrak{o}_K$-algebra, defines a (co)action of $G$ on $A$. It is an $\mathfrak{o}_K$-algebra homomorphism
$$ \rho:A\longrightarrow \mathcal{O}(G)\otimes_{\mathfrak{o}_K} A, $$
satisfying the usual Hopf-algebra compatibility conditions.
The invariant subring is defined by
$$ A^{G} = \{a\in A\mid\rho(a)=1\otimes a\}. $$

If $A$ is an $\mathfrak{o}_K$-algebra, we denote by $$ A^{\wedge}:=\varprojlim_n A/\varpi^nA $$
its $\varpi$-adic completion. We write $A_\varpi=A[1/\varpi]$. For an $\mathfrak{o}_K$-module $M$ and $j\geq 1$, put $$ M[\varpi^j]=\ker(\varpi^j:M\to M),\qquad M[\varpi^\infty]=\bigcup_{j\geq1}M[\varpi^j]. $$ As in other parts of the article, we write
$$\mathfrak G:=\Spf\bigl(\cO(G)^{\wedge}\bigr)
$$
for the $\varpi$-adic formal completion of $G$, and $\mathfrak G_K$ for its Raynaud generic fiber.

\begin{lem}\label{invert}
Let $A$ be an $\mathfrak{o}_K$-algebra equipped with a $G$-action.  Then the natural map
$$ (A^{G})_{\varpi} \longrightarrow (A_{\varpi})^{G_K} $$
is an isomorphism.
\end{lem}

\begin{proof}
By definition, the invariant submodule $A^{G}$ is the kernel of the map
$$ \rho-1:   A\longrightarrow \cO(G)\otimes_{\mathfrak{o}_K} A, $$
where $1$ denotes the obvious map $a\mapsto 1\otimes a$.  $K$ is flat over $\mathfrak{o}_K$, and
$$ K\otimes_{\mathfrak{o}_K}\cO(G)=\cO(G_K). $$
Thus inverting $\varpi$ carries this kernel to the corresponding kernel for the $G_K$-action on $A_{\varpi}$.
\end{proof}

We recall Alper's definition \cite[3.3.1]{Alper}: a ring homomorphism $B\rightarrow A$ is an adequate homeomorphism if the corresponding morphism of affine schemes $\Spec(A)\rightarrow \Spec(B)$ is an integral, universal homeomorphism which is a local isomorphism at all points with a residue field of characteristic 0. 

\begin{prop}\label{adequate}
Let $A$ be a finitely generated $\mathfrak{o}_K$-algebra equipped with a $G$-action, and put $B=A^{G}$.  Let $B'$ be a finitely generated $B$-algebra and put
$$ A':=A\otimes_B B', $$
where $G$ acts on $A'$ through its action on $A$.  Then the natural morphism
$$ B'\longrightarrow (A')^{G} $$
is a finite adequate homeomorphism which becomes an isomorphism after inverting $\varpi$:
$$ B'_{\varpi}\xrightarrow{\sim} (A')^{G}_{\varpi}. $$ Moreover, it induces an isomorphism $$ (B')^{\wedge}_{\varpi} \xrightarrow{\sim} ((A')^{G})^{\wedge}_{\varpi}. $$
\end{prop}

\begin{proof} 
It is proved in \cite[Remark~5.2.7]{Alper} that the map
$$ B'\longrightarrow (B'\otimes_B A)^{G}=(A')^{G} $$
is an adequate homeomorphism. Since in characteristic $0$, an adequate homeomorphism is an isomorphism,  this map becomes an isomorphism after inverting $\varpi$. Moreover, by Seshadri's theorem on finite generation of invariants for reductive group schemes \cite[Theorem~2]{Seshadri} (see also \cite[Theorem~6.3.3]{Alper}), $(A')^{G}$ is a finite type $\mathfrak{o}_K$-algebra, hence finite type over $B'$. Therefore the integral map $B'\to (A')^{G}$ is finite.

Let $K_0$ and $Q_0$ be the kernel and cokernel of $B'\to (A')^{G}$.  They are finite $B'$-modules satisfying $$
        K_{0,\varpi}=Q_{0, \varpi}=0.
$$
Since $B'$ is noetherian, both $K_0$ and $Q_0$ are killed by a common power of $\varpi$.  Since taking $\varpi$-adic completion is an exact functor on finitely generated $B'$-modules, the kernel and cokernel of
$$ (B')^{\wedge} \longrightarrow ((A')^{G})^{\wedge} $$
are still killed by a power of $\varpi$.  After inverting $\varpi$, they vanish.  Hence the induced morphism
$$ (B')^{\wedge}_{\varpi} \rightarrow ((A')^{G})^{\wedge}_{\varpi} $$
is an isomorphism. 
\end{proof}

\begin{thm}\label{GIT}
Let $A$ be a finitely generated $\mathfrak{o}_K$-algebra equipped with a $G$-action.  The natural map
$$ (A^{G})^{\wedge} \longrightarrow \varprojlim_n (A/\varpi^{n}A)^{G} $$
is injective, has cokernel killed by a fixed power of $\varpi$, and becomes an isomorphism after inverting $\varpi$.  Consequently,
$$ \bigl(A^{\wedge}_{\varpi}\bigr)^{\mathfrak G_K} = (A^{G})^{\wedge}_{\varpi}. $$
\end{thm}

\begin{proof}
For each $n\ge 1$, the exact sequence
$$ 0\longrightarrow \varpi^{n}A \longrightarrow A \longrightarrow A/\varpi^{n}A \longrightarrow 0 $$ induces the following exact sequence $$ 0\longrightarrow (\varpi^{n}A)^{G} \longrightarrow A^{G} \longrightarrow (A/\varpi^{n}A)^{G} \longrightarrow H^1(G,\varpi^{n}A). $$
Hence the map \begin{equation}\label{finitelevel}A^{G}/(\varpi^{n}A)^{G}\longrightarrow (A/\varpi^{n}A)^{G}\end{equation}
is injective, and its cokernel is contained in $H^1(G,\varpi^{n}A).$

We first show that these cokernels are killed by $\varpi^N$ for some $N$ independent of $n$.  Let $A[\varpi^{n}]$ be the $\varpi^n$-torsion submodule of $A$. Then the following sequence is exact: \begin{equation}\label{sesH} H^1(G,A) \longrightarrow H^1(G,\varpi^{n}A) \longrightarrow H^2(G,A[\varpi^{n}]).
\end{equation}
It suffices to show that both $H^1(G,A)$ and $H^2(G,A[\varpi^{n}])$ are killed by a fixed power of $\varpi$ that is independent of $n$. This is clear for $H^2(G,A[\varpi^{n}])$. Since $A$ is noetherian, its $\varpi$-power torsion submodule $A[\varpi^\infty]$ is killed by $\varpi^e$ for some $e$ independent of $n$.   The $\mathfrak{o}_K$-module $H^2(G,A[\varpi^{n}])$ is therefore killed by $\varpi^e$. 

Now we consider $H^1(G,A)$. Since inverting $\varpi$ is an exact operation, the formation of cohomology groups commutes with inverting $\varpi$, and we have
$$ H^1(G,A)_{\varpi} \cong H^1(G_K, A_{\varpi}). $$
As $K$ has characteristic $0$, the reductive group $G_K$ is linearly reductive.  Hence the invariants functor over $K$ is exact and
$$ H^1(G_K,A_{\varpi})=0. $$
Thus $H^1(G,A)$ consists of $\varpi$-power torsion elements:
$$ H^1(G,A)=H^1(G,A)[\varpi^\infty]. $$
By van der Kallen's result \cite[Theorem~10.5]{VdK}, $H^1(G,A)$ is a noetherian $A^{G}$-module. Therefore $H^1(G,A)$ is killed by $\varpi^c$ for some $c$.  By \eqref{sesH}, it follows that $H^1(G,\varpi^{n}A)$ is killed by $\varpi^{c+e}$, uniformly in $n$.

Next we compare the two filtrations on $A^{G}$:
$$ \{(\varpi^{n}A)^{G}\}_{n\ge 0} \quad\text{and}\quad \{\varpi^{n}A^{G}\}_{n\ge 0}. $$ The inclusion $$ \varpi^{n}A^{G} \subseteq (\varpi^{n}A)^{G} $$
is immediate.  Conversely, let $a\in A$ and 
$$ r=\varpi^{n+e}a\in (\varpi^{n+e}A)^{G}. $$ Let $$ \rho:A\longrightarrow \cO(G)\otimes_{\mathfrak{o}_K} A $$
be the coaction of $G$ on $A$, and let
$$ \delta(a):=\rho(a)-1\otimes a \in \cO(G)\otimes_{\mathfrak{o}_K} A $$
be the coaction difference.  Since $r$ is invariant, we have $\varpi^{n+e}\delta(a)=0,$ so $\delta(a)$ is a $\varpi$-power torsion element.  Since $\cO(G)$ is flat over $\mathfrak{o}_K$, we have an exact sequence
$$ 0\to \cO(G)\otimes_{\mathfrak{o}_K} A[\varpi^\infty] \to \cO(G)\otimes_{\mathfrak{o}_K} A \to \cO(G)\otimes_{\mathfrak{o}_K} (A/A[\varpi^\infty]) \to 0, $$
and $\cO(G)\otimes_{\mathfrak{o}_K} (A/A[\varpi^\infty])$ is $\varpi$-power torsion free.  It follows that the $\varpi$-power torsion elements of $\cO(G)\otimes_{\mathfrak{o}_K} A$ all come from $\cO(G)\otimes_{\mathfrak{o}_K} A[\varpi^\infty]$, so they are killed by $\varpi^e$.  Therefore
$$ \delta(\varpi^e a)=\varpi^e\delta(a)=0. $$
Thus $\varpi^e a\in A^{G}$, and
$$ r=\varpi^{n}(\varpi^e a) \in \varpi^{n}A^{G}. $$ Hence the two filtrations are cofinal.  Consequently, $$ (A^{G})^{\wedge} = \varprojlim_n A^{G}/(\varpi^{n}A)^{G}. $$

The natural map
$$ (A^{G})^{\wedge} \longrightarrow \varprojlim_n (A/\varpi^{n}A)^{G} $$
is injective by \eqref{finitelevel}. For $(x_n)_n\in\varprojlim_n(A/\varpi^n A)^G$, each $\varpi^{c+e}x_n$ lifts uniquely to $A^G/(\varpi^n A)^G$ by the bound on the finite-level cokernels. The lifts are compatible by uniqueness. Hence the cokernel is killed by $\varpi^{c+e}$ and the map becomes an isomorphism after inverting $\varpi$.

Finally, we prove the last assertion. Let $ h\in \bigl(A^{\wedge}_{\varpi}\bigr)^{\mathfrak G_K}.$ Choose $N\geq 0$ and $x\in A^{\wedge}$ such that
$$ x/1=\varpi^N h\quad\text{in } A^{\wedge}[1/\varpi]. $$
The coaction difference $\delta(x)$ is zero after inverting $\varpi$. That is, it is zero in
$$ \left(\cO(G)\otimes_{\mathfrak{o}_K} A\right)^{\wedge}_{\varpi}. $$
The ring $(\cO(G)\otimes_{\mathfrak{o}_K} A)^{\wedge}$ is noetherian, so its $\varpi$-power torsion is killed by some fixed power $\varpi^{e'}$. Hence $\varpi^{e'}x$ is invariant before inverting $\varpi$, and therefore defines a compatible system of finite-level invariants in
$$ \varprojlim_n (A/\varpi^{n+1}A)^{G}. $$ By the comparison already proved, $$ \varpi^{e'}x \in (A^{G})^{\wedge}_{\varpi}. $$
Thus $h\in (A^{G})^{\wedge}_{\varpi}$.  The reverse inclusion is immediate from the coaction.
\end{proof}

\subsubsection{Construction of the Verschiebung morphism}
Let
$$ \psi:Q_{n}\longrightarrow M_{n} $$
be our GIT presentation as in \Cref{framemoduli}. Recall that $Q_n$ is a fine moduli space for framed semistable $\Lambda$-modules with nilpotent residues and it carries a universal framed family, and
$$ M_n=Q_n/\!/G, $$
where $G=\mathrm{SL}_{P(N),\mathfrak{o}_K}$ acts by changing the framing. Let $(\cF_{Q^{\mathrm{an}}_{n}}, \alpha_{Q^{\mathrm{an}}_{n}})$ be the analytified universal framed family on $Q_{n}^{\mathrm{an}}$. Let $\alpha$ be a real number such that $1> \alpha\geq |\varpi|$, and restrict the family to $Q^{\mathrm{an}}_{n, ]\alpha, 1]}$. By \Cref{frobenius}, the Frobenius pullback family $\Phi(\cF_{Q_{n, ]\alpha, 1]}^{\mathrm{an}}  })$ on $Q^{\mathrm{an}}_{n, ]\alpha, 1]}$ is well-defined. By \Cref{analytic},  it defines a morphism 
$$\Psi: Q^{\mathrm{an}}_{n, ]\alpha, 1]}\longrightarrow  M^{\mathrm{an}}_{n, ]\alpha, 1]}.$$
By our construction, $\Psi$ is independent of the framing $\alpha_{Q^{\mathrm{an}}_{n}}$. 

\begin{thm}
\label{Verschiebung}
Put $\gamma=\max\{|\varpi|,\omega\}$ and suppose that $\gamma\leq\alpha<1$. There exists a unique morphism of rigid analytic spaces
$$ \mathsf V: {M}^{\mathrm{an}}_{n, ]\alpha,1]} \longrightarrow M^{ \mathrm{an}}_{n,]\alpha,1]}, $$
such that $\Psi=\mathsf V\circ \psi^{\mathrm{an}} $ on $Q^{\mathrm{an}}_{n, ]\alpha, 1]}$. We call $\mathsf V$ the Verschiebung morphism. 
\end{thm}
\begin{proof}
Recall that $\mathfrak{Q}_{n, K}$ and $\mathfrak{M}_{n, K}$ denote the Raynaud generic fibers of formal completions of ${Q}_{n}$ and ${M}_{n}$ along their special fibers respectively. Let $\widehat{\psi}_K$ denote the associated morphism $\mathfrak{Q}_{n,K}\rightarrow \mathfrak{M}_{n,K}$. By our choice of $\alpha$, \Cref{largeradius} implies that ${M}^{\mathrm{an}}_{n, ]\alpha,1]}\subseteq \mathfrak{M}_{n,K}$. 

We claim that $\mathfrak{M}_{n, K}$ has a basis consisting of affinoid open subspaces $U_i$, such that 
$$ U_i \cong \Spa\left( B_{i, \varpi}^{\wedge}\! \right), $$
and $\widehat{\psi}_K^{-1}(U_i)= \Spa\left(A_{i,\varpi}^{\wedge}\! \right)$ with a finite type $\mathfrak{o}_K$-algebra $A_i$ satisfying $$   \bigl( A_{i,\varpi}^{\wedge}\bigr)^{\mathfrak{G}_K} \cong  B_{i,\varpi}^{\wedge} . $$

Indeed, choose an affine open covering of the $\mathfrak{o}_K$-scheme $M_{n}$:
$$ M_{n}=\bigcup_{\alpha}\operatorname{Spec} B_\alpha, $$
with each $B_\alpha$ finitely generated over $\mathfrak{o}_K$. As $\psi$ is an affine morphism, the preimage of $\Spec(B_\alpha)$ under $\psi$ is affine. We denote it by $\Spec(A_\alpha)$.  We know that $\Spec(A_\alpha)$ carries an action of $G$ such that the restriction of $\psi$ to $\Spec(A_\alpha)$ is identified with the affine GIT quotient map $$\Spec(A_\alpha)\longrightarrow \Spec(A_\alpha^{G})=\Spec(B_\alpha). $$

The formal schemes $ \Spf\left( B_\alpha^\wedge\right) $ cover $\mathfrak{M}_{n}$, and their Raynaud generic fibers cover $\mathfrak{M}_{n, K}$. Thus $\mathfrak{M}_{n, K}$ is covered by affinoid open subspaces of the form
$$ V_\alpha = \Spa\bigl( B_{\alpha, \varpi}^{\wedge} \bigr). $$
Observe that, by density of $B_\alpha$ in $B_\alpha^\wedge$, each $V_\alpha$ has a basis of rational domains defined by elements of $B_\alpha$. More precisely, the rational domains
$$ V_\alpha\left(\frac{f_1,\ldots,f_m}{g}\right) = \left\{ x\in V_\alpha : |f_j(x)|\le |g(x)| \neq 0 \text{ for } j=1,\ldots,m \right\}, $$
where $f_1,\ldots,f_m,g\in B_\alpha$ generate $ (B_{\alpha})_{\varpi}^{\wedge}$, form a basis of the topology of $V_\alpha$. For such a rational domain, set
$$ B' := B_\alpha[X_1,\ldots,X_m]/ (gX_1-f_1,\ldots,gX_m-f_m). $$
Then $B'$ is again a finite type $\mathfrak{o}_K$-algebra, and there is a canonical isomorphism
$$ V_\alpha\left(\frac{f_1,\ldots,f_m}{g}\right)
\cong \Spa\bigl( (B')^{\wedge}_{\varpi}\bigr).  
$$ Finally, we have $$ \Spf\bigl((B')^{\wedge}\bigr) \times_{\mathfrak{M}_{n}} \Spf( (A_\alpha)^{\wedge}) \cong \Spf\bigl((B'\otimes_{B_\alpha}A_\alpha)^{\wedge}\bigr). $$
By \Cref{adequate} and \Cref{GIT}, we deduce that 
$$   \bigl( (A')^{\wedge}_{\varpi}\bigr)^{\mathfrak{G}_K} \cong  \left((A')^{G}\right)^{\wedge}_{\varpi}\cong (B')^{\wedge}_{\varpi} . $$
This implies the claim. 

Since $M^{\mathrm{an}}_{n, ]\alpha, 1]}$ is open in $\mathfrak{M}_{n, K}$, we may choose an affinoid covering of $M^{\mathrm{an}}_{n, ]\alpha, 1]}$ using the above constructed $U_i$. Note that the above claim implies that 
$$\widehat{\psi}_K|_{\widehat{\psi}_K^{-1}(U_i)}: \widehat{\psi}_K^{-1}(U_i)\longrightarrow U_i $$
is a categorical quotient of $\widehat{\psi}_K^{-1}(U_i)$ under the $\mathfrak{G}_K$-action in the category of affinoid rigid analytic spaces. After refining the covering, we may assume that \(\Psi(\widehat{\psi}_K^{-1}(U_i))\) is contained in an affinoid open subspace of \(M^{\mathrm{an}}_{n,]\alpha,1]}\).
Hence there is a morphism $$\mathsf{V}_i: U_i\longrightarrow \mathfrak{M}_{n, K}$$ 
such that $\Psi|_{\widehat{\psi}_K^{-1}(U_i)}$ factors through $\mathsf{V}_i$. 

It remains to check that the morphisms $\mathsf V_i$ coincide on overlaps. Let $U$ be an affinoid open subspace in the above basis contained in $U_i\cap U_j$. Since $\mathsf V_i$ and $\mathsf V_j$ coincide after pullback to $\widehat{\psi}_K^{-1}(U)$ and the homomorphism
$$ \cO(U)\longrightarrow \cO(\widehat{\psi}_K^{-1}(U)) $$
is injective, the ideal defining their equalizer on $U$ is zero. Thus the $\mathsf V_i$ glue to a unique morphism $\mathsf V$.

Finally, let $z$ be a classical point of $Q^{\mathrm{an}}_{n,]\alpha,1]}$. Since $\psi^{\mathrm{an}}(z)\in\mathfrak M_{n,K}$, the proof of Theorem~\ref{semired} shows that, after a finite extension $L/K$, there exists $g\in\GL_{P(N)}(L)$ such that $gz\in\mathfrak Q_{n,K}$. As $\mathfrak Q_{n,K}$ is open and both $\Psi$ and $\psi^{\mathrm{an}}$ are independent of the framing, we have
$$ \Psi=\mathsf V\circ\psi^{\mathrm{an}} $$
on a neighborhood of $z$ after base change to $L$. By faithful flatness, the ideal defining the equalizer of these two morphisms vanishes at every classical point, hence is zero.  
\end{proof}

\section{A Lefschetz fixed-point formula}
\subsection{Lefschetz fixed-point formula}
Let $\ell\neq p$ be a prime and put $C=\widehat{\overline K}$. We recall the form of the Lefschetz fixed-point formula of \cite{AY} that we will use. It generalizes the formula of Mieda \cite{Mieda} to rigid spaces which need not be smooth.

Let $\ell\neq p$ be a prime. Put $C=\widehat{\overline K}$ and $\Lambda_m=\mathbb Z/\ell^m\mathbb Z$ for $m\geq1$. For a separated taut rigid space $Y$ over $C$, we put
$$ R\Gamma_c(Y,\mathbb Q_\ell)=\bigl(R\varprojlim_m R\Gamma_c(Y,\Lambda_m)\bigr)\otimes_{\mathbb Z_\ell}\mathbb Q_\ell. $$
For an étale morphism $h:Y\to Z$ between such spaces, we denote by $h_!$ the map on compactly supported cohomology induced by $Rh_!\Lambda_m\cong Rh_!h^!\Lambda_m\to\Lambda_m$. We also write $h_!$ for $(h_C)_!$ if $h$ is defined over $K$.



Recall that $\gamma=\max\{|\varpi|,\omega\}$. In \Cref{Verschiebung} and the radius formula in Theorem-Definition~\ref{frobenius}, we have defined the morphism
$$ \mathsf V:M^{\mathrm{an}}_{n,]\gamma,1]}\longrightarrow M^{\mathrm{an}}_{n,]\gamma,1]}. $$
Since $\operatorname{rad}_M(\mathsf V x)=\operatorname{rad}_M(x)^{1/q}$, every periodic point has radius $1$. We have the following theorem. 

\begin{thm}\label{V-etale}
Suppose that $\gamma\leq\alpha<1$. Then the Verschiebung morphism
$$ \mathsf V:M^{\mathrm{an}}_{n,]\alpha,1]}\longrightarrow M^{\mathrm{an}}_{n,]\alpha,1]} $$
is étale. Moreover, a point $x\in M^{\mathrm{an}}_{n,]\alpha,1]}$ is stable if and only if $\mathsf V(x)$ is stable.
\end{thm}
The proof will be given in \Cref{etale}.

We prove the following theorem in \S\ref{tangential-action}.
\begin{thm}\label{TA}
Let $k\geq 1$ and let $x$ be a classical point of $\Fix(\mathsf V^k)$. Then $1$ is not an eigenvalue of $\mathrm{d}(\mathsf V^k)_x$ on $\mathrm T_xM_n^{\mathrm{an}}$, or equivalently of the induced endomorphism of $\mathrm T_x^*M_n^{\mathrm{an}}$.
\end{thm}

We denote by $\mathrm{Isoc}_{n, \frac{1}{r}\mathbb{Z}/\bbZ}^{\dagger,\mathrm{t,ss}}((X-D)_{\widetilde K}/\overline K)$ the set of isomorphism classes of semisimple objects of rank $n$ in $\mathrm{Isoc}^{\dagger,\mathrm t}((X-D)_{\widetilde K}/K)\otimes_K\overline K$ whose exponent classes are in $\frac{1}{r}\mathbb{Z}/\bbZ$. The $q$-power Frobenius $F$ acts on it by pullback.
We have the following theorem.
\begin{thm}\label{Lefschetz}
Let $\alpha\in [\gamma, 1[$ and let $k\geq 1$ be an integer. We have
\begin{equation}\label{ccc}
\sum_i(-1)^i\Tr\biggl(\mathsf V_!^k\mid H_c^i\bigl( (M^{\mathrm{an}}_{n,]\alpha,1]})_C,\mathbb Q_\ell\bigr)\biggr)=\#\mathrm{Isoc}_{n, \frac{1}{r}\mathbb{Z}/\bbZ}^{\dagger, \mathrm{t, ss}}\left((X-D)_{\widetilde{K}}/\overline{K}\right)^{F^k}.
\end{equation}
In particular, if the absolute ramification index $e$ of $K$ is at most $p-1$, then for every $k\geq 1$, we have
\begin{equation}\label{ccc-tube}
\sum_i(-1)^i\Tr\biggl(\mathsf V_!^k\mid H_c^i\bigl( ]N_{n, \widetilde{K}}[_C,\mathbb Q_\ell\bigr)\biggr)=\#\mathrm{Isoc}_{n, \frac{1}{r}\mathbb{Z}/\bbZ}^{\dagger, \mathrm{t, ss}}\left((X-D)_{\widetilde{K}}/\overline{K}\right)^{F^k}.
\end{equation}
\end{thm}
\begin{proof}
Since $\alpha^{1/q}>\alpha\geq\omega$, by Corollary~\ref{quasico} we may choose a quasi-compact rigid open subspace $T$ of $M^{\mathrm{an}}_{n,]\alpha,1]}$ containing $M^{\mathrm{an}}_{n,[\alpha^{1/q},1]}$. By the radius formula, $\mathsf V^k$ factors as
$$ M^{\mathrm{an}}_{n,]\alpha,1]}\xrightarrow{\mathsf V^k}T\hookrightarrow M^{\mathrm{an}}_{n,]\alpha,1]}. $$
By \cite[\S3.1]{AY} and the projection formula, the complexes $R\Gamma_c(T_C,\Lambda_m)$ are perfect and compatible with reduction of coefficients. Thus $\mathsf V_!^k$ has finite rank and we have
$$ \Tr\Bigl(\mathsf V_!^k\mid H_c^i\bigl((M^{\mathrm{an}}_{n,]\alpha,1]})_C,\mathbb Q_\ell\bigr)\Bigr)
=\Tr\bigl((\mathsf V^k|_{T})_!\mid H_c^i(T_C,\mathbb Q_\ell)\bigr). $$

We check the Mieda condition of \cite[\S3.3]{AY} for $(\id,\mathsf V^k)|_{T_C}$. Since the radius is constant under specialization, $(M^{\mathrm{an}}_{n,]\alpha,1]})_C$ is partially proper by \cite[Lemmas~1.3.10 and~5.7.3]{Huber}. By \cite[Example~2.17]{Mieda}, the closure of $T_C$ in this space, viewed as a pseudo-adic space, gives a compactification of the correspondence. There is no fixed point on the boundary since $\mathsf V^k(\overline{T_C})\subseteq T_C$.

By Proposition~\ref{V-etale}, $\mathsf V^k|_T$ is étale. By Theorem~\ref{TA}, at every classical fixed point $x$ we have
$$ \mathrm T_x\Fix(\mathsf V^k)=\ker\bigl(1-\mathrm d(\mathsf V^k)_x\bigr)=0. $$
Since $\Fix(\mathsf V^k)$ is closed in $T$, it is finite étale over $K$. Thus, by the above equality of traces and the main theorem of \cite{AY} applied to $\mathsf V^k|_{T_C}$, we obtain
$$ \sum_i(-1)^i\Tr\Bigl(\mathsf V_!^k\mid H_c^i\bigl((M^{\mathrm{an}}_{n,]\alpha,1]})_C,\mathbb Q_\ell\bigr)\Bigr)
=\#\Fix(\mathsf V^k)(C). $$

By \eqref{dimensionsep} and \eqref{quo}, subquotients of a connection of radius $1$ have radius $1$. Thus, by the remark following Theorem~\ref{moduli} and the proof of Proposition~\ref{divisible}, restriction of the zeroth parabolic term induces a bijection
$$ \{x\in M_n(\overline K)\mid\operatorname{rad}_M(x)=1\}
\xrightarrow{\sim}\mathrm{Isoc}_{n,\frac1r\bbZ/\bbZ}^{\dagger,\mathrm{t,ss}}\bigl((X-D)_{\widetilde K}/\overline K\bigr) $$
under which $\mathsf V$ corresponds to $F^*$. Since every fixed point of $\mathsf V^k$ has radius $1$, taking fixed points gives \eqref{ccc}.

Finally, if $e\leq p-1$, then we can take $\alpha=\gamma=\omega$. The second assertion follows from the first one with $\alpha=\omega$ and \Cref{largeradius}.
\end{proof}

We denote by
$$ \mathrm{Isoc}_{n,\frac1r\bbZ/\bbZ}^{\dagger,\mathrm{t,irr}}\bigl((X-D)_{\widetilde K}/\overline K\bigr)
\subseteq \mathrm{Isoc}_{n,\frac1r\bbZ/\bbZ}^{\dagger,\mathrm{t,ss}}\bigl((X-D)_{\widetilde K}/\overline K\bigr) $$
the subset of classes of irreducible objects. 
Let $\cR$ be a compatible local weight datum that is $q$-invariant. We denote by $\mathrm{Isoc}_{n,\cR}^{\dagger,\mathrm{t,irr}}\bigl((X-D)_{\widetilde K}/\overline K\bigr)$ the subset of these classes whose associated log-connections on $\mathscr X_{\overline K}$ have local weight datum $\cR$.

\begin{cor}\label{ccirs}
Under the hypotheses of \Cref{Lefschetz}, we have
\begin{multline}\label{ccir}
\sum_i(-1)^i\Tr\Bigl(\mathsf V_!^k\mid H_c^i\bigl((M^{\mathrm{irr, an}}_{n,]\alpha,1]})_C,\mathbb Q_\ell\bigr)\Bigr) 
=\#\mathrm{Isoc}_{n,\frac1r\bbZ/\bbZ}^{\dagger,\mathrm{t,irr}}\bigl((X-D)_{\widetilde K}/\overline K\bigr)^{F^k}.
\end{multline}\end{cor}
We can also consider the counting problem with prescribed exponents. Then we have the following corollary. 

\begin{cor}\label{ccir-Rs}
Under the hypotheses of \Cref{Lefschetz}, we have
\begin{multline}\label{ccir-R}
\sum_i(-1)^i\Tr\Bigl((\mathsf V^k)_!\mid H_c^i\bigl((M^{\mathrm{irr, an}}_{\cR,]\alpha,1]})_C,\mathbb Q_\ell\bigr)\Bigr)
=\#\mathrm{Isoc}_{n,\cR}^{\dagger,\mathrm{t,irr}}\bigl((X-D)_{\widetilde K}/\overline K\bigr)^{F^k}.
\end{multline}
\end{cor}

\begin{proof}[Proof of \Cref{ccirs} and \Cref{ccir-Rs}]
Let $T$ be as in the proof of \Cref{Lefschetz}. On each stratum $\mathscr D_I^\circ$, the $k$-fold Frobenius pullback induces
$$ \mathrm X^\ast(\mu_r^I)\xrightarrow{\sim}\mathrm X^\ast(\mu_r^I),\qquad \chi\longmapsto q^k\chi. $$
Thus, for $\cR$ as in \eqref{ccir-R},
$$ (\mathsf V^k)^{-1}\bigl(M^{\mathrm{an}}_{\cR,]\alpha,1]}\bigr)=M^{\mathrm{an}}_{\cR,]\alpha,1]}. $$
By Proposition~\ref{V-etale}, the Zariski open subspaces
$$ (T\cap M_n^{\mathrm{irr,an}})_C,\text{ and } (T\cap M^{\mathrm{irr, an}}_{\cR,]\alpha,1]})_C $$
of $T_C$ are therefore equal to their inverse images under $\mathsf V^k|_{T_C}$. Applying the main theorem \cite{AY} again as in the proof of \Cref{Lefschetz}, we obtain \eqref{ccir} and \eqref{ccir-R} by \Cref{irreducible}.
\end{proof}

\begin{remark}
One may also consider the counting problem with prescribed local monodromy actions. Since this problem requires no new ingredients, we omit it here. 
\end{remark}

\subsection{$\mathsf{V}$ is \'etale}\label{etale}
In this subsection we give some preliminary work that will be used to prove \Cref{TA} in the next subsection and we prove \Cref{V-etale}. 
\subsubsection{Deformation}
Let $L/K$ be a field extension.  Let $(\mathcal{E},\nabla)$ be an integrable locally free log-connection of rank $n$ on $(\mathscr{X}_L,\mathscr{D}_L)$. Suppose that the residues of $(\mathcal{E},\nabla)$ along each $\mathscr{D}_{i, L}$ are nilpotent. 

Let $\mathbf{Art}_{L}$ be the category of local Artin $L$-algebras with residue field equal to $L$ and $\mathbf{Set}$ the category of sets. Let ${\mathscr{D}ef}_{(\mathcal{E},\nabla)}: \mathbf{Art}_{L}\rightarrow \mathbf{Set}$ be the deformation functor of $(\cE, \nabla)$. For a local Artinian $L$-algebra $A$ with residue field $L$, the set ${\mathscr{D}ef}_{(\mathcal{E},\nabla)}(A)$ consists of isomorphism classes of triples $(\mathcal{E}_A,\nabla_A, \iota)$, where $(\mathcal{E}_A,\nabla_A)$ is an integrable locally free log-connection on $(\mathscr{X}_A,\mathscr{D}_A)/A$ and $\iota$ is an isomorphism between the special fiber of $(\mathcal{E}_A,\nabla_A)$ and $(\mathcal{E},\nabla)$. 

Let $\mathscr{D}ef_{(\mathcal{E},\nabla)}^{\mathrm{par}}$ be the subfunctor of $\mathscr{D}ef_{(\mathcal{E},\nabla)}$ consisting of deformations satisfying
\begin{equation}\label{residuepc}
\res_i(\nabla_A)^n=0\quad\text{on }\mathcal E_A|_{\mathscr D_{i,A}}\qquad(i=1,\ldots,m).
\end{equation}

Let $U=\mathscr{X}-\mathscr{D}$. Then it is identified with the open subset $X-D$. Let ${\mathscr{D}ef}_{(\mathcal{E},\nabla)|_{U_L}}$ be the deformation functor of the restriction of $(\cE, \nabla)$ to $U_L$. 

Let $\mathrm{T}\mathscr{D}ef_{(\mathcal{E},\nabla)}$ be the tangent space of the deformation functor. The subfunctor $\mathscr{D}ef^{\mathrm{par}}_{(\cE,\nabla)}$ is closed. In particular, the induced map of tangent spaces
$$\mathrm{T}\mathscr{D}ef^{\mathrm{par}}_{(\mathcal{E},\nabla)}\longrightarrow \mathrm{T}\mathscr{D}ef_{(\mathcal{E},\nabla)}$$
 is an inclusion. It is well known that there are natural isomorphisms
$$\mathrm T\mathscr{D}ef_{(\mathcal{E},\nabla)}\cong \mathbb{H}^1(\mathscr{X}_L, \mathscr{E}nd(\cE)\otimes \Omega_{\mathscr{X}_L/L}^{\bullet}(\log\mathscr{D}_L)) $$
and $$\mathrm T\mathscr{D}ef_{(\mathcal{E},\nabla)|_{U_L}}\cong \mathbb H^1(U_L, \mathscr{E}nd(\cE)\otimes \Omega_{U_L/L}^{\bullet}). $$
Moreover, the restriction induces an injection (see \cite[Proposition 5.3]{Nitsure} or \cite[§2, Properties 2.9(a)]{EV})
 $$  \mathrm T\mathscr{D}ef_{(\mathcal{E},\nabla)}\longrightarrow \mathrm T\mathscr{D}ef_{(\mathcal{E},\nabla)|_{U_L}}. $$

\subsubsection{}

Recall the following theorem concerning the Luna slices. 
\begin{thm}[Luna's slice theorem]\label{Luna}
Let $G$ be a reductive group over $L$, and let $Q$ be an affine $G$-scheme of finite type. Let $x\in Q(L)$ be a point whose geometric orbit is closed. Then $G_x$ is linearly reductive, and there exists a $G_x$-invariant locally closed affine subscheme $S\subseteq Q$ containing $x$ such that the natural morphism
$$ \phi:G\times^{G_x} S\longrightarrow Q,\qquad [h,z]\longmapsto hz $$ is strongly étale. More precisely, the diagram $$
\begin{array}{ccc}
G\times^{G_x} S & \xrightarrow{\ \phi\ } & Q\\
\downarrow && \downarrow\\
S/\!/G_x & \xrightarrow{\ \bar\phi\ } & Q/\!/G
\end{array}
$$
is Cartesian, both horizontal morphisms are étale, and the image of $\phi$ is a $G$-invariant saturated open subscheme of $Q$.

Let $[x]$ be the image of $x$ in $Q/\!/G$ and $S/\!/G_x$. We have
$$ T_{[x]}(S/\!/G_x) \xrightarrow{\sim} T_{[x]}(Q/\!/G) $$ and $$ \widehat{\cO}_{Q/\!/G,[x]} \xrightarrow{\sim} \widehat{\cO}_{S/\!/G_x,[x]} \xrightarrow{\sim} \left(\widehat{\cO}_{S,x}\right)^{G_x}. $$
\end{thm}

\begin{proof}
\cite[Theorem~10.4]{AHR} and \cite[Lemma~6.7]{CMKV}.
\end{proof}

Now we apply the above theorem to our situation. Suppose that $(\cE,\nabla)$ is as above. Recall that a versal deformation of our deformation functor $\mathscr{D}ef_{(\cE,\nabla)}^{\mathrm{par}}:\mathbf{Art}_L\rightarrow\mathbf{Set}$ is a formal scheme together with a formally smooth natural transformation from its functor of points to $\mathscr{D}ef_{(\cE,\nabla)}^{\mathrm{par}}$. A versal deformation is called miniversal if the induced tangent map is an isomorphism. Here is a standard corollary of Luna's slice theorem to the deformation problem (see \cite[Theorem 3.6]{Ma2} for its proof). 
\begin{cor}[Machu]\label{Machu}
The restriction of the universal framed family of parabolic connections on \(Q_n\) to \(S\) induces a natural transformation
$$ h_{\widehat{S}_x}\longrightarrow h_{\widehat{Q}_{n, x}} \longrightarrow\mathscr{D}ef^{\mathrm{par}}_{(\cE,\nabla)}, $$
where the second morphism forgets the framing. This natural transformation $h_{\widehat{S}_x}\rightarrow \mathscr{D}ef^{\mathrm{par}}_{(\cE,\nabla)}$ is formally smooth and induces an isomorphism on tangent spaces
$$ \mathrm{T}_xS\xrightarrow{\sim}\mathrm{T}\mathscr{D}ef^{\mathrm{par}}_{(\cE,\nabla)}. $$
Consequently, \(\widehat{S}_x\) is a miniversal deformation space of \(\mathscr{D}ef^{\mathrm{par}}_{(\cE,\nabla)}\). 
\end{cor}

\subsubsection{Proof of \Cref{V-etale}}
\begin{proof}
Let $x$ be a classical point and put $y=\mathsf V(x)$. By \Cref{framemoduli}, after a finite extension $L$ of $K$, we may represent $x$ by a polystable parabolic connection $(\cF,\nabla_\cF)$ on $(X_L,D_L)$. Put $(\cE,\nabla)=\mathrm{Frob}^\ast(\cF,\nabla_\cF)$ and $\rho=\operatorname{rad}(\cF,\nabla_\cF)$. Then $\operatorname{rad}(\cE,\nabla)=\rho^{1/q}>\alpha^{1/q}$ by \Cref{frobenius}.

Put $\Sigma=\frac1r\mathbb Z\cap[0,1[$. Let $(\cF_0,\nabla_{\cF_0})$ be the zeroth term of $(\cF,\nabla_\cF)$. Then $\mathrm{Frob}^\ast(\cF_0,\nabla_{\cF_0})$ is the logarithmic extension of $(\cE,\nabla)|_{U_L}$ with residue eigenvalues in $q\Sigma$ by \Cref{fIS}. 

Let $A\in\mathbf{Art}_L$. Since $\Spa(A)$ has only one point, deformations over $A$ of $(\cF,\nabla_\cF)$ have radius of convergence $\rho$. Applying \Cref{Berthelot} with $T=\Spa(A)$ and using \Cref{GAGA}, we obtain an isomorphism of functors
$$ \mathrm{Frob}^\ast:\mathscr{D}ef_{(\cF,\nabla_\cF)}\xrightarrow{\sim}\mathscr{D}ef_{(\cE,\nabla)}. $$
Clearly the nilpotent condition \eqref{residuepc} is satisfied if and only if its pullback under $\mathrm{Frob}^\ast$ satisfies it. Therefore, it induces an equivalence
$$ \mathrm{Frob}^\ast:\mathscr{D}ef^{\mathrm{par}}_{(\cF,\nabla_\cF)}\xrightarrow{\sim}\mathscr{D}ef^{\mathrm{par}}_{(\cE,\nabla)}. $$

Let $H_x$ (resp. $H_y$) be the stabilizer of the corresponding point of $Q_{n,L}$ and $\widehat S_x=\Spf(A_x)$ (resp. $\widehat S_y=\Spf(A_y)$) the completed Luna slice at $x$ (resp. $y$). By \Cref{Machu} and \cite[Tag~06T5]{Stacks}, $\mathrm{Frob}^\ast$ lifts to an isomorphism $u:\widehat S_x\xrightarrow{\sim}\widehat S_y$, though not necessarily equivariant. 

Since $H_x$ acts by change of framing, the morphism to $M_{n,L}$ induced by $u$ on each infinitesimal neighborhood of the closed point of $\widehat S_x$ is $H_x$-invariant. By \Cref{Luna} and the equality $\Psi=\mathsf V\circ\psi^{\mathrm{an}}$ of \Cref{Verschiebung}, $u^\#$ thus restricts to
$$ \mathsf V_L^\#:\widehat{\cO}_{M_{n,L},y}\cong A_y^{H_y}\longrightarrow A_x^{H_x}\cong\widehat{\cO}_{M_{n,L},x}. $$
Since $u^{-1}$ lifts the isomorphism of deformation functors induced by a quasi-inverse of $\mathrm{Frob}^\ast$, the same argument shows that $(u^{-1})^\#$ maps $A_x^{H_x}$ into $A_y^{H_y}$. Hence $\mathsf V_L^\#$ is an isomorphism. It follows that $\mathsf V_L$ is étale at $x$. Thus $\mathsf V$ is étale.

Since stability coincides with irreducibility by \Cref{irreducible}, the last assertion is clear. 
\end{proof}

\subsection{Tangential action}\label{tangential-action}
\subsubsection{}
The aim of this subsection is to prove \Cref{TA}. The proof occupies the rest of this subsection. After base changing the residue field $\widetilde{K}=\mathbb{F}_q$ to $\mathbb{F}_{q^k}$, it suffices to consider the case that $k=1$. 

Let $x:\Spa(L,L^\circ)\rightarrow M^{\mathrm{an}}_{n, ]\alpha,1]}$ be a classical fixed point, where $L$ is a finite extension of $K$. After replacing $L$ by a further finite extension, we assume that $x$ is represented by a torsion free polystable parabolic connection on $(X_L,D_L)$,
$$ (\mathcal{E},\nabla)=\bigoplus_{i=1}^m(\mathcal{E}_i,\nabla_i), $$
such that each $(\mathcal{E}_i,\nabla_i)$ is (geometrically) $p_\Xi$-stable. As $L$ has characteristic $0$, each $(\mathcal{E}_i,\nabla_i)$ is indeed locally free and geometrically irreducible as we have shown in \Cref{locallyfree} and \Cref{irreducible}.

\subsubsection{}
Suppose now that  $\operatorname{rad}(\cE,\nabla)>\max\{|\varpi|, \omega\}$ and $(\mathcal{E},\nabla)$ is Frobenius fixed, i.e. there is a horizontal isomorphism
$$ \Phi: \operatorname{Frob}^*(\mathcal{E},\nabla) \xrightarrow{\sim} (\mathcal{E},\nabla). $$ 
In particular, $\Phi$ induces a horizontal isomorphism between $\operatorname{Frob}^*(\mathcal{E},\nabla)|_{U^{\mathrm{an}}_L}$ and $(\mathcal{E},\nabla)|_{U^{\mathrm{an}}_L}.$

By \Cref{converge}, the log-connection $(\cE,\nabla)$ defines a log-convergent isocrystal with coefficients in $L$. We denote its overconvergent restriction to $U_{\widetilde L}$ by $\cE_{\mathrm{isoc}}$. The isomorphism $\Phi$ gives a Frobenius structure on $\cE_{\mathrm{isoc}}$. By \cite[Corollaries~2.3.8 and~2.4.13]{Shiho2}, we obtain a functorial isomorphism
\begin{equation}\label{Fequi}
 H^1_{\mathrm{dR}}(U_L,\mathscr{E}nd(\cE)) \xrightarrow{\sim} H^1_{\mathrm{rig}}(U_{\widetilde L}/L,\mathscr{E}nd(\cE_{\mathrm{isoc}})).
\end{equation}
By functoriality, \eqref{Fequi} identifies $F^\ast$ on $\mathrm T\mathscr{D}ef_{(\cE,\nabla)|_{U_L}}\cong  H^1_{\mathrm{dR}}(U_L,\mathscr{E}nd(\cE)) $ with the Frobenius action on $ H^1_{\mathrm{rig}}(U_{\widetilde L}/L,\mathscr{E}nd(\cE_{\mathrm{isoc}}))$.

Let $A\in\mathbf{Art}_L$. Let $(\cE_A,\nabla_A,\iota)$ be a deformation of $(\cE,\nabla)$ over $A$ with nilpotent residues, i.e. satisfying \eqref{residuepc}. By a local calculation, clearly $\mathrm{Frob}^\ast$ preserves the nilpotent condition \eqref{residuepc} and the composite $\Phi\circ\operatorname{Frob}^*\iota$ identifies the special fiber of $\mathrm{Frob}^\ast(\cE_A,\nabla_A)$ with $(\cE,\nabla)$. Therefore we have a natural transformation
$$F^*:\mathscr{D}ef^{\mathrm{par}}_{(\cE,\nabla)}\longrightarrow\mathscr{D}ef^{\mathrm{par}}_{(\cE,\nabla)}.$$
Similarly Frobenius pullback induces a functor $F^\ast: \mathscr{D}ef_{(\mathcal{E},\nabla)|_{U_L}}\rightarrow \mathscr{D}ef_{(\mathcal{E},\nabla)|_{U_L}}. $ 

By miniversality, it lifts (non-canonically) to an endomorphism $$\widetilde{F}^\ast: \widehat{S}_x\rightarrow \widehat{S}_x.$$ By the construction of the Verschiebung morphism, the induced endomorphism $(\widetilde{F}^\ast)^\#$ of the ring of functions on $\widehat S_x$ restricts to $\mathsf V_L^\#$ on the $G_x$-invariant subring $\widehat{\mathcal{O}}_{M_{n, L}, x}$. On $\mathrm T_xS$ the induced map is the action of $F^*$ on $\mathrm T\mathscr{D}ef^{\mathrm{par}}_{(\cE,\nabla)}$ via the miniversal deformation.

Suppose that $\widehat{S}_x=\Spf(A)$ where $A$ is a local complete Noetherian $L$-algebra with maximal ideal $\mathfrak{m}_A$. Then 
$$ \widehat{\cO}_{M_{n,L},x} \cong A^{G_{x}}. $$
In particular, $$T^\ast_xM_{n, L}\cong {\mathfrak{m}_{A^{G_x}}}/(\mathfrak{m}_{A^{G_x}})^2 =  {\mathfrak{m}}^{\, G_x}_A/(\mathfrak{m}^{\, G_x}_A)^2.  $$
Note that $(\mathfrak{m}^{\, G_x}_A)^2\supseteq (\mathfrak{m}_A^{N})^{G_x}$ for some sufficiently large $N$, i.e. $T^\ast_xM_{n,L}$ is a quotient of  ${\mathfrak{m}}^{\, G_x}_A/(\mathfrak{m}_A^N)^{\, G_x}$. It suffices to show that $(\widetilde{F}^\ast)^\#$ has no eigenvalue $1$ on ${\mathfrak{m}}^{\, G_x}_A/(\mathfrak{m}_A^N)^{\, G_x}$. 

Put $H=\mathrm T\mathscr{D}ef_{(\cE,\nabla)}$ and $D=\mathrm T\mathscr{D}ef^{\mathrm{par}}_{(\cE,\nabla)}\subseteq H$. By miniversality $D^\vee=\mathfrak m_A/\mathfrak m_A^2$. For every $m\geq 1$, restriction and multiplication induce surjections
\begin{equation}\label{mmm}
\bigl(\operatorname{Sym}^m_L H^\vee\bigr)^{G_x}\twoheadrightarrow\bigl(\operatorname{Sym}^m_L D^\vee\bigr)^{G_x}\twoheadrightarrow(\mathfrak m_A^m/\mathfrak m_A^{m+1})^{G_x},
\end{equation}
since $G_x$ is linearly reductive. After taking an iterate and choosing $\Phi$ as below, Frobenius commutes with $G_x$ on tangent spaces, and the maps in \eqref{mmm} are Frobenius-equivariant. Pullback on linear functions is the transpose of the tangent map and has the same eigenvalues. It suffices to exclude the eigenvalue $1$ on $(\operatorname{Sym}^m_L H^\vee)^{G_x}$ for every $m\geq 1$. 

\subsubsection{}\label{polys}
We organize the decomposition of $(\cE,\nabla)$ as
$$ (\cE,\nabla) = \bigoplus_{\lambda\in\Theta} (\cF_\lambda,\nabla_\lambda)\otimes_L V_\lambda, $$
where the $(\cF_\lambda,\nabla_\lambda)$ are pairwise nonisomorphic geometrically irreducible factors and $V_\lambda$ is the multiplicity space. Let 
$$G_x=\Aut(\cE,\nabla)\cap\operatorname{SL}_{P(N),L},\qquad \Aut(\cE,\nabla)\cong\prod_{\lambda\in\Theta}\operatorname{GL}(V_\lambda).$$
The scalar multiplications in $\Aut(\cE,\nabla)$ acts trivially on the deformation space and $G_x$ and $\Aut(\cE,\nabla)$ have the same invariants.

Frobenius may permute the stable factors. After replacing $\mathsf V$ by a positive iterate, it is harmless to assume that each $(\cF_\lambda,\nabla_\lambda)$ is Frobenius fixed. We may then suppose
$$ \Phi = \bigoplus_{\lambda\in\Theta} \Phi_\lambda\otimes\mathrm{id}_{V_\lambda}, $$
where $\Phi_\lambda$ are isomorphisms
$$\Phi_\lambda:
\operatorname{Frob}^*(\cF_\lambda,\nabla_\lambda) \xrightarrow{\sim} (\cF_\lambda,\nabla_\lambda).
$$
With this choice, the Frobenius action on the deformation space commutes with $\Aut(\cE,\nabla)$.

Let 
$$ \mathcal{A}^\bullet: \mathscr{E}nd(\mathcal{E}) \xrightarrow{d_\nabla} \mathscr{E}nd(\mathcal{E})\otimes\Omega^1_{\mathscr{X}_L/L}(\log\mathscr{D}_L) \longrightarrow\cdots $$
be the deformation complex of $(\mathcal{E},\nabla)$ as a  log-connection. It is convenient to abbreviate
$$ T^i_{(\cE,\nabla)}:=\mathbb H^i(\mathscr{X}_L,\cA^\bullet) $$
for $i=1,2$. For each pair $(\lambda,\mu)\in\Theta^2$, let $\cA^\bullet_{(\lambda,\mu)}$ be the logarithmic de Rham complex of $\mathcal{H}om(\cF_\lambda,\cF_\mu)$. Its degree $i$ term is
$$ \cA^i_{(\lambda,\mu)} = \mathcal{H}om(\cF_\lambda,\cF_\mu) \otimes \Omega^i_{\mathscr{X}_L/L}(\log\mathscr{D}_L). $$ Then $$ \cA^\bullet = \bigoplus_{(\lambda,\mu)\in\Theta^2} \cA^\bullet_{(\lambda,\mu)} \otimes_L \operatorname{Hom}_L(V_\lambda,V_\mu), $$ and therefore $$ T^1_{(\cE,\nabla)} = \bigoplus_{(\lambda,\mu)\in\Theta^2} T^1_{(\lambda,\mu)} \otimes_L \operatorname{Hom}_L(V_\lambda,V_\mu), $$
where we put $T^1_{(\lambda,\mu)}:=\mathbb H^1(\mathscr{X}_L,\cA^\bullet_{(\lambda,\mu)}).$

To calculate the invariant ring, we define a quiver $Q_{(\cE,\nabla)}$ as follows:
\begin{itemize}
\item its vertices are the indices $\lambda\in\Theta$;
\item the number of arrows from $\lambda$ to $\mu$ is $\dim_L T^1_{(\lambda,\mu)}$.
\end{itemize}
Let the dimension vector be given by $d_\lambda=\dim_L V_\lambda$. After choosing bases of the spaces $T^1_{(\lambda,\mu)}$, we obtain an identification of it with the quiver representation space
$$ \mathrm{Rep}(Q_{(\cE,\nabla)},d) = \bigoplus_{(\lambda,\mu)\in\Theta^2} \operatorname{Hom}_L(V_\lambda,V_\mu)^{\oplus\dim_L T^1_{(\lambda,\mu)}} \cong T^1_{(\cE,\nabla)}. $$
This identification is equivariant for the action of $\Aut(\cE,\nabla)$ on the deformation space and the natural base-change action of $\prod_\lambda\operatorname{GL}(V_\lambda)$ on $\mathrm{Rep}(Q_{(\cE,\nabla)},d)$.

By the Le Bruyn-Procesi theorem \cite[Theorem~1]{LeBruynProcesi}, the ring of invariants
$$ L[\mathrm{Rep}(Q_{(\cE,\nabla)},d)]^{\prod_\lambda\operatorname{GL}(V_\lambda)} \cong L[T^1_{(\cE,\nabla)}]^{G_{x}} $$
is generated by trace functions along oriented cycles in $Q_{(\cE,\nabla)}$. Explicitly, an oriented cycle
$$ \gamma: \lambda_0\xrightarrow{a_1}\lambda_1 \xrightarrow{a_2}\cdots \xrightarrow{a_m}\lambda_m=\lambda_0 $$
defines the function from $\mathrm{Rep}(Q_{(\cE,\nabla)},d)$ to $L$ 
$$ \operatorname{Tr}_\gamma(X_\bullet) = \operatorname{Tr}(X_{a_m}\cdots X_{a_1}). $$
This function is homogeneous of degree $m$. In particular, $L[T^1_{(\cE,\nabla)}]^{\Aut(\cE,\nabla)}$ is graded by polynomial degree, and its degree $0$ part is $L$.

We fix an isomorphism $\iota:\overline{\mathbb Q}_p\xrightarrow{\sim}\mathbb C$. Suppose that the overconvergent $F$-isocrystal associated with $(\cF_\lambda,\nabla_\lambda,\Phi_\lambda)$ is $\iota$-pure of weight $w_\lambda$ (we can assume this by \cite[Theorem~4.11(a)]{KedlayaCompanionsI}). The isocrystal
$$ \mathcal{H}om(\cF_{\lambda,\mathrm{isoc}},\cF_{\mu,\mathrm{isoc}}) $$
is then $\iota$-pure of weight $w_\mu-w_\lambda$. By the purity theorem for rigid cohomology \cite[Theorem~5.3.2(b)]{Kedlaya06}, the Frobenius weights on $T^1_{(\lambda,\mu)}$ are at least $w_\mu-w_\lambda+1.$ For a cycle of length $m$, we have
$$ \sum_{j=1}^m \bigl(w_{\lambda_j}-w_{\lambda_{j-1}}+1\bigr) = m. $$
It follows that the Frobenius weights on $\bigl(\operatorname{Sym}^m_L((T^1_{(\cE,\nabla)})^\vee)\bigr)^{G_x}$, and hence on $(\mathfrak m_A^m/\mathfrak m_A^{m+1})^{G_x}$ by \eqref{mmm}, are at least $m$. In particular $1$ is not a Frobenius eigenvalue.

\end{document}